\documentclass[letterpaper]{article}
\usepackage{arxiv}
\usepackage[T1]{fontenc}
\usepackage[utf8]{inputenc}
\usepackage[english]{babel}
\usepackage[authoryear,round]{natbib}
\usepackage{amsmath,amssymb,amsthm,mathtools,bm}
\usepackage{booktabs,array,tabularx,multirow}
\usepackage{graphicx,tikz}
\usetikzlibrary{arrows.meta,positioning,calc,decorations.pathreplacing,patterns}
\usepackage{float}
\usepackage{algorithm,algpseudocode}
\usepackage{enumitem}
\usepackage{needspace}
\usepackage{xurl}
\usepackage[unicode,hidelinks]{hyperref}
\usepackage{microtype}
\newcommand{\doi}[1]{doi: \href{https://doi.org/#1}{\begingroup\urlstyle{rm}\nolinkurl{#1}\endgroup}}
\newtheorem{theorem}{Theorem}[section]
\newtheorem{lemma}[theorem]{Lemma}
\newtheorem{proposition}[theorem]{Proposition}
\newtheorem{corollary}[theorem]{Corollary}
\theoremstyle{definition}
\newtheorem{assumption}[theorem]{Assumption}

\theoremstyle{remark}
\newtheorem{remark}[theorem]{Remark}
\numberwithin{equation}{section}

\newcommand{\R}{\mathbb R}
\newcommand{\E}{\mathbb E}
\newcommand{\Prob}{\mathbb P}

\newcommand{\cF}{\mathcal F}
\newcommand{\cE}{\mathcal E}
\newcommand{\cJ}{\mathcal J}
\newcommand{\cB}{\mathcal B}
\newcommand{\cU}{\mathcal U}
\newcommand{\cG}{\mathcal G}
\newcommand{\ip}[2]{\left\langle #1,#2\right\rangle}
\newcommand{\norm}[1]{\left\|#1\right\|}
\newcommand{\sq}[1]{\norm{#1}^2}
\newcommand{\abs}[1]{\left|#1\right|}
\newcommand{\grad}{\nabla}
\newcommand{\eps}{\varepsilon}
\newcommand{\op}{\mathrm{op}}
\newcommand{\out}{\mathrm{out}}
\newcommand{\PhiG}{\Phi_G}
\newcommand{\kf}{\kappa_f}
\newcommand{\kg}{\kappa_g}
\newcommand{\kxx}{\kappa_{xx}}
\newcommand{\kyy}{\kappa_{yy}}
\newcommand{\kxy}{\kappa_{xy}}
\newcommand{\kx}{\kappa_{x}}
\newcommand{\ky}{\kappa_{y}}
\newcommand{\KG}{K_G}
\newcommand{\KF}{K_F}
\newcommand{\BG}{W_G}
\DeclareMathOperator{\diag}{diag}
\DeclareMathOperator{\spanop}{span}
\DeclareMathOperator{\arsinh}{arsinh}
\newcommand{\parhead}[1]{\par\smallskip\noindent\textbf{#1}\enspace}

\title{Optimal Oracle Complexity of Saddle-Point Problems\\ with Nonlinear Coupling}
\author{
  Irina Podlipnova \\
  MIRIAI \\
  \texttt{podlipnova.i@miriai.org} \\
  \And
  Nhat Trung Nguyen \\
  MIRIAI \\
  \texttt{nguyen.n@miriai.org} \\
  \AND
  Ivan Dorofeev \\
  Independent Researcher \\
  \texttt{qft98romanov@gmail.com} \\
  \And
  Ivan Fomin \\
  MIRIAI \\
  \texttt{fomin.iva2017@gmail.com} \\
  \AND
  Yuriy Dorn \\
  MSU Institute for Artificial Intelligence \\
  \texttt{dornyv@my.msu.ru} \\
  \And
  Alexander Gasnikov \\
  Innopolis University, MIRIAI, IITP \\
  \texttt{gasnikov@yandex.ru} \\
}

\date{}
\renewcommand{\shorttitle}{Oracle Complexity of Saddle-Point Problems with Nonlinear Coupling}
\hypersetup{pdftitle={Optimal Oracle Complexity of Saddle-Point Problems with Nonlinear Coupling},
pdfauthor={Irina Podlipnova, Nhat Trung Nguyen, Ivan Dorofeev, Ivan Fomin, Yuriy Dorn, Alexander Gasnikov},
pdfsubject={Research preprint},pdflang={en}}

\begin{document}
\maketitle

\begin{abstract}
We study smooth strongly convex--strongly concave saddle-point problems $\min_x\max_y\{f(x)+G(x,y)-g(y)\}$ with separate gradient oracles for the composite terms $f,g$ and the coupling $G$. For bilinear $G$, Borodich, Gasnikov and Kovalev (ICML 2025) obtained optimal bounds on the number of calls to each oracle. For fixed strong convexity parameters, each bound depends only on the smoothness of the corresponding term. We extend this result to general smooth convex--concave couplings. Let $\mu_x,\mu_y$ be the strong convexity parameters of $f,g$, let $L_f,L_g$ be the Lipschitz constants of their gradients, and let $L_{xx},L_{yy},L_{xy}$ be the block Lipschitz constants of the partial gradients of $G$. For $0<\varepsilon\le 1/2$, we construct a deterministic method that reduces the weighted distance to the saddle point to an $\varepsilon$-fraction of its initial value using simultaneously $O\big(\sqrt{L_f/\mu_x}\,\log\frac1\varepsilon\big)$ gradients of $f$, $O\big(\sqrt{L_g/\mu_y}\,\log\frac1\varepsilon\big)$ gradients of $g$ and
\[
 O\left(\left(1+\sqrt{\max\left\{\frac{L_{xx}}{\mu_x},\frac{L_{yy}}{\mu_y}\right\}}
 +\frac{L_{xy}}{\sqrt{\mu_x\mu_y}}
 +\sqrt{\frac{L_{xy}\sqrt{L_{xx}L_{yy}}}{\mu_x\mu_y}}\,\right)\log\frac1\varepsilon\right)
\]
gradients of $G$. For halving the distance, each bound is optimal up to an absolute constant factor, even for randomized methods with unrestricted queries. For each oracle, the factor $\log(1/\varepsilon)$ is also necessary if the corresponding quantity $L_f/\mu_x$, $L_g/\mu_y$ or $\max\{1+L_{xx}/\mu_x,1+L_{yy}/\mu_y,L_{xy}/\sqrt{\mu_x\mu_y}\}$ is at least four. The previous bound for $G$ with full complexity separation was linear in $\max\{L_{xx}/\mu_x,L_{yy}/\mu_y\}$. The mixed term in our bound vanishes for bilinear coupling and is necessary in general. For $\mu_x=\mu_y=1$, $L_{xx}=L_{yy}=D$ and $L_{xy}=\sqrt D$, halving the distance requires $\Theta(D^{3/4})$ coupling gradients in the worst case, whereas the corresponding cost for bilinear coupling is $\Theta(\sqrt D)$. With a single gradient oracle for the whole objective, our lower bound matches the rescaled upper bound of Wang and Li (2020) up to logarithmic factors under their original Euclidean accuracy criterion. This closes the gap left by the lower bound for quadratic problems. We also consider stochastic or H\"older-continuous gradients of the convex remainders of $f,g$ and illustrate the separation of the three complexities in numerical experiments. The main upper and lower bounds are formalized in Lean~4.
\end{abstract}

\section{Introduction}\label{sec:intro}

We consider the saddle-point problem
\begin{equation}\label{eq:problem}
  \min_{x\in\R^{d_x}}\ \max_{y\in\R^{d_y}}\ \bigl\{F(x,y)=f(x)+G(x,y)-g(y)\bigr\},
\end{equation}
where $f$ and $g$ are smooth strongly convex functions and the coupling function $G$ is smooth, convex in $x$ and concave in $y$. Problems of this form arise in game theory, in robust and distributionally robust optimization \citep{BenTalElGhaouiNemirovski2009}, in Lagrangian formulations of constrained problems, in image processing \citep{ChambollePock2011} and in decentralized optimization. In such applications the three terms usually play different roles. The functions $f$ and $g$ are regularizers or simple losses of one group of variables, while $G$ describes the interaction between the two groups and may hide the data or a simulator. Their gradients differ in cost and the terms differ in conditioning, so it is natural to count the calls to
\[
 \grad f,\qquad \grad g\qquad\text{and}\qquad \PhiG=(\grad_xG,-\grad_yG)
\]
separately and to ask how many calls of each kind are needed. Methods that give a separate bound for each oracle are said to achieve \emph{complexity separation}. The idea goes back to the gradient sliding technique of \citet{Lan2016}.

Throughout the paper $\mu_x,\mu_y>0$ denote the strong convexity parameters of $f$ and $g$, and $L_f,L_g$ the Lipschitz constants of $\grad f$ and $\grad g$. The coupling is described by three constants: $L_{xx}$ and $L_{yy}$ bound the variation of $\grad_xG$ in $x$ and of $\grad_yG$ in $y$, and $L_{xy}$ bounds the variation of each partial gradient in the other variable (Assumption~\ref{ass:main}). We measure accuracy in the weighted norm $\norm{(x,y)}_\mu^2=\mu_x\sq x+\mu_y\sq y$ and use the condition numbers
\begin{equation}\label{eq:kappas}
 \kf=\frac{L_f}{\mu_x},\qquad \kg=\frac{L_g}{\mu_y},\qquad
 \kxx=\frac{L_{xx}}{\mu_x},\qquad \kyy=\frac{L_{yy}}{\mu_y},\qquad
 \kxy=\frac{L_{xy}}{\sqrt{\mu_x\mu_y}} .
\end{equation}

In the comparisons below, $\eps\in(0,1/2]$ denotes the target reduction factor for this distance.

\parhead{Bilinear coupling.}
For $G(x,y)=\ip{y}{Bx}$ we have $L_{xx}=L_{yy}=0$ and $L_{xy}=\norm B_{\op}$, and the oracle $\PhiG$ amounts to multiplications by $B$ and $B^\top$. In their execution-time model, \citet[Theorem~3.3 and Corollary~4.8]{borodich2025linear} obtained upper bounds matching their lower bounds for linear-span methods up to logarithmic factors under Assumption~2.7 of their paper. For strongly convex $f,g$ and without rank assumptions on $B$, the three coefficients of the oracle costs are of order $\sqrt{\kf}$, $\sqrt{\kg}$ and $\kxy$, respectively, up to logarithmic factors. Earlier methods \citep{KGR,Thekumparampil2022,JST,AGOG} give the common coefficient $\sqrt{\kf}+\sqrt{\kg}+\kxy$ for all three counts.

\parhead{Previous bounds for nonlinear coupling.}
For general convex--concave $G$, a separated bound follows from \citet{borodich2025linear}. Their sliding method for variational inequalities treats $\PhiG$ as a monotone Lipschitz operator and, by applying their Corollary~4.6 at each restart, needs $O\bigl(\sqrt{\kf}\log\frac1\eps\bigr)$, $O\bigl(\sqrt{\kg}\log\frac1\eps\bigr)$ and
\begin{equation}\label{eq:old}
 O\Bigl(\bigl(1+\max\{\kxx,\kyy\}+\kxy\bigr)\log\frac1\eps\Bigr)
\end{equation}
calls of the three oracles; the short derivation is given in Section~\ref{sec:related}. The method of \citet{JST} has the same dependence on the coupling constants without separation. Thus the diagonal curvature of $G$ enters linearly, whereas the curvature of $f$ and $g$ enters through square roots. Whether the coupling can be accelerated in the same way has been open. In the single-oracle setting, \citet[Appendix~A, Eq.~(38)]{KG} and \citet[Section~4.2]{NOD} asked whether the bilinear rate with coefficient $\sqrt{L_x/\mu_x}+\sqrt{L_y/\mu_y}+\kxy$ is attainable for general smooth $F$ using only $\grad F$. Here $L_x,L_y$ are the diagonal smoothness constants of $F$.

\begin{figure}[!ht]
\centering
\includegraphics[width=\linewidth]{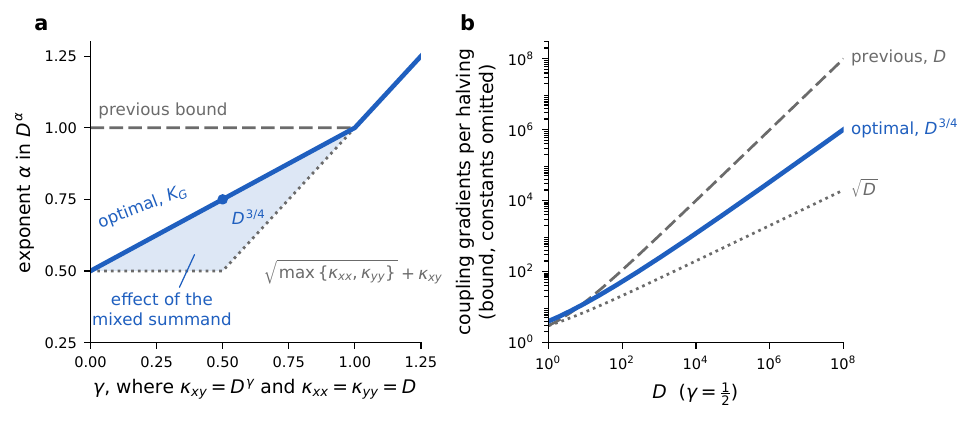}
\caption{The coupling complexity for $\kxx=\kyy=D$ and $\kxy=D^{\gamma}$. (a) The exponent $\alpha$ in the number $D^{\alpha}$ of coupling gradients as a function of $\gamma$: for the previous bound \eqref{eq:old}, for the optimal bound \eqref{eq:KG}, and for the sum $\sqrt{\max\{\kxx,\kyy\}}+\kxy$ of its first two summands, which is what the bilinear theory would suggest. The shaded area is the effect of the mixed summand; it is largest at $\gamma=\frac12$. (b) For $\gamma=\frac12$, the dashed, solid and dotted curves show $1+D+\sqrt D$, $1+2\sqrt D+D^{3/4}$ and $1+2\sqrt D$, respectively.}
\label{fig:exponents}
\end{figure}

\parhead{Optimal coupling complexity.}
We show that the optimal number of coupling gradients for halving the distance is $\Theta(1+\KG)$, where
\begin{equation}\label{eq:KG}
 \boxed{\;\KG=\sqrt{\max\{\kxx,\kyy\}}\;+\;\kxy\;+\;\sqrt{\kxy\sqrt{\kxx\kyy}}\;}
\end{equation}
The first two summands are the accelerated counterpart of \eqref{eq:old}. The third, \emph{mixed}, summand has no analogue in the bilinear theory. It vanishes when one of the diagonal constants is zero and it dominates when $\kxx=\kyy=D$ and $\kxy=\sqrt D$: then \eqref{eq:old} gives $D$, acceleration of the first two summands alone would give $\sqrt D$, and the sharp order is $D^{3/4}$ (Figure~\ref{fig:exponents}). The upper bound is attained together with the optimal bounds for $\grad f$ and $\grad g$, and the lower bound holds even if $f$ and $g$ are known quadratic functions and the method may be randomized. Table~\ref{tab:three} places the result among the known ones.

\begin{table}[!ht]
\centering
\caption{Numbers of oracle calls for problem~\eqref{eq:problem} with separate oracles, in the notation \eqref{eq:kappas}. Entries give the dependence on conditioning, omitting absolute factors, additive constants and, for earlier methods, logarithmic factors. For relative error $\eps$, multiply our upper bounds by $\lceil\log_2(1/\eps)\rceil$. For the corresponding lower bounds the logarithm requires the separate thresholds of Theorem~\ref{thm:lower}. A single entry gives a common upper bound on the three oracle counts.}
\label{tab:three}
\small
\renewcommand{\arraystretch}{1.45}
\begin{tabularx}{\linewidth}{@{}>{\raggedright\arraybackslash}Xccl@{}}
\toprule
Reference & $\grad f$ & $\grad g$ & $\PhiG$ \\
\midrule
\multicolumn{4}{@{}l}{Bilinear coupling $G(x,y)=\ip{y}{Bx}$, upper bounds}\\
\citet{KGR,Thekumparampil2022,JST,AGOG} & \multicolumn{3}{c}{$\sqrt{\kf}+\sqrt{\kg}+\kxy$}\\
\citet{borodich2025linear}, Corollary 4.8 & $\sqrt{\kf}$ & $\sqrt{\kg}$ & $\kxy$ \\
\multicolumn{4}{@{}l}{Bilinear coupling, lower bounds}\\
\citet{Nesterov2018,ZHZ,borodich2025linear} & $\sqrt{\kf}$ & $\sqrt{\kg}$ & $\kxy$ \\
\midrule
\multicolumn{4}{@{}l}{Smooth convex--concave coupling, upper bounds}\\
\citet{JST}, Corollary 15 & \multicolumn{3}{c}{$\sqrt{\kf}+\sqrt{\kg}+\kxx+\kyy+\kxy$}\\
From \citet{borodich2025linear}, Corollary 4.6 & $\sqrt{\kf}$ & $\sqrt{\kg}$ & $\max\{\kxx,\kyy\}+\kxy$ \\
\textbf{This paper}, Theorem~\ref{thm:upper} & $\sqrt{\kf}$ & $\sqrt{\kg}$ &
 $\sqrt{\max\{\kxx,\kyy\}}+\kxy+\sqrt{\kxy\sqrt{\kxx\kyy}}$ \\
\multicolumn{4}{@{}l}{Smooth convex--concave coupling, lower bounds}\\
\textbf{This paper}, Theorem~\ref{thm:lower} & $\sqrt{\kf}$ & $\sqrt{\kg}$ &
 $\sqrt{\max\{\kxx,\kyy\}}+\kxy+\sqrt{\kxy\sqrt{\kxx\kyy}}$ \\
\bottomrule
\end{tabularx}
\end{table}

\subsection{Contributions}\label{sec:contrib}

\begin{enumerate}[leftmargin=1.6em,itemsep=2pt,topsep=3pt]
\item \textbf{An optimal method with complexity separation} (Theorem~\ref{thm:upper}). A deterministic algorithm finds an $\eps$-accurate solution with $O\bigl(\sqrt{\kf}\log\frac1\eps\bigr)$, $O\bigl(\sqrt{\kg}\log\frac1\eps\bigr)$ and $O\bigl((1+\KG)\log\frac1\eps\bigr)$ calls of $\grad f$, $\grad g$ and $\PhiG$. For bilinear $G$ this recovers the bounds of \citet{borodich2025linear}. The bounds contain no logarithms of the condition numbers.
\item \textbf{Matching lower bounds} (Theorem~\ref{thm:lower}). Each bound is sharp for halving and includes the matching logarithm above its conditioning threshold. The lower bounds are proved for arbitrary deterministic algorithms and for randomized algorithms with unrestricted queries and random stopping. The bound for the coupling rests on a new hard instance in which two distant coordinates interact at the saddle point although a gradient computed on an initial segment of coordinates reveals only the next coordinate.
\item \textbf{A single oracle for the whole objective} (Theorem~\ref{thm:single}). Let $L_x,L_y,L_{xy}$ be the block smoothness constants of $F$. The cost of halving the weighted distance is $\Theta\bigl(\sqrt{\kx+\ky+\kxy\sqrt{\kx\ky}+\kxy^2}\bigr)$, where $\kx=L_x/\mu_x$ and $\ky=L_y/\mu_y$. The rescaled bound of \citet{WL} is tight up to logarithmic factors for Euclidean accuracy (Corollary~\ref{cor:euclid}), and the rate $\sqrt{\kx}+\sqrt{\ky}+\kxy$ of the bilinear case does not extend to general couplings. This answers the questions of \citet{KG} and \citet{NOD}. Table~\ref{tab:single} gives the comparison.
\item \textbf{Stochastic and H\"older-smooth composite terms} (Section~\ref{sec:ext}). For noisy or H\"older-smooth convex remainders we give two bounds. Recursive sliding \citep{NG2026} keeps all three costs separate. The two-level method uses the accelerated coupling solver at the price of an extra term depending on $f,g$.
\item \textbf{Experiments} (Section~\ref{sec:exp}). We compare oracle counts at different prices and vary the three sets of smoothness constants separately. We also test a nonlinear interaction whose mixed derivative depends on both variables.
\end{enumerate}
Appendix~\ref{app:formal} links the complexity bounds in items 1--4 to their Lean~4 formalization.

\begin{table}[!ht]
\centering
\caption{Complexity of smooth strongly convex--strongly concave problems with a single gradient oracle for $F$, where $\kx=L_x/\mu_x$, $\ky=L_y/\mu_y$ and $\kxy=L_{xy}/\sqrt{\mu_x\mu_y}$. Entries give the dependence on conditioning for halving the distance. In the last row multiply by $\log(1/\eps)$ for relative accuracy $0<\eps\le1/2$ when $\max\{\kx,\ky,\kxy\}\ge4$. The bounds marked $^\dagger$ contain further logarithmic factors, and the bound marked $^\ddagger$ holds for quadratic objectives and contains a factor $\bigl(L^2/(\mu_x\mu_y)\bigr)^{o(1)}$; here $L=\max\{L_x,L_y,L_{xy}\}$.}
\label{tab:single}
\small
\renewcommand{\arraystretch}{1.45}
\begin{tabular*}{\linewidth}{@{\extracolsep{\fill}}lll@{}}
\toprule
Reference & Type & Number of gradients of $F$ \\
\midrule
\citet{ZHZ} & lower & $\sqrt{\kx+\ky+\kxy^2}$ \\
\citet{LJJ} & upper & $\dfrac{L}{\sqrt{\mu_x\mu_y}}\;^\dagger$ \\
\citet{WL}, Theorem 3 & upper & $\sqrt{\kx+\ky+\dfrac{L\,L_{xy}}{\mu_x\mu_y}}\;^\dagger$ \\
\citet{WL}, Corollary 3 & upper & $\sqrt{\kx+\ky+\kxy^2}\;^\ddagger$ \\
\citet{KG}, Appendix A, Eq.~(37) & upper & $\sqrt{\kx\ky}+\kxy$ \\
\midrule
\textbf{This paper}, Theorem~\ref{thm:single} & upper and lower & $\sqrt{\kx+\ky+\kxy\sqrt{\kx\ky}+\kxy^2}$ \\
\bottomrule
\end{tabular*}
\end{table}

\subsection{Related work}\label{sec:related}

\parhead{Complexity separation and gradient sliding.}
In composite minimization, gradient sliding \citep{Lan2016,LO} allows several steps on one term of the objective with a single gradient of the other. \citet{LanOuyang2021} extended this idea to variational inequalities involving the gradient of a smooth convex function and a monotone Lipschitz operator. For saddle-point problems, \citet{ADSGK} obtained separate bounds for nonbilinear couplings, and \citet{Tominin} studied, in particular, finite-sum composite terms. In the problem $p(x)+R(x,y)-q(y)$ of \citet[Theorem~3]{BKK}, the coupling $R$ is strongly convex--strongly concave. Their method evaluates $\grad p$ and $\grad q$ equally often, and the bound for $\grad R$ depends on the smoothness of both $p$ and $q$.

For $G(x,y)=\ip y{Bx}$, several methods attain the optimal iteration bound up to logarithmic factors \citep{KGR,Thekumparampil2022,JST,AGOG}. Their bounds on matrix-vector products thus retain the factor $\sqrt{\kf}$ when $\kf\gg\max\{\kg,\kxy^2\}$. \citet[Corollary~4.8]{borodich2025linear} removed this polynomial dependence on the conditioning of the composite terms.

\parhead{Nonbilinear coupling and partial oracles.}
For a smooth convex--concave coupling, \citet[Corollary~15]{JST} give a common bound for all three oracles. Its coefficient is $\sqrt{\kf}+\sqrt{\kg}+\kxx+\kyy+\kxy$. They measure accuracy by the duality gap and their bound includes a logarithmic factor in the condition number. The diagonal constants also enter linearly in \citet[Corollary~3.4]{AGOG}.

To separate the three counts, we apply the variational inequality result of \citet[Corollary~4.6]{borodich2025linear}. Normalize the variables so that $\mu_x=\mu_y=1$ and take the pairs $(f,0)$, $(g,0)$ and $(0,\PhiG)$. By \eqref{eq:lipG} we may use $M_3=\max\{1,\max\{\kxx,\kyy\}+\kxy\}$. With $z=z^*$, their inequality~(22) and strong convexity of $f+g$ give
\[
 \tfrac12\sq{z_{\out}-z^*}\le 3\delta\sq{z_{\rm in}-z^*}.
\]
Taking $\delta=1/24$ in their bound~(23) gives $O(\sqrt{\kf})$, $O(\sqrt{\kg})$ and $O(M_3)$ calls per halving. Restarting gives \eqref{eq:old}. This argument uses only monotonicity and Lipschitz continuity of $\PhiG$. Theorem~\ref{thm:upper} exploits the convex--concave structure of $G$ to replace $M_3$ by $1+\KG$. Theorem~\ref{thm:lower}(a) shows why the mixed term in \eqref{eq:KG} is necessary.

\citet{LRS} price $\grad_xF$ and $\grad_yF$ separately on bounded domains. In the multiblock setting, \citet{Ng} count the partial gradients of each term separately. Their matching lower bounds concern bilinear couplings on disjoint block pairs and randomized linear-span methods. Theorem~\ref{thm:lower}(a) allows arbitrary queries and holds even when one call returns both partial gradients of $G$.

\parhead{Single-oracle minimax optimization.}

If the only smoothness parameter of $F$ is $L$, the lower bound of \citet{ZHZ} and \citet{Ibrahim2020} has coefficient $L/\sqrt{\mu_x\mu_y}$. \citet{LJJ} and \citet{WL} attained this bound up to logarithmic factors and \citet{KG} removed these factors. See also the single-loop method of \citet{ZX}.

With separate bounds $L_x,L_y$ and $L_{xy}$, a gap remained. The lower bound of \citet{ZHZ} then has coefficient $\sqrt{\kx+\ky+\kxy^2}$. Following the rescaling of \citet[p.~3]{WL}, apply their Theorem~3 to $F(sx,y/s)$ with $s=(L_y/L_x)^{1/4}$. Both diagonal constants become $\sqrt{L_xL_y}$, while $L_{xy}$, $\kx$ and $\ky$ are unchanged. The coefficient in their upper bound becomes
\[
 \sqrt{\kx+\ky+\max\{\kxy\sqrt{\kx\ky},\kxy^2\}} .
\]
Returning to the original Euclidean norm multiplies the distance ratio inside the logarithm by at most $\max\{s,1/s\}^2$. Thus the two bounds differ in their polynomial dependence only if $\kxy\sqrt{\kx\ky}$ dominates $\kx+\ky+\kxy^2$. Which bound is tight in this regime?

For quadratic $F$, \citet[Corollary~3]{WL} attained the smaller coefficient up to a factor $(L^2/(\mu_x\mu_y))^{o(1)}$, where $L=\max\{L_x,L_y,L_{xy}\}$. Moreover, for $F(x,y)=f(x)+\ip y{Bx}-g(y)$, even with nonquadratic $f,g$, three evaluations of $\grad F$ suffice to recover the separate gradients \citep[Section~4.2]{NOD}. They query $(x,y)$, $(x,2y)$ and $(2x,y)$. Hence a polynomial improvement of the lower bound requires a nonbilinear interaction. Theorem~\ref{thm:single} and Corollary~\ref{cor:euclid} show that the larger coefficient is necessary even for randomized methods. Thus the rescaled bound of \citet{WL} is tight up to logarithmic factors in the original Euclidean norm.

\parhead{Lower-bound constructions.}
The standard quadratic chains \citep{Nesterov2018,ZHZ} give the coefficient $\sqrt{\kx+\ky+\kxy^2}$. To obtain the mixed term we construct a nonlinear chain. At the saddle point, coordinates $r$ positions apart interact directly. At a query supported on the first $i$ positions, the gradient is supported on the first $i+1$. The key is a smooth link whose two derivatives in the distant variables vanish when both of these variables are zero.

For arbitrary deterministic queries we choose the basis adaptively, as in the resisting oracle argument of \citet{NemirovskyYudin1983,ZHZ}. For randomized methods the instance must be independent of the random seed. We use a robust zero-chain \citep{WS,CDHS} for the nonlinear instance. For the quadratic instances we draw independent random rotations of the layers and reveal them adaptively \citep{Lu,DEM,ZhangH}.

\parhead{Inexact composite terms.}
Inexact first-order models \citep{DevolderGlineurNesterov2014} and universal gradient methods \citep{Nesterov2015} allow for H\"older-continuous gradients. In Section~\ref{sec:ext} we impose this condition on the convex remainders of $f$ and $g$ and allow stochastic oracles. Applying \citet[Corollary~K.7]{NG2026} gives a bound on $N_G$ independent of both variances and both H\"older constants, but linear in the diagonal constants of $G$. Theorem~\ref{thm:twolevel} recovers the term $1+\KG$ per restart at the cost of a common deterministic budget for $f,g$ and an extra term in $N_G$. Proposition~\ref{prop:variance} gives matching lower bounds for the variance terms under adaptive stopping. For earlier information-theoretic lower bounds in stochastic convex optimization see \citet{NemirovskyYudin1983,Agarwal2012}.

\parhead{Notation.}
All spaces are Euclidean with norm $\norm\cdot$ and inner product $\ip\cdot\cdot$; $\norm{\cdot}_{\op}$ is the operator norm. We write $z=(x,y)$ and $z^*=(x^*,y^*)$ for the saddle point of \eqref{eq:problem}. A function $h$ is $\mu$-strongly convex if $h-\frac\mu2\sq\cdot$ is convex, and $L$-smooth if it is differentiable with $L$-Lipschitz gradient. For nonnegative quantities, $A\asymp B$ means that $A\le CB$ and $B\le CA$ with an absolute constant $C$.

\section{Setting and main results}\label{sec:results}

\subsection{Assumptions and the oracle model}

\begin{assumption}\label{ass:main}
The functions $f:\R^{d_x}\to\R$ and $g:\R^{d_y}\to\R$ are continuously differentiable, $\mu_x$- and $\mu_y$-strongly convex, and their gradients are $L_f$- and $L_g$-Lipschitz, where $0<\mu_x\le L_f$ and $0<\mu_y\le L_g$. The function $G:\R^{d_x}\times\R^{d_y}\to\R$ is continuously differentiable, convex in $x$ for every $y$ and concave in $y$ for every $x$, and for all $z=(x,y)$ and $z'=(x',y')$
\begin{equation}\label{eq:block}
\begin{aligned}
 \norm{\grad_xG(z)-\grad_xG(z')}&\le L_{xx}\norm{x-x'}+L_{xy}\norm{y-y'},\\
 \norm{\grad_yG(z)-\grad_yG(z')}&\le L_{xy}\norm{x-x'}+L_{yy}\norm{y-y'}
\end{aligned}
\end{equation}
with constants $L_{xx},L_{yy},L_{xy}\ge0$.
\end{assumption}

For twice differentiable $G$, condition \eqref{eq:block} holds when the operator norms of the blocks $\grad^2_{xx}G$, $\grad^2_{yy}G$ and $\grad^2_{xy}G$ of the Hessian are bounded by $L_{xx}$, $L_{yy}$ and $L_{xy}$. Under Assumption~\ref{ass:main} the saddle point $z^*=(x^*,y^*)$ exists and is unique (Appendix~\ref{app:norm}). Bilinear coupling $G(x,y)=\ip{y}{Bx}$ corresponds to $L_{xx}=L_{yy}=0$ and $L_{xy}=\norm{B}_{\op}$.

\parhead{Oracles and algorithms.}
A method has access to three oracles. Given a point of its choice, they return
\[
 \grad f(x),\qquad \grad g(y),\qquad \PhiG(x,y)=\bigl(\grad_xG(x,y),\,-\grad_yG(x,y)\bigr),
\]
respectively. A deterministic method starts from a given point $z^0$. In every round it chooses one oracle and a query point as a function of all answers received so far, and after finitely many rounds it stops and returns a point $z_{\out}$. The query points are arbitrary; in particular we do not require them to lie in the linear span of previous answers. A randomized method may in addition use a random seed that is independent of the problem instance. The numbers of calls are denoted by $N_f$, $N_g$ and $N_G$. Our algorithm needs upper bounds on the constants of Assumption~\ref{ass:main}, and it uses neither function values nor proximal operators.

\parhead{Accuracy.}
With $\norm{z}_\mu^2=\mu_x\sq x+\mu_y\sq y$, a point $z_{\out}$ is called $\eps$-accurate, $0<\eps<1$, if
\begin{equation}\label{eq:accuracy}
 \norm{z_{\out}-z^*}_\mu\le\eps\,\norm{z^0-z^*}_\mu .
\end{equation}
The weights make the criterion invariant under separate rescalings of $x$ and $y$. For $\mu_x=\mu_y$ it is the usual relative Euclidean accuracy.

\subsection{Three oracles: optimal complexity separation}

Recall the condition numbers \eqref{eq:kappas} and the quantity $\KG$ from \eqref{eq:KG}.

\begin{theorem}[Upper bounds]\label{thm:upper}
Under Assumption~\ref{ass:main} there is a deterministic method which for every $\eps\in(0,1)$ returns an $\eps$-accurate point after at most
\[
 N_f\le C\sqrt{\kf}\,\Bigl\lceil\log_2\frac1\eps\Bigr\rceil,\qquad
 N_g\le C\sqrt{\kg}\,\Bigl\lceil\log_2\frac1\eps\Bigr\rceil,\qquad
 N_G\le C\,(1+\KG)\,\Bigl\lceil\log_2\frac1\eps\Bigr\rceil
\]
calls of the three oracles, where $C$ is an absolute constant. The three bounds hold simultaneously.
\end{theorem}

The method is described in Section~\ref{sec:alg}. For fixed $\mu_x,\mu_y$ each upper bound involves only the smoothness constants of the corresponding term. If, say, $L_f$ grows while the other constants stay fixed, only the number of gradients of $f$ grows. A method that evaluates the three gradients at every iteration cannot have this property.

\begin{theorem}[Lower bounds]\label{thm:lower}
Let $0<\eps\le\frac12$, and let the constants satisfy the inequalities of Assumption~\ref{ass:main}. Consider any deterministic method that returns an $\eps$-accurate point for every instance satisfying Assumption~\ref{ass:main} with these constants, in all dimensions. There is an absolute constant $c_0>0$ such that the following holds.
\begin{enumerate}[label=(\alph*),leftmargin=2em,itemsep=1pt,topsep=2pt]
\item \emph{Coupling.} There is an instance with $f(x)=\frac{\mu_x}2\sq x$ and $g(y)=\frac{\mu_y}2\sq y$ on which $N_G\ge c_0(1+\KG)$. If $\max\{1+\kxx,1+\kyy,\kxy\}\ge4$, there is such an instance with $N_G\ge c_0\,(1+\KG)\log\frac1\eps$.
\item \emph{Composite terms.} There is an instance with $G=0$ and $g(y)=\frac{\mu_y}2\sq y$ on which $N_f\ge c_0\sqrt{\kf}$, and, if $\kf\ge4$, one with $N_f\ge c_0\sqrt{\kf}\log\frac1\eps$. The symmetric statement holds for $N_g$.
\end{enumerate}
In each case the functions that are specified explicitly are known to the method, so that calls of the other two oracles give no information. The hard instances are infinitely differentiable. The same bounds hold for randomized methods if $N_f,N_g,N_G$ denote expected numbers of calls and the method is only required to succeed with probability $\frac23$ on every instance.
\end{theorem}

The bounds match up to absolute factors for halving the distance. For general $\eps$, the logarithmic lower bound applies separately to each oracle under the corresponding condition in Theorem~\ref{thm:lower}. To see the effect on running time, let $\tau_f,\tau_g,\tau_G$ be the costs of the three calls and put
\[
 d_f=\kf,\quad d_g=\kg,\quad d_G=\max\{1+\kxx,1+\kyy,\kxy\},\qquad
 \ell(d)=\begin{cases}\log(1/\eps),&d\ge4,\\1,&d<4.\end{cases}
\]
The worst-case running time (in expectation for randomized methods) is at least
\[
 \frac{c_0}3\Bigl(\tau_f\sqrt{\kf}\,\ell(d_f)+\tau_g\sqrt{\kg}\,\ell(d_g)
       +\tau_G(1+\KG)\,\ell(d_G)\Bigr).
\]
Indeed, it is at least the maximum of the three individual lower bounds, hence at least their average. The hard instances can differ, whereas Theorem~\ref{thm:upper} gives all three upper bounds on every instance.

\begin{figure}[!ht]
\centering
\includegraphics[width=\linewidth]{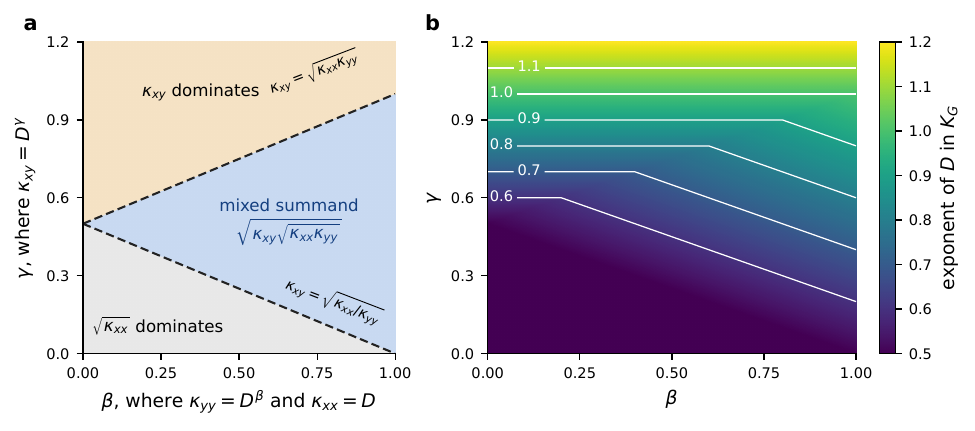}
\caption{The three regimes of the coupling complexity $\KG$ for $\kxx=D$, $\kyy=D^{\beta}$ and $\kxy=D^{\gamma}$. (a) The dominant summand; the mixed summand dominates between the two dashed lines, which are the boundaries in \eqref{eq:regime}. (b) The exponent of $D$ in $\KG$ in the same coordinates.}
\label{fig:regimes}
\end{figure}

\parhead{When does the mixed summand matter?}
Since $\max\{u,v,w\}\le u+v+w\le3\max\{u,v,w\}$, the quantity $\KG$ is of the order of its largest summand. Assume $\kxx\ge\kyy>0$. The mixed summand $\sqrt{\kxy\sqrt{\kxx\kyy}}$ exceeds the other two exactly when
\begin{equation}\label{eq:regime}
 \sqrt{\frac{\kxx}{\kyy}}<\kxy<\sqrt{\kxx\kyy},
\end{equation}
as illustrated in Figure~\ref{fig:regimes}. When $\kyy=0$ the mixed term vanishes. For $\kxx\ge\kyy\ge0$ and $\kxx>0$, the largest relative increase over the first two terms is
\[
 \max_{\kxy\ge0}\frac{\KG}{\sqrt{\kxx}+\kxy}=1+\frac12\kyy^{1/4}.
\]
Indeed, $\sqrt{\kxx}+\kxy\ge2\kxx^{1/4}\sqrt{\kxy}$, with equality at $\kxy=\sqrt{\kxx}$.

\subsection{A single oracle for the whole objective}\label{sec:single}

Suppose now that only $F$ is given. Let $\cF(\mu_x,\mu_y,L_x,L_y,L_{xy})$ be the class of continuously differentiable functions $F$ that are $\mu_x$-strongly convex in $x$, $\mu_y$-strongly concave in $y$, and satisfy \eqref{eq:block} with $F$ in place of $G$ and with constants $L_x,L_y,L_{xy}$, where $L_x\ge\mu_x$, $L_y\ge\mu_y$ and $L_{xy}\ge0$. This is the class studied by \citet{ZHZ} and \citet{WL}. One call of the oracle returns $\bigl(\grad_xF(z),-\grad_yF(z)\bigr)$. Put
\begin{equation}\label{eq:KF}
 \kx=\frac{L_x}{\mu_x},\qquad \ky=\frac{L_y}{\mu_y},\qquad \kxy=\frac{L_{xy}}{\sqrt{\mu_x\mu_y}},\qquad
 \KF=\sqrt{\kx+\ky+\kxy\sqrt{\kx\ky}+\kxy^2}.
\end{equation}

\begin{theorem}[Single oracle]\label{thm:single}
For every choice of admissible constants, the smallest number of oracle calls that guarantees a $\frac12$-accurate point for all $F\in\cF(\mu_x,\mu_y,L_x,L_y,L_{xy})$ in all dimensions is $\Theta(\KF)$. If $\max\{\kx,\ky,\kxy\}\ge4$, the smallest number of calls that guarantees an $\eps$-accurate point is
\[
 \Theta\Bigl(\KF\log\frac1\eps\Bigr),\qquad 0<\eps\le\tfrac12 .
\]
Both statements hold for deterministic methods and for randomized methods in the sense of Theorem~\ref{thm:lower}, and the lower bounds remain valid if every call also returns the value $F(z)$.
\end{theorem}

\begin{proof}[Reduction to Theorems~\ref{thm:upper} and~\ref{thm:lower}]
Write $F=f+G-g$ with $f(x)=\frac{\mu_x}2\sq x$ and $g(y)=\frac{\mu_y}2\sq y$. By Lemma~\ref{lem:rem}, $G$ is convex--concave and satisfies \eqref{eq:block} with $L_{xx}=L_x-\mu_x$, $L_{yy}=L_y-\mu_y$ and the same $L_{xy}$; conversely, adding the two quadratic functions to such a $G$ gives a member of $\cF$. The answers of the oracles for $F$ and for $G$ differ by the known vector $(\mu_xx,\mu_yy)$, so each oracle simulates the other at the same cost. With $\kxx=\kx-1$ and $\kyy=\ky-1$,
\[
 \kxy\sqrt{\kxx\kyy}\;\le\;\kxy\sqrt{\kx\ky}\;\le\;\kxy\sqrt{\kxx\kyy}+\tfrac12\bigl(1+\kxx+\kyy+\kxy^2\bigr),
\]
where the second inequality uses $\sqrt{(1+u)(1+v)}\le\sqrt{uv}+\sqrt{1+u+v}$ and the inequality between the arithmetic and the geometric mean. Hence $\KF\asymp1+\KG$, and the claim follows from the bounds for the coupling oracle in Theorems~\ref{thm:upper} and~\ref{thm:lower}(a).
\end{proof}

By the inequality $\max\{u,v\}\le u+v\le2\max\{u,v\}$, the bound $\KF$ agrees up to the factor $\sqrt2$ with $\sqrt{\kx+\ky+\max\{\kxy\sqrt{\kx\ky},\kxy^2\}}$, which is the rescaled form of the bound of \citet{WL} discussed in Section~\ref{sec:related}. Their accuracy criterion is the Euclidean distance to the saddle point. The lower bound holds for this criterion as well.

\begin{corollary}[Euclidean accuracy]\label{cor:euclid}
In the setting of Theorem~\ref{thm:single}, fix the starting point $z^0=0$ and a number $R>0$, and consider the instances with $\norm{z^*}=R$. For every $0<\delta\le\frac R2$, any deterministic or randomized method that guarantees $\norm{z_{\out}-z^*}\le\delta$ needs $\Omega(\KF)$ calls, and $\Omega\bigl(\KF\log\frac R\delta\bigr)$ calls if $\max\{\kx,\ky,\kxy\}\ge4$.
\end{corollary}

\begin{corollary}[A single smoothness constant]\label{cor:common}
Let $L=\max\{L_x,L_y,L_{xy}\}$. A $\frac12$-accurate point can be found with $O\bigl(L/\sqrt{\mu_x\mu_y}\bigr)$ calls, and this order is optimal on the class with $L_x=L_y=L_{xy}=L$.
\end{corollary}

\begin{proof}
Since $\kx,\ky\ge1$ we have $\kx+\ky\le2\kx\ky$, so $\KF\le\sqrt2\bigl(\sqrt{\kx\ky}+\kxy\bigr)\le2\sqrt2\,L/\sqrt{\mu_x\mu_y}$. If the three constants equal $L$, then $\KF\ge\kxy=L/\sqrt{\mu_x\mu_y}$.
\end{proof}

Corollary~\ref{cor:common} recovers the optimal rate of \citet{KG}. It also shows why a single smoothness constant hides the phenomenon studied here: for $L_x=L_y=L_{xy}$ the mixed summand never dominates. A common constant for the coupling alone is a different matter. For $\mu_x=D\ge1$, $\mu_y=1$, $L_{xx}=L_{xy}=0$ and $L_{yy}=\sqrt D$ the largest constant of $G$ divided by $\sqrt{\mu_x\mu_y}$ equals one, while Theorems~\ref{thm:upper} and~\ref{thm:lower} give the order $\KG=D^{1/4}$ for the coupling oracle.

\parhead{Why keep the oracles separate?}
Take $\mu_x=\mu_y=1$ and consider two classes with the same constants of the whole objective, $L_x=L_y=D$ and $L_{xy}=\sqrt D$. In the first class the curvature sits in the composite terms: $L_f=L_g=D-1$ and $L_{xx}=L_{yy}=1$. Theorem~\ref{thm:upper} then gives $O(\sqrt D)$ calls of every oracle. In the second class it sits in the coupling: $L_f=L_g=1$ and $L_{xx}=L_{yy}=D-1$, and the number of coupling gradients is necessarily of order $D^{3/4}$. The constants of $F$ do not distinguish the two situations; the three-oracle model does.

\section{The algorithm}\label{sec:alg}

This section describes the method of Theorem~\ref{thm:upper}. It combines three ingredients: an accelerated proximal step that regularizes the two players at different scales (Section~\ref{sec:outer}), a way to solve the inner problems to a \emph{relative} accuracy without logarithmic overhead (Section~\ref{sec:relres}), and a balancing rule which decides how the scales are distributed over the levels of a short recursion (Section~\ref{sec:balance}). Full proofs are given in Appendix~\ref{app:upper}.

\subsection{Normalization}\label{sec:normalization}

Replacing $x$ by $\sqrt{\mu_x}\,x$ and $y$ by $\sqrt{\mu_y}\,y$ turns $\norm\cdot_\mu$ into the Euclidean norm and both strong convexity parameters into one, and it does not change the number of oracle calls. We keep the notation $f,g,G$ for the transformed functions and write
\begin{equation}\label{eq:normal}
 f(x)=\tfrac12\sq x+p(x),\qquad g(y)=\tfrac12\sq y+q(y),\qquad
 E(z)=z+\bigl(\grad p(x),\grad q(y)\bigr)+\PhiG(z).
\end{equation}
The remainders $p$ and $q$ are convex and smooth with constants $P=\kf-1$ and $Q=\kg-1$ (Lemma~\ref{lem:rem}), and $G$ satisfies \eqref{eq:block} with the constants
\begin{equation}\label{eq:XYc}
 X=\kxx,\qquad Y=\kyy,\qquad c=\kxy .
\end{equation}
The field $E$ is $1$-strongly monotone, and its unique zero is the saddle point $z^*$. All subproblems that appear below have the same form, with an additional known constant vector in $E$ and with other values of $(P,Q,X,Y,c)$; we call such a problem \emph{normalized}. Known affine terms are included in $\beta$, or equivalently added to $p,q$ at no oracle cost. An oracle whose answer has been replaced by a stored vector is called \emph{inactive}; its contribution is included in the known vector and the algorithm makes no further calls to it.

\subsection{An asymmetric accelerated step}\label{sec:outer}

Let $n\ge1$ be a parameter, and put
\begin{equation}\label{eq:Bk}
 B=64n^2,\qquad k=\bigl\lceil4\sqrt B\,\bigr\rceil=\lceil32n\rceil,\qquad A_i=\frac{i(i+1)}2,\qquad \alpha_i=\frac{i}{A_i}.
\end{equation}
Algorithm~\ref{alg:outer} performs $k$ proximal steps. In step $i$ the variable $x$ is regularized with the small coefficient $B/A_i$ and the variable $y$ with the large coefficient $B$, around the centres $u_{i-1}$ and $h_i$. Each of the terms $p$ and $q$ is treated in one of two ways. An \emph{explicit} term is linearized: its gradient is evaluated once per step, before the inner problem is solved. An \emph{implicit} term is kept inside the inner problem. The step asks for an approximate saddle point $(x_i,y_i)$ of the regularized function
\begin{equation}\label{eq:Psi}
\begin{aligned}
 \Psi_i(x,y)={}&\tfrac12\sq x+G(x,y)-\tfrac12\sq y
   -\frac{A_{i-1}}{A_i}\ip{w_{i-1}}{x}+\pi_i(x)-\chi_i(y)\\
   &+\frac{B}{2A_i}\sq{x-u_{i-1}}-\frac B2\sq{y-h_i},
\end{aligned}
\end{equation}
where $\pi_i(x)=\alpha_i\ip{a_i}{x}$ if $p$ is explicit and $\pi_i(x)=p\bigl((1-\alpha_i)\bar x_{i-1}+\alpha_ix\bigr)$ if $p$ is implicit, and $\chi_i(y)=\ip{b_i}{y}$ or $\chi_i(y)=q(y)$, respectively. Let $D_i=(D_i^x,D_i^y)=(\grad_x\Psi_i,-\grad_y\Psi_i)$ be the saddle field of $\Psi_i$. The required accuracy is
\begin{equation}\label{eq:inner}
 \frac{A_i}{B}\sq{D_i^x(x_i,y_i)}+\frac1B\sq{D_i^y(x_i,y_i)}
 \;\le\;\frac1{256}\Bigl(\frac{B}{A_i}\sq{x_i-u_{i-1}}+B\sq{y_i-h_i}\Bigr).
\end{equation}
In other words, the residual has to be small relative to the distance to the proximal centre, in the norms induced by the regularization. Condition \eqref{eq:inner} can be verified by the method itself, and no knowledge of the exact inner solution is needed.

\begin{algorithm}[!ht]
\caption{Asymmetric accelerated step for a normalized problem}\label{alg:outer}
\begin{algorithmic}[1]
\Require starting point $z^0=(x^0,y^0)$; parameter $n\ge1$; for each active term $p$, $q$ the choice explicit or implicit
\State $B\gets64n^2$,\quad $k\gets\lceil32n\rceil$,\quad $\bar x_0\gets x^0$,\; $u_0\gets x^0$,\; $y_0\gets y^0$,\; $v_0\gets y^0$,\; $w_0\gets0$,\; $A_0\gets0$
\For{$i=1,\dots,k$}
  \State $A_i\gets\frac{i(i+1)}2$,\quad $\alpha_i\gets\frac i{A_i}$,\quad $h_i\gets(1-\alpha_i)y_{i-1}+\alpha_iv_{i-1}$
  \State if $p$ is explicit: $a_i\gets\grad p\bigl((1-\alpha_i)\bar x_{i-1}+\alpha_iu_{i-1}\bigr)$;\quad if $q$ is explicit: $b_i\gets\grad q(h_i)$
  \State find $(x_i,y_i)$ that satisfies \eqref{eq:inner} for the function $\Psi_i$ of \eqref{eq:Psi} \Comment{inner problem}
  \State $\bar x_i\gets(1-\alpha_i)\bar x_{i-1}+\alpha_ix_i$
  \State if $p$ is implicit: $a_i\gets\grad p(\bar x_i)$;\quad if $q$ is implicit: $b_i\gets\grad q(y_i)$
  \State $w_i\gets x_i+\grad_xG(x_i,y_i)$,\quad $d_i\gets y_i+b_i-\grad_yG(x_i,y_i)$
  \State $u_i\gets u_{i-1}-\frac1B\bigl(A_iw_i-A_{i-1}w_{i-1}+i\,a_i\bigr)$,\quad $v_i\gets v_{i-1}-\frac{i}{2B}\,d_i$
\EndFor
\State \Return $(\bar x_k,y_k)$
\end{algorithmic}
\end{algorithm}

\begin{lemma}[Outer contraction]\label{lem:energy}
Let $n\ge1$, and suppose that every explicit term has smoothness constant at most $n^2$ and that \eqref{eq:inner} holds in every step of Algorithm~\ref{alg:outer}. Then its output satisfies
\[
 \norm{(\bar x_k,y_k)-z^*}\le\tfrac12\norm{z^0-z^*}.
\]
\end{lemma}

The proof (Appendix~\ref{app:energy}) uses a potential built from the partial conjugate of $\frac12\sq x+G(x,y)$ in $x$. The asymmetry of the regularization is the reason why the $x$-iterates are averaged and the last $y$-iterate is returned. Note that an implicit term enters the proof only through convexity, and an explicit term only through its quadratic upper bound at the point where its gradient was evaluated. We return to this observation in Section~\ref{sec:ext}.

What does a step gain? After the change of variables that makes the two regularization coefficients equal to one, the inner problem is again a normalized problem. Table~\ref{tab:inner} lists its constants. The cross constant is divided by $n$ and the diagonal constant of the strongly regularized player by $n^2$, while the diagonal constant of the weakly regularized player is not reduced. An explicit term costs one gradient per step, that is $k\le33n$ gradients in total, and an implicit term is passed on with its constant divided by $n^2$.

\begin{table}[!ht]
\centering
\caption{Constants of the inner problems of Algorithm~\ref{alg:outer} with parameter $n$, after rescaling to a normalized problem (Lemma~\ref{lem:innerparams}).}
\label{tab:inner}
\small
\renewcommand{\arraystretch}{1.35}
\begin{tabular*}{0.86\linewidth}{@{\extracolsep{\fill}}lcc@{}}
\toprule
Constant & given problem & inner problem, at most \\
\midrule
smoothness of an implicit $p$ & $P$ & $P/(32n^2)$ \\
smoothness of an implicit $q$ & $Q$ & $Q/(64n^2)$ \\
diagonal constant in $x$ & $X$ & $9(1+X)$ \\
diagonal constant in $y$ & $Y$ & $(1+Y)/(64n^2)$ \\
cross constant & $c$ & $c/n$ \\
\bottomrule
\end{tabular*}
\end{table}

\subsection{Relative accuracy without logarithms}\label{sec:relres}

Condition \eqref{eq:inner} asks for a point $v$ whose residual $\norm{E(v)}$ is small compared with its distance $\norm{v-u}$ to the starting point $u$. A method that only halves the distance to the solution does not give this directly: the bound $\norm{E(v)}\le L_E\norm{v-z^*}$ with the Lipschitz constant $L_E$ of $E$ would require about $\log_2L_E$ halvings, and these logarithms would accumulate over the levels of the recursion. We avoid them with the accumulative regularization of \citet{LOZ}, adapted to several oracles.

Algorithm~\ref{alg:relres} works with a sequence of fields $E_j$. At level $j$ the coefficient of the identity is $m_j=2^j$. The current field is solved to a fixed accuracy by thirteen halvings, the regularization is doubled around the point just found, and every component whose Lipschitz constant has dropped below $2m_j$ is frozen, that is, replaced by its value at this point. When all components are frozen, the remaining field is affine and its zero is returned.

\begin{algorithm}[!ht]
\caption{From halving the distance to a relative residual}\label{alg:relres}
\begin{algorithmic}[1]
\Require normalized field $E(z)=z+\beta+\sum_{a\in I}C_a(z)$ with active components $C_a$, $a\in I\subseteq\{p,q,G\}$, with Lipschitz constants $L_a$; starting point $u$; a routine that halves the distance to the zero of a normalized field
\State $\beta_0\gets\beta$,\quad $I_0\gets I$,\quad $b_{-1}\gets u$
\For{$j=0,1,2,\dots$}
  \State $m_j\gets2^j$,\quad $E_j(z)\gets m_jz+\beta_j+\sum_{a\in I_j}C_a(z)$
  \If{$I_j=\emptyset$} \Return $v=-\beta_j/m_j$ \EndIf
  \State $b_j\gets$ result of thirteen halvings for the field $E_j/m_j$, started at $b_{j-1}$
  \State $S_j\gets\{a\in I_j:\ L_a\le2m_j\}$;\quad evaluate $C_a(b_j)$ for $a\in S_j$
  \State $\beta_{j+1}\gets\beta_j-m_jb_j+\sum_{a\in S_j}C_a(b_j)$,\quad $I_{j+1}\gets I_j\setminus S_j$
\EndFor
\end{algorithmic}
\end{algorithm}

\needspace{7\baselineskip}
\begin{lemma}[From distance to residual]\label{lem:reslemma}
Suppose that the halving routine uses at most $H\,W_a$ calls of each active oracle $a$, where $H\ge1$ and $W_a$ are the weights \eqref{eq:weights} of the field it is applied to. Then Algorithm~\ref{alg:relres} returns a point $v$ with
\begin{equation}\label{eq:res}
 \norm{E(v)}\le\tfrac1{16}\norm{v-u}
\end{equation}
after at most $79\,H\,W_a$ calls of each active oracle, with the weights $W_a$ of the field $E$.
\end{lemma}

The reason is that at level $j$ the Lipschitz constants are divided by $m_j$, so the weights decrease like $2^{-j/2}$ and their sum is dominated by the first level. In the variables that equalize the regularization coefficients, condition \eqref{eq:inner} is exactly \eqref{eq:res} for the inner problem, started at the proximal centre.

\subsection{Balancing the levels}\label{sec:balance}

It remains to choose the parameter $n$ and to organize the recursion. For real numbers $s,t\ge1$ with $st=\max\{1,c\}$ we assign to a normalized problem the weights
\begin{equation}\label{eq:weights}
 W_p=\sqrt{1+P},\qquad W_q=\sqrt{1+Q},\qquad \BG(s,t)=st+t\sqrt X+s\sqrt Y .
\end{equation}
The numbers $s$ and $t$ say how the cross constant will be split between two applications of Algorithm~\ref{alg:outer}, one in which $y$ and one in which $x$ is the strongly regularized player.

\begin{proposition}[Weighted bound]\label{prop:weighted}
Let $s,t\ge1$ with $st=\max\{1,c\}$. The distance to the saddle point of a normalized problem can be halved with at most $C\,W_a$ calls of each active oracle $a\in\{p,q,G\}$, where $W_a$ are the weights \eqref{eq:weights} and $C$ is an absolute constant.
\end{proposition}

The corresponding procedure is Algorithm~\ref{alg:halve}. If $c\le1$, the two players are almost decoupled: freezing the variable of the other player in each partial gradient of $G$ leaves two minimization problems, which are solved by accelerated gradient steps with separate counts for their two smooth terms, and a correction step accounts for the frozen variable (Lemma~\ref{lem:smallcross}). If $c>1$, one application of Algorithm~\ref{alg:outer} is made with
\begin{equation}\label{eq:choose}
 n=\min\bigl\{t,\ \sqrt{1+P},\ \sqrt{1+Q}\bigr\},
\end{equation}
where the minimum is taken over the active terms only, and a term is explicit when it attains the minimum. Each inner problem is solved by Algorithm~\ref{alg:relres}, which calls Algorithm~\ref{alg:halve} recursively. By Table~\ref{tab:inner}, every weight of the inner problem is at most a constant times $\frac1n$ of the corresponding outer weight, so that the $O(n)$ steps of the outer loop cost $O(W_a)$ calls in total. Moreover, each level either reduces one of the factors $s,t$ to one or makes one of the terms $p,q$ inactive. Hence the recursion has depth at most four.

\begin{algorithm}[!ht]
\caption{\textsc{Halve}: halving the distance for a normalized problem with factors $s,t$}\label{alg:halve}
\begin{algorithmic}[1]
\Require normalized problem with constants $(P,Q,X,Y,c)$; $s,t\ge1$ with $st=\max\{1,c\}$; point $z^0$
\If{$s=t=1$}
  \State starting from $b=z^0$, repeat twelve times: compute $v$ with $\norm{\grad\psi_b(v)}\le\frac9{16}\norm{v-b}$ for the decoupled function $\psi_b$ of \eqref{eq:psi} by Algorithm~\ref{alg:relres}, and set $b\gets b-\frac18E(v)$
  \State \Return $b$
\EndIf
\State if $t=1$: exchange the players and the factors $s,t$, and change the sign of the objective
\State choose $n$ by \eqref{eq:choose}; a term is explicit if it attains the minimum and implicit otherwise
\State run Algorithm~\ref{alg:outer}; solve each inner problem by Algorithm~\ref{alg:relres}, whose halving routine is \textsc{Halve} applied to the rescaled inner problem with cross constant $c'$ and factors $s'=\min\{s,\max\{1,c'\}\}$, $t'=\max\{1,c'\}/s'$
\State \Return the output of Algorithm~\ref{alg:outer}, in the original order of the players
\end{algorithmic}
\end{algorithm}

\needspace{9\baselineskip}
\parhead{The choice of $s$ and $t$.}
For $X,Y>0$, without the constraints $s,t\ge1$ the two terms $t\sqrt X$ and $s\sqrt Y$ of $\BG$ would be balanced by $t/s=\sqrt{Y/X}$, which gives $\BG=\max\{1,c\}+2\sqrt{\max\{1,c\}\sqrt{XY}}$. This is where the mixed summand of \eqref{eq:KG} comes from. To respect the constraints we take
\begin{equation}\label{eq:st}
 t=\max\Bigl\{1,\ \frac{\max\{1,c\}\sqrt Y}{1+\KG}\Bigr\},\qquad s=\frac{\max\{1,c\}}{t},
\end{equation}
and obtain $\BG(s,t)\le3(1+\KG)$ (Lemma~\ref{lem:stchoice}). Theorem~\ref{thm:upper} follows: run \textsc{Halve} with these factors $\lceil\log_2\frac1\eps\rceil$ times, each time starting from the previous output.

\begin{figure}[!ht]
\centering
\begin{tikzpicture}[font=\small,>=Stealth,
  box/.style={draw,rounded corners=2pt,align=center,inner sep=4pt,minimum height=1.05cm},
  lab/.style={align=center,font=\footnotesize}]
\node[box,minimum width=3.6cm] (l1) at (0,0) {Algorithm~\ref{alg:outer}\\ $y$ strongly regularized};
\node[box,minimum width=3.6cm] (l2) at (5.2,0) {Algorithm~\ref{alg:outer}\\ players exchanged};
\node[box,minimum width=3.6cm] (l3) at (10.4,0) {decoupled problems\\ accelerated gradient steps};
\draw[->,thick] (l1) -- node[above,lab]{inner} node[below,lab]{problem} (l2);
\draw[->,thick] (l2) -- node[above,lab]{inner} node[below,lab]{problem} (l3);
\node[lab] at (0,1.05) {constants $(X,Y,c)$};
\node[lab] at (0,-1.05) {$(D,\ D,\ \sqrt D)$};
\node[lab] at (5.2,-1.05) {$(D,\ \sqrt D,\ D^{1/4})$};
\node[lab] at (10.4,-1.05) {$(\sqrt D,\ \sqrt D,\ 1)$};
\node[lab] at (0,-1.75) {$O(D^{1/4})$ steps};
\node[lab] at (5.2,-1.75) {$O(D^{1/4})$ steps};
\node[lab] at (10.4,-1.75) {$O(D^{1/4})$ gradients};
\node[lab] at (2.6,-1.75) {$\times$};
\node[lab] at (7.8,-1.75) {$\times$};
\node[lab] at (12.95,-1.75) {$=\ O(D^{3/4})$};
\end{tikzpicture}
\caption{The three levels of the recursion for $X=Y=D$, $c=\sqrt D$ and quadratic $f,g$. The triples give the orders of the two diagonal constants in the original $(x,y)$ order and of the cross constant. The last row gives the cost at each level. Between the levels, Algorithm~\ref{alg:relres} turns halvings of the distance into the relative accuracy \eqref{eq:inner} at the cost of a constant factor.}
\label{fig:levels}
\end{figure}
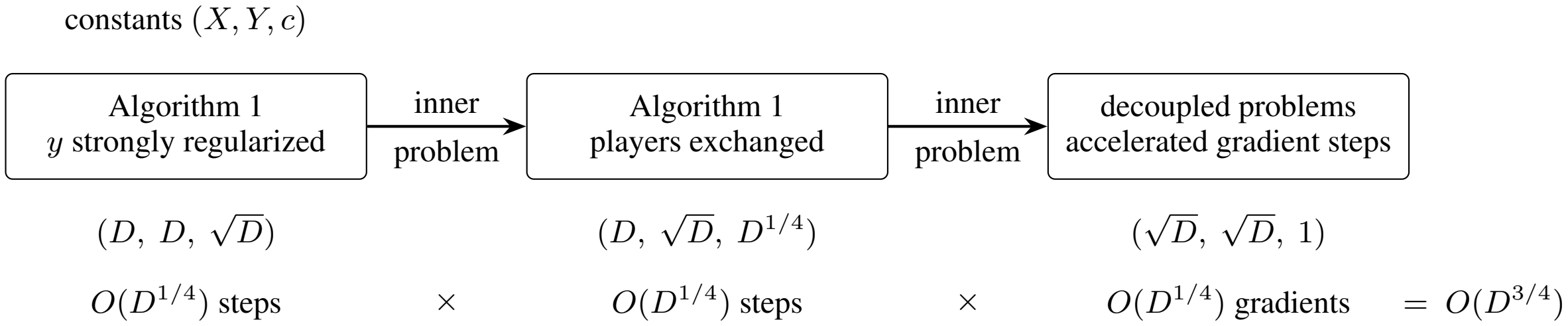

\parhead{An example.}
Let $f$ and $g$ be the known quadratic functions $\frac12\sq\cdot$, and let $X=Y=D$ and $c=\sqrt D$. Both remainders vanish, so $p$ and $q$ are inactive in \eqref{eq:choose}. Then $s=t=D^{1/4}$ up to constants, and the recursion has three levels, shown in Figure~\ref{fig:levels}. The first level uses $n\asymp D^{1/4}$ and leaves inner problems with constants of order $(D,\sqrt D,D^{1/4})$. After the exchange of the players, the second level again uses $n\asymp D^{1/4}$ and leaves constants of order $(\sqrt D,\sqrt D,1)$. The third level is decoupled, and accelerated gradient steps solve its two minimization problems with $O(D^{1/4})$ gradients. The total is $O(D^{3/4})$ coupling gradients per halving, in agreement with $\KG\asymp D^{3/4}$.

\parhead{Constants.}
The constant $C$ of Proposition~\ref{prop:weighted} obtained from the proof is very large, since every level of the recursion and every use of Lemma~\ref{lem:reslemma} multiplies it by a fixed factor. In an implementation the inner loops can be stopped as soon as the verifiable condition \eqref{eq:inner} holds; Section~\ref{sec:exp} reports the resulting numbers of calls.

\section{Lower bounds}\label{sec:lower}

We now explain why the bounds of Theorem~\ref{thm:upper} cannot be improved. By the reduction in the proof of Theorem~\ref{thm:single}, the coupling lower bound for halving is equivalent to a lower bound of order $\KF$ for the single-oracle class $\cF(\mu_x,\mu_y,L_x,L_y,L_{xy})$. After normalization we may assume $\mu_x=\mu_y=1$. Since
\[
 \KF\asymp\max\Bigl\{\sqrt{\max\{\kx,\ky\}},\ \kxy,\ \sqrt{\kxy\sqrt{\kx\ky}}\Bigr\},
\]
it suffices to exhibit one family of hard instances for each of the three quantities. For the first two, quadratic instances in the spirit of \citet{Nesterov2018} and \citet{ZHZ} are enough (Section~\ref{sec:quadchains}). The third requires a new, non-quadratic construction, which occupies most of this section. Proofs are given in Appendices~\ref{app:lower} and~\ref{app:random}.

\subsection{Zero-chains and the role of nonlinearity}\label{sec:zerochain}

Let $H=(\grad_xF,-\grad_yF)$ denote the saddle field. For $i\ge0$ let $Q_i$ be the set of points $(x,y)$ whose coordinates with indices larger than $i$ vanish in both blocks, and let $Q_{-1}=\{0\}$. We say that $F$ is a \emph{zero-chain} if
\begin{equation}\label{eq:zerochain}
 H(Q_i)\subseteq Q_{i+1}\qquad\text{for all } i\ge-1 .
\end{equation}
A method that starts at the origin and only forms linear combinations of the vectors it has received then discovers at most one new coordinate per oracle call. If the saddle point has a slowly decaying tail of coordinates, many calls are needed.

\begin{figure}[!ht]
\centering
\begin{tikzpicture}[x=0.67cm,y=1cm,font=\small]
\node[anchor=east] at (-.6,1.45) {at a query};
\draw[gray] (0,1.45)--(16,1.45);
\draw[very thick] (0,1.45)--(5,1.45);
\foreach \i in {0,...,5} \fill (\i,1.45) circle (2.1pt);
\foreach \i in {7,...,16} \draw[fill=white,black!55] (\i,1.45) circle (1.7pt);
\draw[thick,fill=white] (6,1.45) circle (3.5pt);
\fill (6,1.45) circle (1.25pt);
\draw[thin] (0,1.65)--(0,1.73)--(5,1.73)--(5,1.65);
\node[above] at (2.5,1.73) {support of the query};
\draw[<-] (6.12,1.57)--(6.7,1.95)--(7.05,1.95) node[right] {the only position that can become nonzero};
\node[below] at (5,1.42) {$i$};
\node[below] at (6,1.42) {$i+1$};
\node[anchor=east] at (-.6,0) {at the saddle point};
\draw[thin] (0,0)--(16,0);
\foreach \i in {0,...,16} \fill (\i,0) circle (1.3pt);
\foreach \i/\j/\lab in {0/4/1,4/8/2,8/12/3,12/16/4}{
 \draw[thick] (\i,0) to[bend left=27] node[above,midway] {link $\lab$} (\j,0);}
\foreach \i/\j in {0/0,4/1,8/2,12/3,16/4}{
 \fill (\i,0) circle (3pt);
 \node[below=2pt] at (\i,0) {$h_{\j}$};}
\end{tikzpicture}
\caption{The nonlinear chain. Each position carries one coordinate of $x$ and one of $y$. Top: for a query supported on positions $0,\dots,i$ the gradient vanishes beyond position $i+1$, so a span method starting at zero can discover at most one new position per call. Bottom: at the saddle point, positions that are $r$ steps apart (here $r=4$) interact directly through bilinear links, and the coordinates at the endpoints of the links have the geometrically decaying values $h_j$.}
\label{fig:chain}
\end{figure}
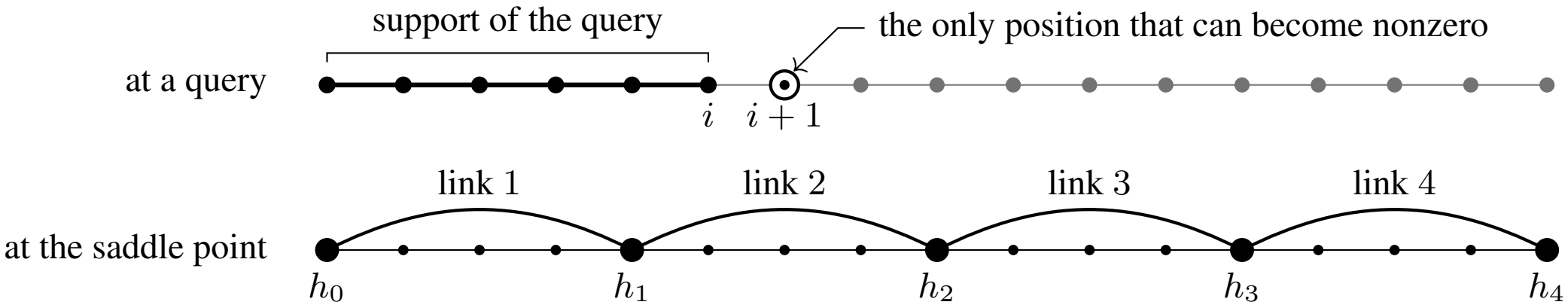

For a quadratic $F$, property \eqref{eq:zerochain} means that the Hessian is block tridiagonal in the layers $(x_i,y_i)$ and the linear term is supported at position zero. Thus only neighbouring layers interact directly. This limits how slowly its coordinates can decay for given constants and leads to the bound $\sqrt{\kx+\ky+\kxy^2}$. To go beyond it we need interactions between coordinates that are far apart in the chain. For a bilinear interaction this is incompatible with \eqref{eq:zerochain}: a term $x_0y_r$ has the derivative $x_0$ with respect to $y_r$, so a single query supported on the coordinate $0$ would reveal the coordinate $r$. The way out is a nonlinear link which coincides with a bilinear one in a neighbourhood of the saddle point, and whose derivatives with respect to the far coordinates vanish as long as these coordinates are zero (Figure~\ref{fig:chain}).

\subsection{A hidden link}\label{sec:hidden}

Consider two coordinates of each player: a left pair $(a_0,b_0)$ and a right pair $(u,v)$, where $a_0,u$ belong to $x$ and $b_0,v$ to $y$.

\begin{lemma}[Hidden link]\label{lem:hidden}
There is an infinitely differentiable function $\Phi(a_0,b_0,u,v)$ with bounded Hessian, antisymmetric under the exchange $(a_0,u)\leftrightarrow(b_0,v)$ and vanishing near the origin, such that
\begin{align}
 \partial_u\Phi(a_0,b_0,0,0)=\partial_v\Phi(a_0,b_0,0,0)&=0 &&\text{for all } a_0,b_0, \label{eq:invis}\\
 \Phi(a_0,b_0,u,v)&=a_0v-ub_0 &&\text{near every point } (A_1,A_2,A_1,A_2),\ A_1,A_2\ge4. \label{eq:vis}
\end{align}
\end{lemma}

\begin{figure}[!ht]
\centering
\includegraphics[width=\linewidth]{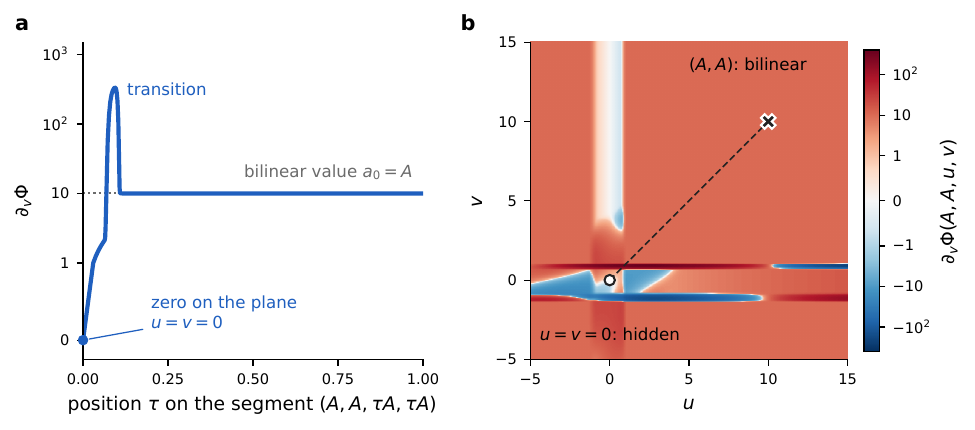}
\caption{The hidden link $\Phi$ of Lemma~\ref{lem:hidden}, evaluated numerically for $a_0=b_0=A=10$. (a) The derivative $\partial_v\Phi$ along the segment from $(A,A,0,0)$ to $(A,A,A,A)$, on a symmetric logarithmic scale. It vanishes at $\tau=0$, where the right pair has not been reached, and it equals the bilinear value $a_0=A$ for $\tau\ge1/9$. In the transition region it exceeds $30A$. (b) The same derivative as a function of the right pair $(u,v)$. Away from the two strips around the axes, where the corrections act, it equals $A$, as for the bilinear link.}
\label{fig:hidden}
\end{figure}

By \eqref{eq:invis} the right pair stays invisible to a query that has not reached it, and by \eqref{eq:vis} the left and the right pair are coupled bilinearly where the saddle point will be placed. Figure~\ref{fig:hidden} shows the transition between the two regimes. The construction (Appendix~\ref{app:hidden}) splits the product of $a_0-u$ and $b_0-v$ into two pieces with a smooth partition of unity and corrects each piece to first order on the plane $u=v=0$.

The function $\Phi$ is not convex--concave. To repair this without disturbing the saddle point, each block of $r+1$ consecutive positions receives a penalty $U$ which is strongly convex along differences of neighbouring coordinates and has bounded slopes along a distinguished ray $\R_+w$; the block function is
\begin{equation}\label{eq:Gbl}
 G_{\mathrm{bl}}(x,y)=\omega\,[U(x)-U(y)]+\Phi(x_0,y_0,x_r,y_r),\qquad x,y\in\R^{r+1},
\end{equation}
with a sufficiently large absolute constant $\omega$. Lemma~\ref{lem:local} shows that $G_{\mathrm{bl}}$ is convex--concave, has diagonal Hessian blocks of order $r^2$ and a cross block of order one, and satisfies the zero-chain property inside the block. The growth of the diagonal blocks with $r^2$ is the price of making a link of length $r$ invisible, and it is exactly what the mixed summand of $\KF$ can afford.

\subsection{The nonlinear chain}

The hard instance joins $N$ blocks of length $r\ge2$, as in Figure~\ref{fig:chain}. It depends on an integer $n\ge16$, which controls the cross constant, and on a number $\theta\in[1,n]$, which distributes the diagonal curvature between the two players. With $\rho=\frac n{n+2}$, the endpoint of the $j$-th block has the height $h_j=\rho^{j/2}$. The objective \eqref{eq:chainF} consists of quadratic terms, one rescaled copy of $G_{\mathrm{bl}}$ per block with weights chosen so that the endpoint equations balance exactly, and a linear term at position zero.

\begin{proposition}[Nonlinear chain]\label{prop:chain}
There are absolute constants $c_1,c_2$ such that for all integers $N\ge1$, $r\ge2$, $n\ge16$ and all $\theta\in[1,n]$ the function $F$ of \eqref{eq:chainF} on $\R^{Nr+1}\times\R^{Nr+1}$ is infinitely differentiable, $1$-strongly convex in $x$ and $1$-strongly concave in $y$, satisfies \eqref{eq:block} with
\[
 L_x=c_1\,n\,\theta\,r^2,\qquad L_y=c_1\,\frac{n\,r^2}{\theta},\qquad L_{xy}=c_2\,n,
\]
and is a zero-chain in the sense of \eqref{eq:zerochain}. Its saddle point is $(\bar w,\bar w)$, where $\bar w$ takes the value $h_j=\rho^{j/2}$ at position $jr$ and the value $h_{j-1}/(16\sqrt r)$ at the interior positions of the $j$-th block.
\end{proposition}

The heights decay by the factor $\rho^{1/2}\approx1-\frac1n$ per block, that is, per $r$ positions. A method that discovers one position per call therefore needs about $nr\log\frac1\eps$ calls. Matching the three constants to given $\kx\ge\ky$ and $\kxy$ leads to
\[
 \theta=\sqrt{\frac{\kx}{\ky}},\qquad n\asymp\kxy,\qquad r\asymp\frac{(\kx\ky)^{1/4}}{\sqrt{\kxy}},
 \qquad\text{so that}\qquad nr\asymp\sqrt{\kxy\sqrt{\kx\ky}} ,
\]
which is the mixed summand. The constraints $\theta\le n$ and $r\ge2$ fail only in regimes where one of the quadratic bounds is at least as large (Appendix~\ref{app:assembly}).

\subsection{From zero-chains to arbitrary algorithms}\label{sec:resist}

The zero-chain property concerns queries supported on an initial segment of coordinates. An arbitrary algorithm may query dense points from the start. Against deterministic algorithms we use the classical device of choosing the coordinate system adaptively \citep{NemirovskyYudin1983}.

\begin{lemma}[Resisting oracle]\label{lem:resist}
Let $F$ be a zero-chain on $\R^{m+1}\times\R^{m+1}$ with saddle point $p$, and let $2T\le m$. For every deterministic method that makes at most $T$ oracle calls starting from the origin there are orthogonal matrices $U_x,U_y$ such that on the rotated instance $F(U_x^\top x,U_y^\top y)$ its output is at a distance at least $\norm{p_{\ge2T}}$ from the saddle point, where $p_{\ge2T}$ consists of the coordinates of $p$ with indices at least $2T$ in both blocks. The oracle may also return the value of the function.
\end{lemma}

The rotation is built during the run: before each call two new basis vectors per player are fixed, one in the direction of the new component of the query and one for the answer. All answers are consistent with a single rotated function, and the coordinates of the saddle point beyond the revealed ones remain undetermined up to sign.

Randomized algorithms cannot be fooled adaptively, because the instance must be fixed before the random seed is drawn. Here we draw the instance at random instead. For the nonlinear chain we first modify $F$ so that, near any point whose tail beyond position $i$ is small, the function does not depend on the coordinates beyond $i+1$ at all (a robust zero-chain in the sense of \citealt{CDHS}), and we cut the modification off outside a large ball; then we embed the chain into a space of large dimension along random coordinate directions. With high probability a query has a negligible component along the directions that have not been revealed, so the method again learns one position per call (Appendix~\ref{app:robust}). For the quadratic chains there is no slack for such a modification when the diagonal constants equal the strong convexity parameters. There we use random rotations of the layers and a symmetrization argument (Appendix~\ref{app:quadrandom}).

\begin{theorem}[Randomized algorithms]\label{thm:random}
The lower bounds of Theorems~\ref{thm:lower} and~\ref{thm:single} hold for randomized algorithms in the following model. The algorithm is given by decision rules that are defined on every finite history and are jointly measurable in the history and in an independent random seed; queries are unrestricted, each answer may include the value of the queried component (the value of $F$ in the single-oracle model), and the algorithm stops after finitely many calls almost surely on every instance. Its cost is either a deterministic cap on the number of calls or the supremum over instances of the expected number of calls. With $e_{\out}$ denoting the distance of the output to the saddle point and $r_\eps$ the right-hand side of \eqref{eq:accuracy}, success may be defined by any one of the requirements
\begin{equation}\label{eq:criteria}
 \Prob\{e_{\out}\le r_\eps\}\ge\tfrac23,\qquad \E[e_{\out}]\le r_\eps,\qquad \E[e_{\out}^2]\le r_\eps^2
\end{equation}
on every instance.
\end{theorem}

\subsection{Quadratic chains and the three regimes}\label{sec:quadchains}

\begin{figure}[!ht]
\centering
\includegraphics[width=\linewidth]{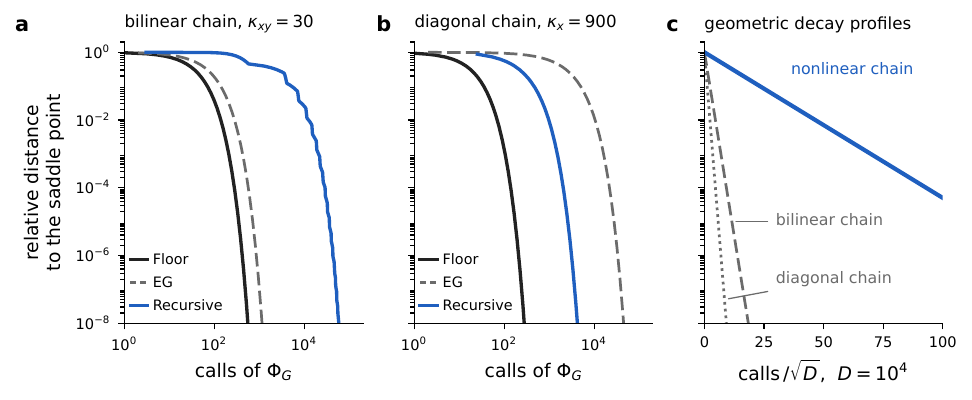}
\caption{(a), (b) Relative errors of EG and the Recursive method on the bilinear ($\kxy=30$) and diagonal ($\kx=900$) chains. For a span method starting at zero, the relative error after $T$ calls is at least $\norm{z^*_{\ge T}}/\norm{z^*}$ (black), where positions are numbered from zero. (c) Theoretical decay profiles at $D=10^4$. We plot $q^T$ for the quadratic chains with $\kxy=\sqrt D$ or $\kx=D$, and $(n/(n+2))^{T/(2r)}$ for the nonlinear chain with $n=100$ and $r=10$.}
\label{fig:floors}
\end{figure}

The first two quantities in $\KF$ are covered by two quadratic zero-chains with explicitly known saddle points. For the cross constant we use a bilinear chain
\[
 F(x,y)=\tfrac12\bigl(\sq x-\sq y\bigr)+x^\top Jy-\beta\,(x_0-y_0)
\]
with a skew-symmetric tridiagonal matrix $J$ of norm at most $\kxy$, whose saddle point is $(w,w)$ with $w_i=q^i$ and $q=\kxy/(1+\sqrt{1+\kxy^2})$. For the diagonal constant we use Nesterov's chain in the variable $x$ alone, with $q=(\sqrt{\kx}-1)/(\sqrt{\kx}+1)$. For $\kxy\ge4$ and $\kx\ge4$, respectively, the coordinates decay by the factor $q$ per position, and $\log\frac1q$ is of order $\frac1{\kxy}$ and $\frac1{\sqrt{\kx}}$, respectively. Together with Lemma~\ref{lem:resist} and its randomized counterpart this gives the bounds $\Omega\bigl(\kxy\log\frac1\eps\bigr)$ and $\Omega\bigl(\sqrt{\kx}\log\frac1\eps\bigr)$. The second chain, with $G=0$, also proves part~(b) of Theorem~\ref{thm:lower}. Figure~\ref{fig:floors} compares the resulting error floors with the behaviour of actual methods.

\section{Stochastic and H\"older-smooth composite terms}\label{sec:ext}

We allow stochastic subgradients and weaken the smoothness assumption on the convex remainders of $f$ and $g$. The oracle for $G$ remains exact. Recursive sliding \citep{NG2026} separates the three costs but incurs a linear dependence on the diagonal smoothness constants of $G$. A second method uses the accelerated inner solver of Section~\ref{sec:alg}. Its bound on $N_G$ contains $\KG$ and an additional term that depends on the composite functions.

\subsection{Setting}

\begin{assumption}\label{ass:ext}
The coupling $G$ is as in Assumption~\ref{ass:main}, and
\[
 f(x)=\frac{\mu_x}2\sq x+p(x),\qquad g(y)=\frac{\mu_y}2\sq y+q(y)
\]
with convex functions $p$ and $q$. There are exponents $\nu_p,\nu_q\in[0,1]$ and constants $H_p,H_q\ge0$ such that
\[
 \norm{\grad p(x)-\grad p(x')}\le H_p\norm{x-x'}^{\nu_p},\qquad \norm{\grad q(y)-\grad q(y')}\le H_q\norm{y-y'}^{\nu_q}
\]
for all distinct arguments. At exponent zero the gradient denotes a fixed Borel selection of subgradients. The oracles return only vectors. Each stochastic response is jointly measurable in the query and a fresh independent sample. Given the history $\mathcal H$ up to and including the query $x$, the oracle for $p$ satisfies
\[
 \E[\tilde\grad p(x)\mid\mathcal H]=\grad p(x),\qquad \E[\sq{\tilde\grad p(x)-\grad p(x)}\mid\mathcal H]\le\sigma_p^2 ,
\]
and the oracle for $q$ satisfies the analogous conditions with $\sigma_q^2$. The oracle $\PhiG$ is exact. We use measurable decision rules and an independent random seed as in Theorem~\ref{thm:random}.
\end{assumption}

A strongly convex function on the whole space cannot have a H\"older-continuous gradient with exponent smaller than one, which is why the quadratic parts are split off; a gradient of $f$ and a gradient of $p$ differ by the known vector $\mu_xx$. For $\nu_p=\nu_q=1$ and $\sigma_p=\sigma_q=0$ we are back in the setting of Theorem~\ref{thm:upper} with $H_p=L_f-\mu_x$ and $H_q=L_g-\mu_y$. For unit exponents we write $\kf=1+H_p/\mu_x$ and $\kg=1+H_q/\mu_y$, also in the presence of noise.

The saddle point exists and is unique even at exponent zero. In normalized variables let $h(z)=p(x)+q(y)$ and $T(z)=z+\PhiG(z)$, using the transformed functions. The inclusion $0\in\partial h(z^*)+T(z^*)$ is equivalent to the fixed point equation for $\operatorname{prox}_{\tau h}\circ(I-\tau T)$. By \eqref{eq:lipG} and nonexpansiveness of the proximal map, this map is contractive for $0<\tau<2/(1+\max\{\kxx,\kyy\}+\kxy)^2$. We use the scale-invariant quantities
\[
 \tilde H_p=\frac{H_p}{\mu_x^{(1+\nu_p)/2}},\qquad \tilde\sigma_p^2=\frac{\sigma_p^2}{\mu_x},\qquad \theta_p=\frac{1-\nu_p}{1+3\nu_p},
\]
and $\tilde H_q,\tilde\sigma_q^2,\theta_q$, defined in the same way with $\mu_y$. With noise, relative accuracy is no longer natural. We assume that a number $\Gamma_0\ge\sq{z^0-z^*}_\mu$ is known and ask for a point $z$ with
\begin{equation}\label{eq:extaccuracy}
 \E\sq{z-z^*}_\mu\le\eps,\qquad 0<\eps<\Gamma_0 .
\end{equation}
The methods use the given exponents and upper bounds on the smoothness constants and variances. They work in stages $s=0,\dots,S-1$ with
\[
 S=\Bigl\lceil\log_2\frac{\Gamma_0}{\eps}\Bigr\rceil,\qquad \Gamma_s=2^{-s}\Gamma_0,
\]
and stage $s$ halves the bound $\Gamma_s$ for the expected squared distance. The H\"older terms enter the bounds through
\begin{equation}\label{eq:Nr}
 \mathcal N_r=\tilde H_r^{\frac{2}{1+3\nu_r}}\sum_{s=0}^{S-1}\Gamma_s^{-\theta_r},\qquad r\in\{p,q\} .
\end{equation}
For $\nu_r=1$ this is $\sqrt{\tilde H_r}\,S$, the familiar square root of a condition number times a logarithm. For $\nu_r<1$ the sum is geometric and $\mathcal N_r\le C_{\nu_r}\bigl(\tilde H_r^2/\eps^{1-\nu_r}\bigr)^{1/(1+3\nu_r)}$ with $C_\nu=2^{\theta}/(2^{\theta}-1)$, $\theta=\frac{1-\nu}{1+3\nu}$; these are the rates of universal accelerated methods \citep{Nesterov2015} for strongly convex problems.

\subsection{What recursive sliding gives}

\begin{proposition}[Sliding]\label{prop:sliding}
Let Assumption~\ref{ass:ext} hold. In normalized variables the restarted recursive sliding method of \citet{NG2026}, applied to the pairs $(p,0)$, $(q,0)$ and $(\frac12\sq\cdot,\PhiG)$ of a function and an operator, returns a point satisfying \eqref{eq:extaccuracy} after
\[
 N_f=O\Bigl(S+\mathcal N_p+\frac{\tilde\sigma_p^2}{\eps}\Bigr),\qquad
 N_g=O\Bigl(S+\mathcal N_q+\frac{\tilde\sigma_q^2}{\eps}\Bigr),\qquad
 N_G=O\Bigl(\bigl(1+\max\{\kxx,\kyy\}+\kxy\bigr)S\Bigr)
\]
calls of the three oracles, with absolute constants.
\end{proposition}

We apply Corollary~K.7 of \citet{NG2026} at each restart, following the proof of their Theorem~K.11. Only monotonicity and the Lipschitz bound on $\PhiG$ enter this argument (Appendix~\ref{app:slidingproof}). The resulting bound on each count is independent of the smoothness and noise parameters of the other two terms.

\subsection{Inexact composite terms at the outer level}\label{sec:twolevel}

Recall from Section~\ref{sec:outer} that Lemma~\ref{lem:energy} uses an explicit term only through a quadratic upper bound at the point where its gradient is evaluated. A H\"older-smooth function has such a bound up to an additive error \citep{DevolderGlineurNesterov2014,Nesterov2015}: for every $\delta>0$ and all $x,x'$,
\begin{equation}\label{eq:model}
 0\le p(x')-p(x)-\ip{\grad p(x)}{x'-x}\le\frac{L_p(\delta)}2\sq{x'-x}+\delta,\qquad
 L_p(\delta)=\Bigl[\frac{1-\nu_p}{2(1+\nu_p)\,\delta}\Bigr]^{\frac{1-\nu_p}{1+\nu_p}}H_p^{\frac2{1+\nu_p}},
\end{equation}
with $L_p(\delta)=H_p$ for $\nu_p=1$. The next lemma shows that the outer step is stable with respect to such errors and to noise. It is stated for a normalized problem.

\begin{lemma}[Outer step with inexact explicit terms]\label{lem:inexact}
Let $n\ge1$. From a square-integrable starting point run Algorithm~\ref{alg:outer} with both terms explicit, where $a_i$ and $b_i$ are random vectors whose conditional means given the past are the gradients of $p$ and $q$ at the points prescribed by the algorithm and whose conditional variances are at most $\hat\sigma_p^2$ and $\hat\sigma_q^2$. Suppose that $p$ and $q$ satisfy \eqref{eq:model} with pairs $(L_p,\delta_p)$ and $(L_q,\delta_q)$ such that $L_p,L_q\le n^2$, and that every inner output is a measurable function of the information available at that step and satisfies \eqref{eq:inner} almost surely. Then
\[
 \E\sq{(\bar x_k,y_k)-z^*}\le\frac14\,\E\sq{z^0-z^*}+\frac{2(k+2)}3\Bigl(\frac{4\hat\sigma_p^2+4\hat\sigma_q^2}{B}+\delta_p+\delta_q\Bigr).
\]
\end{lemma}

The error terms are of the expected form: the model errors accumulate linearly in the number $k$ of steps, as in accelerated methods with an inexact oracle, and the variance is divided by the regularization parameter $B\asymp n^2$. The inner problems contain only the coupling and known linear terms. They are deterministic, and they are solved by the method of Section~\ref{sec:alg}. This is Algorithm~\ref{alg:twolevel}. Its parameters are
\begin{equation}\label{eq:stagepar}
 n_s=\max\bigl\{1,\ n_p(\Gamma_s),\ n_q(\Gamma_s)\bigr\},\qquad
 n_r(\Gamma)=\Bigl[\frac{200\,(1-\nu_r)}{1+\nu_r}\Bigr]^{\theta_r}\frac{\tilde H_r^{2/(1+3\nu_r)}}{\Gamma^{\theta_r}},\qquad
 \delta_s=\frac{\Gamma_s}{400\,n_s},
\end{equation}
where $n_r(\Gamma)=\sqrt{\tilde H_r}$ for $\nu_r=1$, and the batch sizes are
\begin{equation}\label{eq:batches}
 m_{p,s}=\max\Bigl\{1,\Bigl\lceil\frac{24\,\tilde\sigma_p^2}{n_s\Gamma_s}\Bigr\rceil\Bigr\},\qquad
 m_{q,s}=\max\Bigl\{1,\Bigl\lceil\frac{24\,\tilde\sigma_q^2}{n_s\Gamma_s}\Bigr\rceil\Bigr\}.
\end{equation}

\begin{algorithm}[!ht]
\caption{Two-level method for inexact composite terms}\label{alg:twolevel}
\begin{algorithmic}[1]
\Require $z^0$, $\Gamma_0\ge\sq{z^0-z^*}_\mu$, accuracy $\eps$, parameters of Assumption~\ref{ass:ext}
\State pass to normalized variables; exchange the players if $\kxx>\kyy$
\For{$s=0,\dots,S-1$}
  \State $\Gamma_s\gets2^{-s}\Gamma_0$; compute $n_s$, $m_{p,s}$, $m_{q,s}$ by \eqref{eq:stagepar} and \eqref{eq:batches}
  \State run Algorithm~\ref{alg:outer} from $z^s$ with $n=n_s$ and both terms explicit, where
  \Statex \hspace{2.6em}$a_i$ and $b_i$ are averages of $m_{p,s}$ and $m_{q,s}$ independent stochastic gradients, and
  \Statex \hspace{2.6em}solve each scaled inner problem of Lemma~\ref{lem:innerparams} by Algorithm~\ref{alg:relres} from $M^{1/2}(u_{i-1},h_i)$,
  \Statex \hspace{2.6em}using \textsc{Halve} with $p,q$ inactive and factors \eqref{eq:st} for the scaled constants
  \State $z^{s+1}\gets$ output of Algorithm~\ref{alg:outer}
\EndFor
\State \Return $z^S$ in the original variables
\end{algorithmic}
\end{algorithm}

\begin{theorem}[Two-level method]\label{thm:twolevel}
Let Assumption~\ref{ass:ext} hold. Algorithm~\ref{alg:twolevel} returns a point satisfying \eqref{eq:extaccuracy}. With $\mathcal S=\sum_{s<S}n_s\le S+200\,(\mathcal N_p+\mathcal N_q)$, it uses at most
\[
 N_f\le33\,\mathcal S+\frac{1600\,\tilde\sigma_p^2}{\eps},\qquad
 N_g\le33\,\mathcal S+\frac{1600\,\tilde\sigma_q^2}{\eps}
\]
stochastic gradients of the composite terms and
\[
 N_G\le C\Bigl[(1+\KG)\,S+\sqrt{1+\min\{\kxx,\kyy\}}\;\mathcal S\Bigr]
\]
coupling gradients, where $C$ is an absolute constant. In particular, for Lipschitz-continuous stochastic gradients ($\nu_p=\nu_q=1$),
\begin{align*}
 N_f&=O\Bigl(\sqrt{\max\{\kf,\kg\}}\,S+\frac{\tilde\sigma_p^2}{\eps}\Bigr),\qquad
 N_g=O\Bigl(\sqrt{\max\{\kf,\kg\}}\,S+\frac{\tilde\sigma_q^2}{\eps}\Bigr),\\
 N_G&=O\Bigl(\Bigl(1+\KG+\sqrt{\max\{\kf,\kg\}\,\bigl(1+\min\{\kxx,\kyy\}\bigr)}\Bigr)S\Bigr).
\end{align*}
\end{theorem}

The proof is given in Appendix~\ref{app:ext}. The estimate for $N_G$ contains the deterministic bound and a term proportional to the number $\mathcal S$ of outer iterations: each of them requires the solution of one inner problem, in which the bound on the smaller diagonal constant has no factor $1/n_s^2$ (Table~\ref{tab:inner}). If the coupling is linear in one of the variables, as in $G(x,y)=G_0(x)+\ip{y}{Bx}$, the smaller diagonal constant is zero and the cross term is just $\mathcal S$.

\subsection{Discussion and an open problem}\label{sec:extdisc}

Table~\ref{tab:ext} compares the bounds for $\nu_p=\nu_q=1$. Both methods have separate variance terms. Proposition~\ref{prop:variance} shows their necessity even for one-dimensional quadratics and adaptive stopping, using a two-point argument \citep{NemirovskyYudin1983,Agarwal2012}. For the deterministic part of the lower bounds, normalize the variables and rescale each hard family of Theorem~\ref{thm:random} by $F(z)\mapsto t^2F(z/t)$ so that $\sq{z^*}=\Gamma_0$. This is possible since the norm is fixed within each family, as in the proof of Corollary~\ref{cor:euclid}. With $z^0=0$ and $\eps\le\Gamma_0/4$, apply the last criterion of \eqref{eq:criteria} at relative radius $\sqrt{\eps/\Gamma_0}\le1/2$. For each oracle the maximum of the two lower bounds is at least half their sum. We do not derive lower bounds for $\mathcal N_p,\mathcal N_q$ at exponents below one.

\begin{table}[!ht]
\centering
\caption{Stochastic gradients of the composite terms with variances $\sigma_p^2,\sigma_q^2$ and exact coupling gradients ($\nu_p=\nu_q=1$): numbers of oracle calls for the accuracy \eqref{eq:extaccuracy}, up to absolute constants, with $S=\lceil\log_2(\Gamma_0/\eps)\rceil$, $\tilde\sigma_p^2=\sigma_p^2/\mu_x$, $\tilde\sigma_q^2=\sigma_q^2/\mu_y$, $a\vee b=\max\{a,b\}$ and $a\wedge b=\min\{a,b\}$. The last row assumes $\eps\le\Gamma_0/4$. In that row replace $S$ by $1$ in a column if the corresponding parameter $\kf$, $\kg$ or $\max\{1+\kxx,1+\kyy,\kxy\}$ is below four.}
\label{tab:ext}
\small
\renewcommand{\arraystretch}{1.5}
\begin{tabular*}{\linewidth}{@{\extracolsep{\fill}}llll@{}}
\toprule
 & $\grad f$ & $\grad g$ & $\PhiG$ \\
\midrule
Sliding (Proposition~\ref{prop:sliding}) & $\sqrt{\kf}\,S+\tilde\sigma_p^2/\eps$ & $\sqrt{\kg}\,S+\tilde\sigma_q^2/\eps$ & $\bigl(1+(\kxx\vee\kyy)+\kxy\bigr)S$ \\
Two-level (Theorem~\ref{thm:twolevel}) & $\sqrt{\kf\vee\kg}\,S+\tilde\sigma_p^2/\eps$ & $\sqrt{\kf\vee\kg}\,S+\tilde\sigma_q^2/\eps$ & $\bigl(1+\KG+\sqrt{(\kf\vee\kg)(1+(\kxx\wedge\kyy))}\,\bigr)S$ \\
Lower bounds & $\sqrt{\kf}\,S+\tilde\sigma_p^2/\eps$ & $\sqrt{\kg}\,S+\tilde\sigma_q^2/\eps$ & $(1+\KG)\,S$ \\
\bottomrule
\end{tabular*}
\end{table}

The two-level method gives $N_G=O((1+\KG)S)$ whenever
\[
 \max\{\kf,\kg\}\,\bigl(1+\min\{\kxx,\kyy\}\bigr)\le(1+\KG)^2 .
\]
For example, this holds if one diagonal constant vanishes and $\max\{\kf,\kg\}\le(1+\KG)^2$. If $\kf=\kg=\kxx=\kyy=D$ and $\kxy=\sqrt D$, then $\KG\asymp D^{3/4}$ but the extra term in Theorem~\ref{thm:twolevel} gives a bound of order $DS$. With a positive H\"older constant and exponent below one, the extra term grows polynomially in $1/\eps$, whereas the sliding bound on $N_G$ grows only logarithmically.

\parhead{Open problem.}
Is there a method for Assumption~\ref{ass:ext} that uses $O(S+\mathcal N_p+\tilde\sigma_p^2/\eps)$ and $O(S+\mathcal N_q+\tilde\sigma_q^2/\eps)$ stochastic gradients of the composite terms and $O((1+\KG)S)$ coupling gradients? The recursion of Section~\ref{sec:alg} separates the two composite terms by passing the more expensive one to the inner problems, which must then be solved to the relative accuracy \eqref{eq:inner}. A noisy gradient does not certify this deterministic inequality. Even with exact gradients and $0<\nu<1$, the residual can tend to zero more slowly than the distance to the solution. For instance, for $E(t)=t+\operatorname{sign}(t)|t|^\nu$ the ratio $|E(t)|/|t|$ is unbounded near zero. The Lipschitz argument of Lemma~\ref{lem:reslemma} therefore does not apply.

\section{Numerical experiments}\label{sec:exp}

We vary the smoothness constants separately and compare the methods at different relative prices of the three oracles. We also test a nonlinear interaction, two hard quadratic chains and stochastic gradients. Appendix~\ref{app:exp} gives the implementation details.

\parhead{Setup.}
The random test problems are normalized ($\mu_x=\mu_y=1$) and have dimensions $d_x=d_y=20$. In the quadratic instances
\[
 p(x)=\tfrac12x^\top\!P_0x-b_p^\top x,\qquad q(y)=\tfrac12y^\top\!Q_0y-b_q^\top y,\qquad
 G(x,y)=\tfrac12x^\top\!A_xx+x^\top\!By-\tfrac12y^\top\!A_yy
\]
with random positive semidefinite matrices whose largest eigenvalues are the prescribed numbers $\kf-1$, $\kg-1$, $\kxx$, $\kyy$, and a random matrix $B$ with $\norm B_{\op}=\kxy$; the remaining eigenvalues are spread over several orders of magnitude, so that the problems are as ill-conditioned as their constants allow. Non-quadratic instances use log-cosh terms and, in Table~\ref{tab:mixednl}, a sum of products of sines. For the deterministic comparisons on random instances we start at the origin and count calls up to the first recorded relative distance at most $10^{-6}$. We report medians over three instances and show the range in the figures.

We compare the following methods.
\begin{itemize}[leftmargin=1.6em,itemsep=1pt,topsep=3pt]
\item \emph{Recursive}: the method of Section~\ref{sec:alg} (Algorithm~\ref{alg:halve}), which separates the three complexities.
\item \emph{Two-level}: Algorithm~\ref{alg:twolevel} with exact gradients, in which the composite terms are linearized at the outer level.
\item \emph{EG}: the extragradient method \citep{Korpelevich1976} for the whole field, with the better of two step sizes.
\item \emph{AMP}: accelerated mirror-prox \citep{ChenLanOuyang2017} for the pair $(f+g,\PhiG)$, restarted.
\item \emph{Sliding}: the recursive sliding method of \citet{borodich2025linear} for the three pairs $(f,0)$, $(g,0)$, $(0,\PhiG)$, restarted; this is the method behind the bound \eqref{eq:old}.
\end{itemize}
In the deterministic comparisons we use the fixed parameters of Appendix~\ref{app:impl} for both our methods. For AMP and Sliding we report the best result over a grid of four values of their accuracy parameter.

\subsection{Varying one smoothness constant at a time}

\begin{figure}[!ht]
\centering
\includegraphics[width=\linewidth]{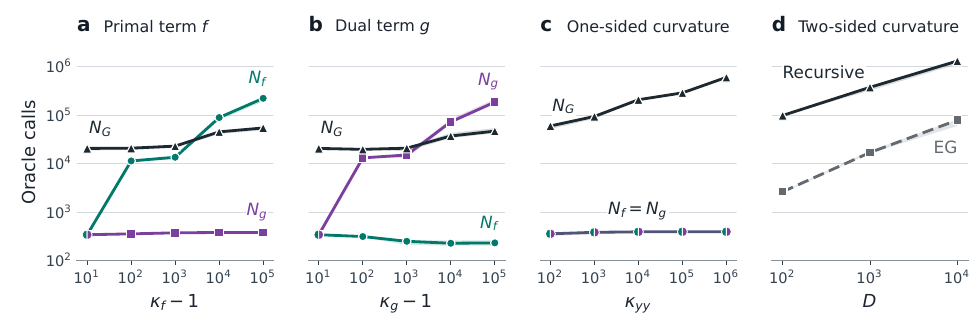}
\caption{Oracle calls for relative accuracy $10^{-6}$ on quadratic instances. (a), (b) We vary $\kf-1$ or $\kg-1$, keeping the other at $10$, with $\kxx=\kyy=10$ and $\kxy=5$. (c) We vary $\kyy$ with $\kxx=0$, $\kxy=10$ and $\kf-1=\kg-1=10$. Two-colour markers indicate coincident counts. (d) For $\kf=\kg=1$, $\kxx=\kyy=D$, $\kxy=\sqrt D$, only the coupling oracle is needed. Solid lines show the Recursive method and the dashed line shows EG. Markers and bands give medians and ranges over three instances.}
\label{fig:scaling}
\end{figure}

Figure~\ref{fig:scaling}a--c shows how the three oracle counts change as we vary one smoothness constant at a time. When $\kf-1$ grows from $10$ to $10^5$, the number of gradients of $f$ grows from $339$%
 to $2.2\cdot10^{5}$%
, while the number of gradients of $g$ stays between 339 and 378%
 and the number of coupling gradients changes by a factor of 2.6%
. Varying $\kg$ gives a similar pattern. In panel~c the counts $N_f$ and $N_g$ coincide in every run. Their common median remains in the range 354--390%
 as $\kyy$ increases. The curves are not straight lines, because the method changes the structure of its recursion at certain values of the constants. The count of a composite term jumps when the term is no longer linearized at the top level and is passed to the inner problems (between $\kf-1=10$ and $10^2$); over the following three decades its average slope is 0.43%
 for $f$ and 0.38%
 for $g$, to be compared with the predicted $\frac12$. In panel~c the slope of $\log N_G$ against $\log\kyy$ between $10^5$ and $10^6$ is $0.32$. The square-root dependence is clearer in Figure~\ref{fig:compare}a, where $\kf=\kg=1$ and we extend the range to $10^8$. In the regime of the mixed summand, $\kxx=\kyy=D$ and $\kxy=\sqrt D$ (panel d), the empirical log-log slope of $N_G$ on these quadratic instances is $0.56%
$ over $10^2\le D\le10^4$. The lower bound with exponent $3/4$ relies on a nonlinear construction.

\subsection{Comparison with baselines}

\begin{figure}[!ht]
\centering
\includegraphics[width=\linewidth]{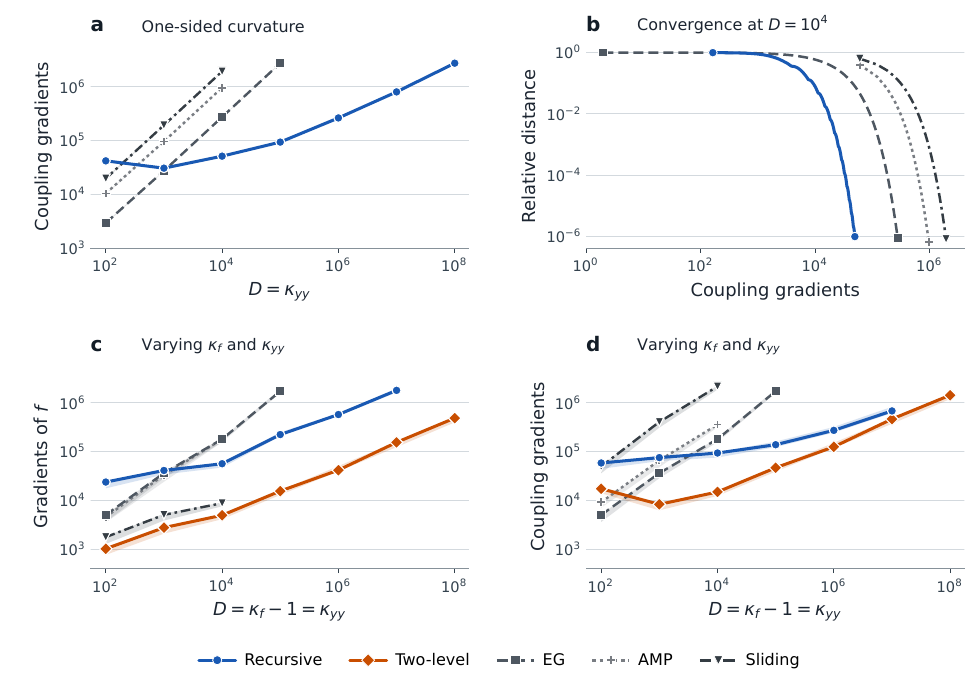}
\caption{Quadratic instances. (a) Coupling calls for relative accuracy $10^{-6}$ with $\kf=\kg=1$, $\kxx=0$, $\kxy=10$ and $\kyy=D$. (b) Recorded relative distances for one instance of (a) at $D=10^4$, starting at each method's first positive call count. (c), (d) Calls to $\grad f$ and $\PhiG$ for $\kf-1=\kyy=D$, $\kg-1=10$, $\kxx=0$, $\kxy=10$. In (a), (c) and (d) we show medians and ranges only for values of $D$ completed on all three instances (Appendix~\ref{app:baselines}).}
\label{fig:compare}
\end{figure}

\parhead{Coupling with a large diagonal constant.}
In the first comparison there are no composite terms beyond the quadratic ones ($\kf=\kg=1$), the coupling is strongly curved in $y$ only ($\kxx=0$, $\kyy=D$), and $\kxy=10$. This is the simplest situation in which Theorem~\ref{thm:upper} improves on \eqref{eq:old}: $\KG\asymp\sqrt D$ instead of $D$. Figure~\ref{fig:compare}a shows the result. The three baselines need a number of coupling gradients proportional to $D$, as their theory predicts. The Recursive method has a large overhead for small $D$ and is overtaken by none of the baselines once $D\ge10^4$: at $D=10^5$ it needs $94\,311$%
 coupling gradients against $2.7\cdot10^{6}$%
 for EG, and its count for $D=10^8$ is within $0.1\%$ of that of EG for $D=10^5$. Sliding, which is the best previously known method with separated complexities, is already slower by a factor of 37%
 at $D=10^4$. Figure~\ref{fig:compare}b shows the convergence curves for $D=10^4$.

\parhead{Ill-conditioned composite term and coupling.}
In the second comparison $\kf-1=\kyy=D$, $\kg-1=10$, $\kxx=0$ and $\kxy=10$ (Figure~\ref{fig:compare}c,d and Table~\ref{tab:costs}). Now the composite terms matter, and the two variants of our method behave differently, as the theory says. The Two-level method needs the smallest number of gradients of $f$ for every $D$ and the smallest number of coupling gradients for $D\ge10^3$; both grow like $\sqrt D$, and at $D=10^5$ they are smaller than those of EG by factors of 111%
 and 37%
. Its number of gradients of $g$, however, equals its number of gradients of $f$. The two methods with complete separation, Recursive and Sliding, keep the number of gradients of $g$ bounded as $D$ grows; for the Recursive method it stays between 139 and 329%
. Sliding pays for this with a number of coupling gradients proportional to $D$, the Recursive method with larger constants in the other two counts. Which variant is preferable depends on the costs of the oracles. Table~\ref{tab:costs} evaluates the total cost for three price vectors: if all gradients cost the same, or if the coupling is the expensive part, the Two-level method is the cheapest; if $\grad g$ is expensive, the complete separation pays off and the Recursive method is the cheapest by a wide margin.

\begin{table}[!ht]
\centering
\caption{Oracle calls for accuracy $10^{-6}$ in the configuration $\kf-1=\kyy=10^4$, $\kg-1=10$, $\kxx=0$, $\kxy=10$ (medians over three instances), and the total cost $\tau_fN_f+\tau_gN_g+\tau_GN_G$ for three price vectors $(\tau_f,\tau_g,\tau_G)$. The smallest entry of each column is in bold.}
\label{tab:costs}
\small
\renewcommand{\arraystretch}{1.2}
\begin{tabular*}{\linewidth}{@{\extracolsep{\fill}}lrrrrrr@{}}
\toprule
 & & & & \multicolumn{3}{c}{total cost for $(\tau_f,\tau_g,\tau_G)=$}\\
\cmidrule{5-7}
Method & $N_f$ & $N_g$ & $N_G$ & $(1,1,1)$ & $(1,10^3,1)$ & $(1,1,10^2)$ \\
\midrule
Recursive (Algorithm~\ref{alg:halve}) & $56\,854$ & $157$ & $94\,220$ & $1.5\cdot10^{5}$ & $\mathbf{3.1\cdot10^{5}}$ & $9.5\cdot10^{6}$ \\
Two-level (Algorithm~\ref{alg:twolevel}) & $\mathbf{5005}$ & $5005$ & $\mathbf{15\,015}$ & $\mathbf{25\,025}$ & $5.0\cdot10^{6}$ & $\mathbf{1.5\cdot10^{6}}$ \\
EG & $1.8\cdot10^{5}$ & $1.8\cdot10^{5}$ & $1.8\cdot10^{5}$ & $5.4\cdot10^{5}$ & $1.8\cdot10^{8}$ & $1.9\cdot10^{7}$ \\
AMP & $1.8\cdot10^{5}$ & $1.8\cdot10^{5}$ & $3.6\cdot10^{5}$ & $7.2\cdot10^{5}$ & $1.8\cdot10^{8}$ & $3.6\cdot10^{7}$ \\
Sliding & $8845$ & $\mathbf{145}$ & $2.2\cdot10^{6}$ & $2.2\cdot10^{6}$ & $2.3\cdot10^{6}$ & $2.2\cdot10^{8}$ \\
\bottomrule
\end{tabular*}

\end{table}

\parhead{Where simple methods are better.}
At $D=10^2$ and $10^3$ in Figure~\ref{fig:compare}a, EG needs fewer coupling gradients than the Recursive method. The same holds in the regime of the mixed summand: for $\kxx=\kyy=D$, $\kxy=\sqrt D$ and $D\le10^4$ the Recursive method needs 17 to 38%
 times as many coupling gradients as EG (Table~\ref{tab:twosided}). Its count grows more slowly, like $D^{0.56%
}$ against $D^{0.74%
}$ for EG, and the curves do not cross in the tested range.

\parhead{Non-quadratic instances.}
On the log-cosh instances with a bilinear interaction (Figure~\ref{fig:nonlin}) the counts of the Recursive method and of EG in the first comparison differ from those on the quadratic instances by at most 4%
\%. In the second comparison all methods need fewer calls on the log-cosh instances. At $D=10^4$ the Two-level method has the lowest median counts of both $\grad f$ and $\PhiG$ among the three methods tested. Its advantage over EG shrinks to a factor of 13%
 in gradients of $f$ and of 4%
 in coupling gradients, from 36%
 and 12%
 on the quadratic instances, and the Recursive method and EG need about the same number of coupling gradients.

We next let $\kxx=\kyy=D$, $\kxy=\sqrt D$ and include a term with a nonconstant mixed derivative. Across the twelve instances the change of $\nabla^2_{xy}G$ from the origin to the reference solution ranges from $0.18\sqrt D$ to $0.39\sqrt D$ in operator norm. EG uses fewer coupling gradients on every instance (Table~\ref{tab:mixednl}). These random instances test the methods under two-sided curvature. They do not realize the hidden chain of Section~\ref{sec:lower}.

\subsection{The hard instances}

Figure~\ref{fig:floors} in Section~\ref{sec:lower} shows the two quadratic chains of the lower bound. On the bilinear chain EG needs about twice as many calls as the floor allows, which agrees with the fact that for bilinear coupling and $\kf=\kg=1$ extragradient is optimal up to a constant factor; the Recursive method obeys the same floor with a larger constant. On the diagonal chain the roles are exchanged: the Recursive method needs $4219$%
 calls for accuracy $10^{-8}$, EG needs $44\,764$%
, and the floor reaches $10^{-8}$ after 277 calls. In all runs the iterates after $T$ calls are supported on the first $T$ positions, and no run is below the floor.

\subsection{Stochastic composite terms}

\begin{figure}[!ht]
\centering
\includegraphics[width=\linewidth]{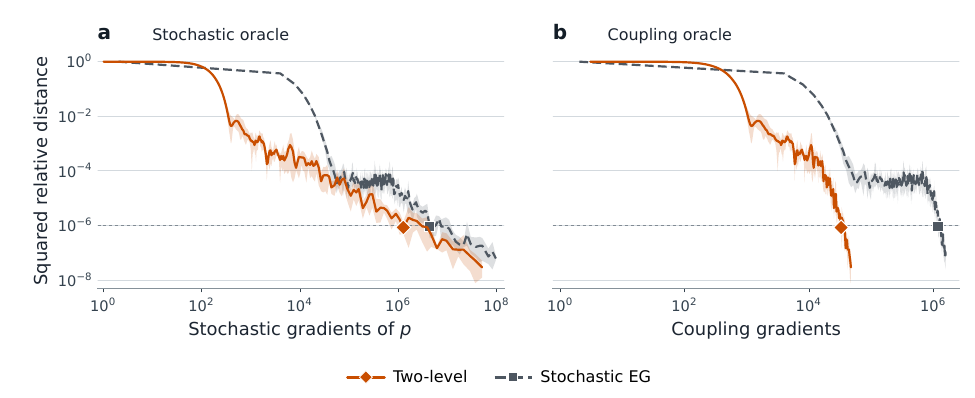}
\caption{Mean squared relative distance to the saddle point against the number of stochastic gradients of $p$ (a) and coupling gradients (b). The bands show the range over five noise realizations. Markers show the first recorded means at or below $10^{-6}$ (dotted line).}
\label{fig:stochastic}
\end{figure}

Finally we add Gaussian noise to the gradients of $p$ and $q$ in a quadratic instance with $\kf-1=\kg-1=\kyy=10^4$, $\kxx=0$, $\kxy=10$, and compare Algorithm~\ref{alg:twolevel} with a mini-batch stochastic extragradient method. For each method we choose the batch constant that minimizes the final mean squared relative distance over five noise realizations, obtaining $\gamma=1/4$ in both cases. Figure~\ref{fig:stochastic} shows the same five runs. At the first recorded point where the mean squared relative distance is at most $10^{-6}$, stochastic EG uses about $3.44%
$ times as many stochastic gradients of $p$ and $36.54%
$ times as many coupling gradients as the Two-level method.

\section{Conclusion}\label{sec:conclusion}

For smooth convex--concave coupling, a single method attains the three optimal costs $\sqrt{\kf}$, $\sqrt{\kg}$ and $1+\KG$ up to absolute factors for halving the weighted distance. The nonlinear chain shows why taking a square root of the diagonal contribution to the bound of \citet{borodich2025linear} is insufficient. The mixed term $\sqrt{\kxy\sqrt{\kxx\kyy}}$ is necessary even when the two composite functions are known quadratics. This also establishes the optimality of the rescaled bound of \citet{WL} up to logarithmic factors for Euclidean accuracy.

With stochastic composite gradients the two-level bound contains an extra term in $N_G$. Both methods of Section~\ref{sec:ext} attain the optimal dependence on the two variances separately.

\parhead{Limitations.}
The absolute constants of the upper bound are very large, because every level of the recursion and every conversion of distances into residuals multiplies them. The implementation used in Section~\ref{sec:exp} replaces the fixed loop lengths by verifiable stopping tests and behaves much better, but for moderate condition numbers, and in the regime where both diagonal constants and the cross constant of the coupling are large, simple methods such as extragradient are still faster in practice. The constants of the lower bound are also large: our nonlinear construction requires that $\kxy$ exceeds a large absolute constant, so the mixed summand is established as an asymptotic statement. The method needs upper bounds for all constants of the problem, and in the stochastic setting a bound for the initial distance. Finally, the problem is unconstrained and Euclidean.

\needspace{5\baselineskip}
\parhead{Open questions.}
\begin{enumerate}[leftmargin=1.6em,itemsep=1pt,topsep=3pt]
\item Is there a single-loop method, in the spirit of \citet{ZX}, with the optimal three-parameter coupling complexity and moderate constants?
\item Can the three target bounds be attained together when the composite terms are stochastic or H\"older smooth (Section~\ref{sec:extdisc})?
\item If the two partial gradients $\grad_xG$ and $\grad_yG$ are priced separately, as in the multiblock model of \citet{Ng}, what is the optimal number of each? One joint call answers either partial query and two partial calls answer a joint one, so our result determines only the sum of the two numbers.
\item What are the optimal separated complexities when $f$ or $g$ is merely convex, or when the strong convexity comes from the coupling?
\end{enumerate}

\bibliographystyle{abbrvnat}
\bibliography{references}

\begin{thebibliography}{40}
\providecommand{\natexlab}[1]{#1}
\providecommand{\url}[1]{\texttt{#1}}
\expandafter\ifx\csname urlstyle\endcsname\relax
  \providecommand{\doi}[1]{doi: #1}\else
  \providecommand{\doi}{doi: \begingroup \urlstyle{rm}\Url}\fi

\bibitem[Agarwal et~al.(2012)Agarwal, Bartlett, Ravikumar, and
  Wainwright]{Agarwal2012}
A.~Agarwal, P.~L. Bartlett, P.~Ravikumar, and M.~J. Wainwright.
\newblock Information-theoretic lower bounds on the oracle complexity of
  stochastic convex optimization.
\newblock \emph{IEEE Transactions on Information Theory}, 58\penalty0
  (5):\penalty0 3235--3249, 2012.
\newblock \doi{10.1109/TIT.2011.2182178}.

\bibitem[Alkousa et~al.(2020)Alkousa, Gasnikov, Dvinskikh, Kovalev, and
  Stonyakin]{ADSGK}
M.~S. Alkousa, A.~V. Gasnikov, D.~M. Dvinskikh, D.~A. Kovalev, and F.~S.
  Stonyakin.
\newblock Accelerated methods for saddle-point problem.
\newblock \emph{Computational Mathematics and Mathematical Physics},
  60\penalty0 (11):\penalty0 1787--1809, 2020.
\newblock \doi{10.1134/S0965542520110020}.

\bibitem[B{\"a}r and Hanke(2022)]{BH}
C.~B{\"a}r and B.~Hanke.
\newblock Local flexibility for open partial differential relations.
\newblock \emph{Communications on Pure and Applied Mathematics}, 75\penalty0
  (6):\penalty0 1377--1415, 2022.
\newblock \doi{10.1002/cpa.21982}.

\bibitem[Ben-Tal et~al.(2009)Ben-Tal, El~Ghaoui, and
  Nemirovski]{BenTalElGhaouiNemirovski2009}
A.~Ben-Tal, L.~El~Ghaoui, and A.~Nemirovski.
\newblock \emph{Robust Optimization}.
\newblock Princeton University Press, Princeton, 2009.

\bibitem[Borodich et~al.(2023)Borodich, Kormakov, Kovalev, Beznosikov, and
  Gasnikov]{BKK}
E.~Borodich, G.~Kormakov, D.~Kovalev, A.~Beznosikov, and A.~Gasnikov.
\newblock Optimal algorithm with complexity separation for strongly
  convex-strongly concave composite saddle point problems, 2023.
\newblock \href{https://arxiv.org/abs/2307.12946}{arXiv:2307.12946}.

\bibitem[Borodich et~al.(2025)Borodich, Gasnikov, and
  Kovalev]{borodich2025linear}
E.~Borodich, A.~Gasnikov, and D.~Kovalev.
\newblock On linear convergence in smooth convex-concave bilinearly-coupled
  saddle-point optimization: Lower bounds and optimal algorithms.
\newblock In \emph{Proceedings of the 42nd International Conference on Machine
  Learning}, volume 267 of \emph{Proceedings of Machine Learning Research},
  pages 5045--5100, 2025.
\newblock URL \url{https://proceedings.mlr.press/v267/borodich25a.html}.

\bibitem[Carmon et~al.(2020)Carmon, Duchi, Hinder, and Sidford]{CDHS}
Y.~Carmon, J.~C. Duchi, O.~Hinder, and A.~Sidford.
\newblock Lower bounds for finding stationary points {I}.
\newblock \emph{Mathematical Programming}, 184\penalty0 (1--2):\penalty0
  71--120, 2020.
\newblock \doi{10.1007/s10107-019-01406-y}.

\bibitem[Chambolle and Pock(2011)]{ChambollePock2011}
A.~Chambolle and T.~Pock.
\newblock A first-order primal-dual algorithm for convex problems with
  applications to imaging.
\newblock \emph{Journal of Mathematical Imaging and Vision}, 40\penalty0
  (1):\penalty0 120--145, 2011.
\newblock \doi{10.1007/s10851-010-0251-1}.

\bibitem[Chen et~al.(2017)Chen, Lan, and Ouyang]{ChenLanOuyang2017}
Y.~Chen, G.~Lan, and Y.~Ouyang.
\newblock Accelerated schemes for a class of variational inequalities.
\newblock \emph{Mathematical Programming}, 165\penalty0 (1):\penalty0 113--149,
  2017.
\newblock \doi{10.1007/s10107-017-1161-4}.

\bibitem[Criscitiello and Boumal(2022)]{CB}
C.~Criscitiello and N.~Boumal.
\newblock Negative curvature obstructs acceleration for strongly geodesically
  convex optimization, even with exact first-order oracles.
\newblock In \emph{Proceedings of the 35th Conference on Learning Theory},
  volume 178 of \emph{Proceedings of Machine Learning Research}, pages
  496--542, 2022.
\newblock URL \url{https://proceedings.mlr.press/v178/criscitiello22a.html}.

\bibitem[Derezi{\'n}ski et~al.(2026)Derezi{\'n}ski, Epperly, and Meyer]{DEM}
M.~Derezi{\'n}ski, E.~N. Epperly, and R.~A. Meyer.
\newblock The matrix-vector complexity of {$Ax=b$}, 2026.
\newblock \href{https://arxiv.org/abs/2602.04842}{arXiv:2602.04842}.

\bibitem[Devolder et~al.(2014)Devolder, Glineur, and
  Nesterov]{DevolderGlineurNesterov2014}
O.~Devolder, F.~Glineur, and Y.~Nesterov.
\newblock First-order methods of smooth convex optimization with inexact
  oracle.
\newblock \emph{Mathematical Programming}, 146\penalty0 (1--2):\penalty0
  37--75, 2014.
\newblock \doi{10.1007/s10107-013-0677-5}.

\bibitem[Ibrahim et~al.(2020)Ibrahim, Azizian, Gidel, and
  Mitliagkas]{Ibrahim2020}
A.~Ibrahim, W.~Azizian, G.~Gidel, and I.~Mitliagkas.
\newblock Linear lower bounds and conditioning of differentiable games.
\newblock In \emph{Proceedings of the 37th International Conference on Machine
  Learning}, volume 119 of \emph{Proceedings of Machine Learning Research},
  pages 4583--4593, 2020.
\newblock \href{https://arxiv.org/abs/1906.07300}{arXiv:1906.07300}.

\bibitem[Jin et~al.(2022)Jin, Sidford, and Tian]{JST}
Y.~Jin, A.~Sidford, and K.~Tian.
\newblock Sharper rates for separable minimax and finite sum optimization via
  primal-dual extragradient methods.
\newblock In \emph{Proceedings of the 35th Conference on Learning Theory},
  volume 178 of \emph{Proceedings of Machine Learning Research}, pages
  4362--4415, 2022.
\newblock URL \url{https://proceedings.mlr.press/v178/jin22b.html}.

\bibitem[Korpelevich(1976)]{Korpelevich1976}
G.~M. Korpelevich.
\newblock The extragradient method for finding saddle points and other
  problems.
\newblock \emph{Ekonomika i Matematicheskie Metody}, 12\penalty0 (4):\penalty0
  747--756, 1976.
\newblock In Russian.

\bibitem[Kovalev and Gasnikov(2022)]{KG}
D.~Kovalev and A.~Gasnikov.
\newblock The first optimal algorithm for smooth and
  strongly-convex-strongly-concave minimax optimization.
\newblock In \emph{Advances in Neural Information Processing Systems},
  volume~35, pages 14691--14703, 2022.
\newblock \href{https://arxiv.org/abs/2205.05653}{arXiv:2205.05653}.
  \href{https://proceedings.neurips.cc/paper_files/paper/2022/file/5e2ed801f62102f531d109d7c6e1b62f-Supplemental-Conference.pdf\#page=14}{Supplement,
  Appendix~A, p.~14}.

\bibitem[Kovalev et~al.(2022)Kovalev, Gasnikov, and Richt{\'a}rik]{KGR}
D.~Kovalev, A.~Gasnikov, and P.~Richt{\'a}rik.
\newblock Accelerated primal-dual gradient method for smooth and convex-concave
  saddle-point problems with bilinear coupling.
\newblock In \emph{Advances in Neural Information Processing Systems},
  volume~35, pages 21725--21737, 2022.
\newblock \href{https://arxiv.org/abs/2112.15199}{arXiv:2112.15199}.

\bibitem[Lan(2016)]{Lan2016}
G.~Lan.
\newblock Gradient sliding for composite optimization.
\newblock \emph{Mathematical Programming}, 159\penalty0 (1--2):\penalty0
  201--235, 2016.
\newblock \doi{10.1007/s10107-015-0955-5}.

\bibitem[Lan and Ouyang(2021)]{LanOuyang2021}
G.~Lan and Y.~Ouyang.
\newblock Mirror-prox sliding methods for solving a class of monotone
  variational inequalities, 2021.
\newblock \href{https://arxiv.org/abs/2111.00996}{arXiv:2111.00996}.

\bibitem[Lan and Ouyang(2022)]{LO}
G.~Lan and Y.~Ouyang.
\newblock Accelerated gradient sliding for structured convex optimization.
\newblock \emph{Computational Optimization and Applications}, 82\penalty0
  (2):\penalty0 361--394, 2022.
\newblock \doi{10.1007/s10589-022-00365-z}.

\bibitem[Lan et~al.(2026)Lan, Ouyang, and Zhang]{LOZ}
G.~Lan, Y.~Ouyang, and Z.~Zhang.
\newblock Optimal and parameter-free gradient minimization methods for convex
  and nonconvex optimization.
\newblock \emph{Mathematical Programming}, 2026.
\newblock \doi{10.1007/s10107-026-02352-2}.

\bibitem[Lee et~al.(2026)Lee, Ryu, and Yun]{NOD}
J.~Lee, E.~K. Ryu, and C.~Yun.
\newblock {Nesterov} acceleration with operator decomposition, 2026.
\newblock \href{https://arxiv.org/abs/2604.11105}{arXiv:2604.11105}.

\bibitem[Li et~al.(2023)Li, Yuan, Gidel, Gu, and Jordan]{AGOG}
C.~J. Li, H.~Yuan, G.~Gidel, Q.~Gu, and M.~I. Jordan.
\newblock {Nesterov} meets optimism: Rate-optimal separable minimax
  optimization.
\newblock In \emph{Proceedings of the 40th International Conference on Machine
  Learning}, volume 202 of \emph{Proceedings of Machine Learning Research},
  pages 20351--20383, 2023.
\newblock URL \url{https://proceedings.mlr.press/v202/li23aq.html}.

\bibitem[Li et~al.(2026)Li, Zhang, Zhang, Wu, Zheng, Fang, Li, and Lin]{LiJet}
Y.~Li, H.~Zhang, C.~Zhang, W.~Wu, C.~Zheng, C.~Fang, H.~Li, and Z.~Lin.
\newblock Near-optimal higher-order oracle complexity for convex--concave
  minimax optimization, 2026.
\newblock \href{https://arxiv.org/abs/2609.28246}{arXiv:2609.28246}.

\bibitem[Lin et~al.(2020)Lin, Jin, and Jordan]{LJJ}
T.~Lin, C.~Jin, and M.~I. Jordan.
\newblock Near-optimal algorithms for minimax optimization.
\newblock In \emph{Proceedings of the 33rd Conference on Learning Theory},
  volume 125 of \emph{Proceedings of Machine Learning Research}, pages
  2738--2779, 2020.
\newblock URL \url{https://proceedings.mlr.press/v125/lin20a.html}.

\bibitem[Lu(2021)]{Lu}
Y.~M. Lu.
\newblock {Householder Dice}: A matrix-free algorithm for simulating dynamics
  on {G}aussian and random orthogonal ensembles.
\newblock \emph{IEEE Transactions on Information Theory}, 67\penalty0
  (12):\penalty0 8264--8272, 2021.
\newblock \doi{10.1109/TIT.2021.3114351}.

\bibitem[Luo et~al.(2026)Luo, Rodomanov, and Stich]{LRS}
R.~Luo, A.~Rodomanov, and S.~U. Stich.
\newblock Efficient gradient methods for distributed saddle problems, 2026.
\newblock \href{https://arxiv.org/abs/2605.18604}{arXiv:2605.18604}.

\bibitem[Nemirovsky and Yudin(1983)]{NemirovskyYudin1983}
A.~S. Nemirovsky and D.~B. Yudin.
\newblock \emph{Problem Complexity and Method Efficiency in Optimization}.
\newblock John Wiley \& Sons, New York, 1983.

\bibitem[Nesterov(2015)]{Nesterov2015}
Y.~Nesterov.
\newblock Universal gradient methods for convex optimization problems.
\newblock \emph{Mathematical Programming}, 152\penalty0 (1--2):\penalty0
  381--404, 2015.
\newblock \doi{10.1007/s10107-014-0790-0}.

\bibitem[Nesterov(2018)]{Nesterov2018}
Y.~Nesterov.
\newblock \emph{Lectures on Convex Optimization}, volume 137 of \emph{Springer
  Optimization and Its Applications}.
\newblock Springer, Cham, 2nd edition, 2018.
\newblock \doi{10.1007/978-3-319-91578-4}.

\bibitem[Nguyen and Gasnikov(2026)]{NG2026}
N.~T. Nguyen and A.~Gasnikov.
\newblock Sliding methods for {H}{\"o}lder-smooth convex--concave minimax
  optimization with bilinear coupling, 2026.
\newblock \href{https://arxiv.org/abs/2608.03846}{arXiv:2608.03846}.

\bibitem[Nguyen et~al.(2026)Nguyen, Dorofeev, Podlipnova, Dorn, and
  Gasnikov]{Ng}
N.~T. Nguyen, I.~Dorofeev, I.~Podlipnova, Y.~Dorn, and A.~Gasnikov.
\newblock Complexity of multiblock convex--concave saddle-point problems with
  general smooth coupling, 2026.
\newblock \href{https://arxiv.org/abs/2610.12656}{arXiv:2610.12656}.

\bibitem[Thekumparampil et~al.(2022)Thekumparampil, He, and
  Oh]{Thekumparampil2022}
K.~K. Thekumparampil, N.~He, and S.~Oh.
\newblock Lifted primal-dual method for bilinearly coupled smooth minimax
  optimization.
\newblock In \emph{Proceedings of the 25th International Conference on
  Artificial Intelligence and Statistics}, volume 151 of \emph{Proceedings of
  Machine Learning Research}, pages 4281--4308, 2022.
\newblock URL \url{https://proceedings.mlr.press/v151/thekumparampil22a.html}.

\bibitem[Tominin et~al.(2021)Tominin, Tominin, Borodich, Kovalev, Gasnikov, and
  Dvurechensky]{Tominin}
V.~Tominin, Y.~Tominin, E.~Borodich, D.~Kovalev, A.~Gasnikov, and
  P.~Dvurechensky.
\newblock On accelerated methods for saddle-point problems with composite
  structure, 2021.
\newblock \href{https://arxiv.org/abs/2103.09344}{arXiv:2103.09344}.

\bibitem[Wang and Li(2020)]{WL}
Y.~Wang and J.~Li.
\newblock Improved algorithms for convex-concave minimax optimization.
\newblock In \emph{Advances in Neural Information Processing Systems},
  volume~33, pages 4800--4810, 2020.
\newblock \href{https://arxiv.org/abs/2006.06359}{arXiv:2006.06359}.

\bibitem[Woodworth and Srebro(2016)]{WS}
B.~Woodworth and N.~Srebro.
\newblock Tight complexity bounds for optimizing composite objectives.
\newblock In \emph{Advances in Neural Information Processing Systems},
  volume~29, 2016.
\newblock \href{https://arxiv.org/abs/1605.08003}{arXiv:1605.08003}.

\bibitem[Wu et~al.(2026)Wu, Zhang, Zhang, Li, Zheng, Fang, Li, and Lin]{Wu}
W.~Wu, H.~Zhang, C.~Zhang, Y.~Li, C.~Zheng, C.~Fang, H.~Li, and Z.~Lin.
\newblock Sharp fresh-gradient complexity of nonconvex--strongly-concave
  minimax optimization, 2026.
\newblock \href{https://arxiv.org/abs/2610.00229}{arXiv:2610.00229}.

\bibitem[Zhang et~al.(2026)Zhang, Wu, Zhang, Zhang, Zheng, Fang, Li, and
  Lin]{ZhangH}
H.~Zhang, W.~Wu, F.~Zhang, C.~Zhang, C.~Zheng, C.~Fang, H.~Li, and Z.~Lin.
\newblock Matching randomized first-order bounds for higher-order smooth
  nonconvex optimization, 2026.
\newblock \href{https://arxiv.org/abs/2610.17074}{arXiv:2610.17074}.

\bibitem[Zhang et~al.(2022)Zhang, Hong, and Zhang]{ZHZ}
J.~Zhang, M.~Hong, and S.~Zhang.
\newblock On lower iteration complexity bounds for the convex concave saddle
  point problems.
\newblock \emph{Mathematical Programming}, 194\penalty0 (1--2):\penalty0
  901--935, 2022.
\newblock \doi{10.1007/s10107-021-01660-z}.

\bibitem[Zhang and Xu(2026)]{ZX}
M.~Zhang and Z.~Xu.
\newblock Near-optimal single-loop predictor--corrector extragradient method
  for strongly convex--strongly concave minimax optimization, 2026.
\newblock \href{https://arxiv.org/abs/2609.20327}{arXiv:2609.20327}.

\end{thebibliography}

\appendix
\section{Proofs for the upper bound}\label{app:upper}

Throughout this appendix we work with a normalized problem in the sense of Section~\ref{sec:normalization}: both strong convexity parameters equal one, the field is
\[
 E(z)=z+\beta+\bigl(\grad p(x),\grad q(y)\bigr)+\PhiG(z)
\]
with a known vector $\beta$, the functions $p,q$ are convex with $P$- and $Q$-Lipschitz gradients, and $G$ is convex--concave and satisfies \eqref{eq:block} with the constants $X,Y,c$ in place of $L_{xx},L_{yy},L_{xy}$. The saddle point is denoted by $z^*=(x^*,y^*)$.

\subsection{Normalization}\label{app:norm}

\begin{lemma}\label{lem:rem}
Let $0<\mu\le L$, and let $h$ be $\mu$-strongly convex with $L$-Lipschitz gradient. Then $\phi(u)=h(u)-\frac\mu2\sq u$ is convex and its gradient is $(L-\mu)$-Lipschitz.
\end{lemma}

\begin{proof}
Strong convexity of $h$ gives $\phi(w)\ge\phi(u)+\ip{\grad\phi(u)}{w-u}$, so $\phi$ is convex. The quadratic upper bound $h(w)\le h(u)+\ip{\grad h(u)}{w-u}+\frac L2\sq{w-u}$ gives
\begin{equation}\label{eq:upperphi}
 \phi(w)\le\phi(u)+\ip{\grad\phi(u)}{w-u}+\frac M2\sq{w-u},\qquad M=L-\mu .
\end{equation}
If $M=0$, the two bounds show that $\phi$ is affine. Let $M>0$ and fix $v$. The function $\phi_v(w)=\phi(w)-\ip{\grad\phi(v)}{w}$ is convex, satisfies \eqref{eq:upperphi} and is minimized at $v$. Applying \eqref{eq:upperphi} to $\phi_v$ at $u$ with $w=u-\frac1M\grad\phi_v(u)$, and then at $v$ with $w=u$, we get
\[
 \frac1{2M}\sq{\grad\phi_v(u)}\le\phi_v(u)-\phi_v(v)\le\frac M2\sq{u-v}.
\]
Since $\grad\phi_v(u)=\grad\phi(u)-\grad\phi(v)$, this is the claim.
\end{proof}

\parhead{Reduction to a normalized problem.}
Let $S=\diag(\sqrt{\mu_x}I,\sqrt{\mu_y}I)$ and consider $\tilde F(\tilde z)=F(S^{-1}\tilde z)$. Then $\norm{\tilde z}=\norm{S^{-1}\tilde z}_\mu$, the gradients of the transformed functions at $\tilde z$ are obtained from the original gradients at $S^{-1}\tilde z$ by multiplication with $S^{-1}$, and the transformed $f$ and $g$ are $1$-strongly convex with smoothness constants $\kf$ and $\kg$. By Lemma~\ref{lem:rem}, $p=f-\frac12\sq\cdot$ and $q=g-\frac12\sq\cdot$ are convex with $(\kf-1)$- and $(\kg-1)$-Lipschitz gradients, and the transformed coupling satisfies \eqref{eq:block} with the constants $\kxx,\kyy,\kxy$.

\parhead{Monotonicity and the saddle point.}
Convexity of $G(\cdot,y)$ and concavity of $G(x,\cdot)$ give, for all $z,z'$,
\[
 \ip{\PhiG(z)}{z-z'}\ge G(x,y')-G(x',y),
\]
and adding the same inequality with $z,z'$ exchanged shows that $\PhiG$ is monotone. Splitting the increment of each partial gradient into the parts caused by the change of $x$ and of $y$ and using \eqref{eq:block}, we obtain
\begin{equation}\label{eq:lipG}
 \norm{\PhiG(z)-\PhiG(z')}\le\bigl(\max\{X,Y\}+c\bigr)\norm{z-z'} .
\end{equation}
Hence $E$ is $1$-strongly monotone and Lipschitz. For such a field with strong monotonicity parameter $m$ and Lipschitz constant $L_E$, the map $z\mapsto z-\tau E(z)$ is a contraction when $0<\tau<2m/L_E^2$, so $E$ has a unique zero, and by the first-order optimality conditions this zero is the unique saddle point.

\subsection{The choice of the factors \texorpdfstring{$s$}{s} and \texorpdfstring{$t$}{t}}

\begin{lemma}\label{lem:stchoice}
Let $c_+=\max\{1,c\}$ and $K=1+\sqrt{\max\{X,Y\}}+c+\sqrt{c\sqrt{XY}}$. For
\[
 t=\max\Bigl\{1,\frac{c_+\sqrt Y}{K}\Bigr\},\qquad s=\frac{c_+}{t}
\]
we have $s,t\ge1$, $st=c_+$ and $\BG(s,t)=st+t\sqrt X+s\sqrt Y\le3K$.
\end{lemma}

\begin{proof}
Since $\sqrt Y\le K$, we have $t\le c_+$ and thus $s\ge1$. Clearly $st=c_+\le1+c\le K$. If $t=1$, then $t\sqrt X=\sqrt X\le K$ and $s\sqrt Y=c_+\sqrt Y\le K$ by the definition of $t$. If $t>1$, then $s\sqrt Y=K$ and $t\sqrt X=c_+\sqrt{XY}/K$. For $c\ge1$ we have $c_+\sqrt{XY}=c\sqrt{XY}\le K^2$, and for $c<1$ we have $c_+\sqrt{XY}=\sqrt{XY}\le\max\{X,Y\}\le K^2$. In all cases each of the three terms is at most $K$.
\end{proof}

Conversely, for all admissible $s,t$ the inequality between the arithmetic and the geometric mean gives $t\sqrt X+s\sqrt Y\ge2\sqrt{c_+\sqrt{XY}}$, so the mixed summand cannot be avoided by a different choice of the factors.

\subsection{Proof of Lemma~\ref{lem:reslemma}}\label{app:reslemma}

We prove the lemma in the following slightly more general form. The field is $E(z)=z+\beta+\sum_{a\in I}C_a(z)$ with a known $\beta$ and at most three monotone operators $C_a$ with Lipschitz constants $L_a$. In the saddle-point case these are $(\grad p,0)$, $(0,\grad q)$ and $\PhiG$ with the constants $P$, $Q$ and $\max\{X,Y\}+c$, see \eqref{eq:lipG}. The halving routine is applied to the fields $E_j/m_j$, which are again normalized, with the constants $P/m_j$, $Q/m_j$, $X/m_j$, $Y/m_j$, $c/m_j$ and with some of the components replaced by constants. We assume that for each of these fields it halves the distance to the zero, from any starting point, with at most $H\,W_{a,j}$ calls of each active oracle, where $W_{a,j}$ are the weights \eqref{eq:weights} of $E_j/m_j$ computed with the factors $s_j,t_j$ specified below.

\parhead{Notation.}
Let $r_j$ be the zero of $E_j$, let $R=\norm{u-r_0}$ and $e_j=\norm{b_j-r_j}$. Let $J$ be the level at which the algorithm stops, so that $I_J=\emptyset$ and $v=b_J=r_J$, $e_J=0$. The algorithm stops because $m_j\to\infty$.

\parhead{Displacement of the zeros.}
By the update rule, for every $z$
\begin{equation}\label{eq:increment}
 E_{j+1}(z)-E_j(z)=m_j(z-b_j)+\sum_{a\in S_j}\bigl(C_a(b_j)-C_a(z)\bigr),
\end{equation}
and since $L_a\le2m_j$ for $a\in S_j$ and there are at most three components, the norm of the right-hand side is at most $7m_j\norm{z-b_j}$. At $z=r_j$ this gives $\norm{E_{j+1}(r_j)}\le7m_je_j$. The field $E_{j+1}$ is $2m_j$-strongly monotone and vanishes at $r_{j+1}$, hence
\[
 \norm{r_j-r_{j+1}}\le\tfrac72e_j,\qquad \norm{b_j-r_{j+1}}\le\tfrac92e_j .
\]
Thirteen halvings started at $b_j$ give $e_{j+1}\le2^{-13}\cdot\frac92e_j\le\frac{e_j}{1024}$, and thirteen halvings started at $u$ give $e_0\le\frac{R}{8192}$. Consequently
\[
 \norm{v-b_j}\le\sum_{\ell=j}^{J-1}\norm{b_\ell-b_{\ell+1}}\le\sum_{\ell=j}^{J-1}\bigl(\tfrac92e_\ell+e_{\ell+1}\bigr)\le5e_j,
 \qquad \norm{v-r_0}\le6e_0 .
\]

\parhead{The residual.}
Since $E_0=E$ and $E_J(v)=0$, summing \eqref{eq:increment} at $z=v$ over $j<J$ yields
\[
 \norm{E(v)}\le\sum_{j=0}^{J-1}7m_j\norm{v-b_j}\le35\sum_{j\ge0}2^je_j\le35R\sum_{j\ge0}\frac{2^j}{1024^{j+1}}=\frac{35R}{1022},
\]
where we used $e_j\le R/1024^{j+1}$. On the other hand $\norm{v-u}\ge R-\norm{v-r_0}\ge(1-\frac6{8192})R$. Since $\frac{35}{1022}<\frac1{16}(1-\frac6{8192})$, this proves \eqref{eq:res}. The argument includes the cases $R=0$ and $J=0$.

\parhead{The number of calls.}
At level $j$ every call of a transformed oracle costs one call of the original one. Consider a component that is active at a level $j\ge1$. It was not frozen at level $j-1$, so $L_a>2m_{j-1}=m_j$. Write $m=m_j$.

For a function, say $p$, the weight at level $j$ is $\sqrt{1+P/m}\le\sqrt{2P/m}\le2W_p/\sqrt m$.

For the coupling let $\gamma=\max\{1,c/m\}$ and put $s_j=\min\{s,\gamma\}$, $t_j=\gamma/s_j$. Since $\gamma\le st$, we have $1\le s_j\le s$, $1\le t_j\le t$ and $s_jt_j=\gamma$, so these are admissible factors for $E_j/m_j$, and they are not larger than $s,t$. From $m<\max\{X,Y\}+c$ we get
\[
 \sqrt m\le\sqrt{\max\{X,Y\}}+\sqrt c\le\BG(s,t),\qquad \frac c{\sqrt m}\le st\le\BG(s,t),
\]
hence $\gamma\sqrt m\le\BG(s,t)$, and the weight of the coupling at level $j$ satisfies
\[
 \gamma+t_j\sqrt{X/m}+s_j\sqrt{Y/m}\le\frac{2\,\BG(s,t)}{\sqrt m}.
\]
At level $0$ the weights are the original ones. Therefore, for every component,
\[
 \sum_{j=0}^{J-1}W_{a,j}\le W_a\Bigl(1+2\sum_{j\ge1}2^{-j/2}\Bigr)\le6W_a .
\]
Each active level costs thirteen halvings, and each component is evaluated once more when it is frozen. The total number of calls of oracle $a$ is at most $13H\cdot6W_a+1\le79HW_a$. \qed

\medskip
The same proof applies to a field $E(z)=z+\beta+\sum_a\grad\phi_a(z)$ with one or two smooth convex functions and the weights $\sqrt{1+L_a}$; we use this in Lemmas~\ref{lem:two} and~\ref{lem:smallcross}.

\subsection{The inner problems of Algorithm~\ref{alg:outer}}

\begin{lemma}\label{lem:innerparams}
Consider step $i$ of Algorithm~\ref{alg:outer} with parameters $B$ and $A=A_i$, and let $M=\diag\bigl(\frac BA I,B\,I\bigr)$. In the variable $Z=M^{1/2}z$ the field $M^{-1/2}D_i(M^{-1/2}Z)$ is the field of a normalized problem in which explicit terms are absent, and whose constants are
\begin{equation}\label{eq:innerparams}
 P'=\frac{\alpha_i^2AP}{B},\qquad Q'=\frac QB,\qquad X'=\frac{A(1+X)}{B},\qquad Y'=\frac{1+Y}{B},\qquad c'=\frac{c\sqrt A}{B}
\end{equation}
for the implicit terms and for the coupling. Condition \eqref{eq:inner} is the condition $\norm{E'(Z)}\le\frac1{16}\norm{Z-Z_c}$ for this field $E'$, where $Z_c=M^{1/2}(u_{i-1},h_i)$. One call of a transformed oracle costs one call of the original one.
\end{lemma}

\begin{proof}
By \eqref{eq:Psi},
\[
 D_i(z)=\Bigl(x+\grad_xG(z)+\grad\pi_i(x)-\tfrac{A_{i-1}}{A}w_{i-1},\ \ y+\grad\chi_i(y)-\grad_yG(z)\Bigr)+M(z-z_c),\qquad z_c=(u_{i-1},h_i).
\]
The term $M(z-z_c)$ becomes $Z-Z_c$ after the change of variables. The remaining terms form the saddle field of $\tilde G(x,y)=G(x,y)+\frac12\sq x-\frac12\sq y$, the gradients of the implicit terms, and known constants. Passing from $Z$ to $z$ multiplies $x$ by $\sqrt{A/B}$ and $y$ by $1/\sqrt B$. The diagonal constants of $\tilde G$ are $1+X$ and $1+Y$ and its cross constant is $c$, which gives $X'$, $Y'$ and $c'$. An implicit $q$ gives $Q'=Q/B$. An implicit $p$ enters through $\pi_i(x)=p((1-\alpha_i)\bar x_{i-1}+\alpha_ix)$, whose smoothness constant in $x$ is $\alpha_i^2P$, which gives $P'$. Finally, $\norm{M^{-1/2}D_i(z)}^2$ and $\norm{Z-Z_c}^2$ are the two sides of \eqref{eq:inner} up to the factor $\frac1{256}$.
\end{proof}

For $B=64n^2$ and $1\le i\le k=\lceil32n\rceil\le33n$ we have $A\le\frac{33n\cdot34n}{2}=561n^2\le9B$ and $A\alpha_i^2=\frac{2i}{i+1}\le2$. Hence
\begin{equation}\label{eq:innerbounds}
 P'\le\frac{2P}{B},\qquad Q'=\frac QB,\qquad X'\le9(1+X),\qquad Y'=\frac{1+Y}{B},\qquad c'\le\frac{3c}{\sqrt B}\le\frac cn,
\end{equation}
which are the entries of Table~\ref{tab:inner}.

\subsection{Proof of Lemma~\ref{lem:energy}}\label{app:energy}

We write $R(x,y)=\frac12\sq x+G(x,y)$, so that $F=p+R-g$ in normalized variables and $w_i=\grad_xR(x_i,y_i)$. Fix a step $i$ and omit this index: $A=A_i$, $\alpha=\alpha_i$, $h=h_i$, $(x,y)=(x_i,y_i)$, $\bar x=\bar x_i$, $w=w_i$, $a=a_i$, $d=d_i$, and the subscript ``$-$'' refers to step $i-1$. Let $r=Aw-A_-w_-+ia$, so that the updates read $u=u_--r/B$ and $v=v_--id/(2B)$, and let $\xi$ be the point at which $\grad p$ is evaluated: $\xi=(1-\alpha)\bar x_-+\alpha u_-$ if $p$ is explicit and $\xi=\bar x$ otherwise. Similarly $\grad q$ is evaluated at $\eta=h$ or at $\eta=y$. With $M=\diag(\frac BA I,B\,I)$ and $z_c=(u_-,h)$ we have
\begin{equation}\label{eq:Dform}
 D_i(z)=\Bigl(\frac rA,\,d\Bigr)+M(z-z_c),
\end{equation}
and condition \eqref{eq:inner} reads $\norm{D_i(z)}_{M^{-1}}\le\frac1{16}\norm{z-z_c}_M$, where $\norm{z}_M^2=\ip{Mz}{z}$.

\parhead{The potential.}
To handle the difference $Aw-A_-w_-$ we use the partial conjugate
\[
 \cJ(w,y)=g(y)+\max_{\tilde x}\bigl\{\ip{w}{\tilde x}-R(\tilde x,y)\bigr\}.
\]
Since $R(\cdot,y)$ is $1$-strongly convex, the maximum is attained at a unique point; for $w=\grad_xR(x,y)$ this point is $x$. The algorithm never evaluates $\cJ$. Let $C_*=g(y^*)-R(x^*,y^*)$, $a_*=\grad p(x^*)$,
\[
 D_p(b)=p(b)-p(x^*)-\ip{a_*}{b-x^*}\ge0,
\]
and define, for $i\ge1$,
\[
 \Delta_i=\cJ(w_i,y_i)-\ip{w_i}{x^*}-C_*+D_p(\bar x_i),\qquad
 \cE_i=A_i\Delta_i+\frac B2\sq{u_i-x^*}+B\sq{v_i-y^*},
\]
and $\cE_0=\frac B2\sq{u_0-x^*}+B\sq{v_0-y^*}$. Using $\cJ(w,y)=g(y)+\ip wx-R(x,y)$ we get
\begin{align*}
 \cJ(w,y)-\ip{w}{x^*}-C_*
 &=\bigl[g(y)-R(x^*,y)-g(y^*)+R(x^*,y^*)\bigr]+\bigl[R(x^*,y)-R(x,y)-\ip{w}{x^*-x}\bigr]\\
 &\ge\tfrac12\sq{y-y^*}+\tfrac12\sq{x-x^*}.
\end{align*}
Indeed, the function $g-R(x^*,\cdot)$ is $1$-strongly convex and is minimized at $y^*$ by the optimality condition in $y$, and the second bracket is the remainder of the first-order expansion of the $1$-strongly convex function $R(\cdot,y)$ at $x$. In particular
\begin{equation}\label{eq:Elower}
 \cE_i\ge\frac{A_i}2\sq{y_i-y^*}.
\end{equation}

\parhead{An inequality in $y$.}
Let $Q_e=Q$ if $q$ is explicit and $Q_e=0$ otherwise. For every $\tilde y$,
\begin{equation}\label{eq:yineq}
 g(y)-R(x,y)-g(\tilde y)+R(x,\tilde y)\le\ip{d}{y-\tilde y}+\frac{Q_e}2\sq{y-h}.
\end{equation}
This follows from convexity of $\frac12\sq\cdot$ and of $-G(x,\cdot)$, and for the term $q$ from convexity if $\eta=y$, and from the quadratic upper bound of $q$ at $h$ for $q(y)$ together with the supporting hyperplane at $h$ for $q(\tilde y)$ if $\eta=h$. We apply \eqref{eq:yineq} with $\tilde y=y_-$ and with $\tilde y=y^*$, multiply by $A_-$ and by $i$ and add. Using $x$ as a trial point in the maximum that defines $\cJ(w_-,y_-)$, and the identity
\[
 Ay-A_-y_--iy^*=A(y-h)+i(v_--y^*),
\]
which follows from $Ah=A_-y_-+iv_-$, we obtain
\begin{equation}\label{eq:Jdiff}
\begin{aligned}
 A\cJ(w,y)-A_-\cJ(w_-,y_-)\le{}&\ip{Aw-A_-w_-}{x}+i\bigl[g(y^*)-R(x,y^*)\bigr]\\
 &+A\ip{d}{y-h}+i\ip{d}{v_--y^*}+\frac{AQ_e}2\sq{y-h}.
\end{aligned}
\end{equation}

\parhead{An inequality in $x$.}
Let $P_e=P$ if $p$ is explicit and $P_e=0$ otherwise. We use the quadratic upper bound of $p$ at $\xi$ for $p(\bar x)$ and the supporting hyperplanes at $\xi$ for $p(\bar x_-)$ and $p(x^*)$. Since $A\bar x-A_-\bar x_-=ix$, and $\bar x-\xi$ equals $\alpha(x-u_-)$ in the explicit case and zero otherwise, this gives
\begin{equation}\label{eq:Dpdiff}
 AD_p(\bar x)-A_-D_p(\bar x_-)\le i\ip{a-a_*}{x-x^*}+\frac{A\alpha^2P_e}2\sq{x-u_-}.
\end{equation}
Moreover, $\grad_xR(x^*,y^*)=-a_*$ by the optimality condition in $x$, and strong convexity of $R(\cdot,y^*)$ gives
\begin{equation}\label{eq:Rstar}
 R(x^*,y^*)-R(x,y^*)-\ip{a_*}{x-x^*}\le-\tfrac12\sq{x-x^*}.
\end{equation}

\parhead{The decrease of the potential.}
Adding \eqref{eq:Jdiff}, \eqref{eq:Dpdiff} and $i$ times \eqref{eq:Rstar}, the terms with $a_*$ cancel, and with
$\mathcal L_i=\frac12\bigl(A\alpha^2P_e\sq{x-u_-}+AQ_e\sq{y-h}\bigr)$ we arrive at
\[
 A\Delta_i-A_-\Delta_{i-1}+\frac i2\sq{x-x^*}\le\ip{r}{x-x^*}+A\ip{d}{y-h}+i\ip{d}{v_--y^*}+\mathcal L_i .
\]
Expanding the squares $\sq{u-x^*}$ and $\sq{v-y^*}$ with the update rules cancels $\ip{r}{u_--x^*}$ and $i\ip{d}{v_--y^*}$, and using $i^2\le2A$ we get
\begin{align*}
 \cE_i-\cE_{i-1}+\frac i2\sq{x-x^*}
 &\le\ip{r}{x-u_-}+\frac1{2B}\sq r+A\ip{d}{y-h}+\frac{A}{2B}\sq{d}+\mathcal L_i\\
 &=\frac A2\Bigl(\norm{D_i(z)}_{M^{-1}}^2-\norm{z-z_c}_M^2\Bigr)+\mathcal L_i ,
\end{align*}
where the equality is a direct computation from \eqref{eq:Dform}. Since $A\alpha^2\le2$ and $P_e,Q_e\le n^2$,
\[
 \mathcal L_i\le n^2\sq{x-u_-}+\frac{An^2}2\sq{y-h}\le\frac A2\cdot\frac{2n^2}{B}\norm{z-z_c}_M^2 .
\]
With \eqref{eq:inner} and $B=64n^2$ we conclude that
\begin{equation}\label{eq:energydrop}
 \cE_i-\cE_{i-1}+\frac i2\sq{x_i-x^*}\le\frac A2\Bigl(\frac1{256}+\frac1{32}-1\Bigr)\norm{z-z_c}_M^2\le0 .
\end{equation}

\parhead{Conclusion.}
By convexity of the squared norm, $A_i\sq{\bar x_i-x^*}\le A_{i-1}\sq{\bar x_{i-1}-x^*}+i\sq{x_i-x^*}$. Adding half of this inequality to \eqref{eq:energydrop}, summing over $i=1,\dots,k$ and using \eqref{eq:Elower} we get
\[
 \frac{A_k}2\Bigl(\sq{\bar x_k-x^*}+\sq{y_k-y^*}\Bigr)\le\cE_0\le B\sq{z^0-z^*} .
\]
Since $A_k\ge\frac{k^2}2\ge8B$, the left-hand side is at least $4B\sq{(\bar x_k,y_k)-z^*}$, which proves the lemma. \qed

\subsection{Two smooth terms of one variable}

\begin{lemma}\label{lem:two}
Let $\phi_1,\phi_2$ be convex functions with $L_1$- and $L_2$-Lipschitz gradients. For the problem
\[
 \min_y\Bigl\{\tfrac12\sq y+\phi_1(y)+\phi_2(y)\Bigr\}
\]
the distance to the minimizer can be halved with at most $H_2\sqrt{1+L_j}$ calls of each active oracle $\grad\phi_j$, where $H_2=90\,000$. If only one term is active, $H_1=33$ suffices.
\end{lemma}

\begin{proof}
A known affine term can be added to either function, and if both gradients are known constants the minimizer is available without any call.

\emph{One active term.} Let $\phi_1$ be active. We apply Algorithm~\ref{alg:outer} with a zero-dimensional $x$-space, $G=0$ and $q=\phi_1$ treated explicitly, with $n=\sqrt{1+L_1}$, so that $k=\lceil32n\rceil\le33n$. The inner condition can be met exactly: the equation $D_i^y=0$ reads $y+\grad\phi_1(h_i)+B(y-h_i)=0$ and is solved by $y_i=\frac{Bh_i-\grad\phi_1(h_i)}{1+B}$. Lemma~\ref{lem:energy} applies because $L_1\le n^2$, and the method uses one gradient per step.

\emph{Two active terms.} Let $L_1\le L_2$. We keep $n=\sqrt{1+L_1}$ and the explicit term $q=\phi_1$, and take $G(x,y)=-\phi_2(y)$. By Lemma~\ref{lem:innerparams} the inner problem is a normalized problem with the single active term $\phi_2(\cdot/\sqrt B)+\frac1{2B}\sq\cdot$, whose smoothness constant is $\frac{1+L_2}B$. We solve it by Algorithm~\ref{alg:relres} with the method of the first part as halving routine. By Lemma~\ref{lem:reslemma} this costs at most $79H_1\omega_2$ gradients of $\phi_2$, where $\omega_2=\sqrt{1+\frac{1+L_2}{B}}$, and one more gradient at the returned point is needed for the update. Since $n^2\omega_2^2=n^2+\frac{1+L_2}{64}\le\frac{65}{64}(1+L_2)$, the total number of gradients of $\phi_2$ is at most
\[
 k\,(79H_1\omega_2+1)\le33\,(79H_1+1)\sqrt{\tfrac{65}{64}}\sqrt{1+L_2}\le H_2\sqrt{1+L_2},
\]
and $\grad\phi_1$ is evaluated $k\le33\sqrt{1+L_1}$ times. Lemma~\ref{lem:energy} gives the contraction.
\end{proof}

\subsection{A small cross constant}

For a point $b=(b_x,b_y)$ define the decoupled function
\begin{equation}\label{eq:psi}
 \psi_b(z)=f(x)+G(x,b_y)+g(y)-G(b_x,y)+4\sq{z-b}.
\end{equation}

\begin{lemma}\label{lem:smallcross}
If $c\le1$, the distance to the saddle point can be halved with at most $H_0W_a$ calls of each active oracle $a$, where $W_a$ are the weights \eqref{eq:weights} with $s=t=1$ and $H_0=12\,(2\cdot79H_2+1)$.
\end{lemma}

\begin{proof}
Up to known affine terms, $\frac19\psi_b$ is the sum of the two functions
\[
 \tfrac12\sq x+\tfrac19p(x)+\tfrac19G(x,b_y)\qquad\text{and}\qquad\tfrac12\sq y+\tfrac19q(y)-\tfrac19G(b_x,y),
\]
each of which has the form treated in Lemma~\ref{lem:two}. Applying Algorithm~\ref{alg:relres} with the method of Lemma~\ref{lem:two} to both, started at $b_x$ and $b_y$, we obtain $v=(v_x,v_y)$ with $\norm{\grad\psi_b(v)}\le\frac9{16}\norm{v-b}$. We then evaluate the field at $v$ and set $b^+=b-\frac18E(v)$.

The two components of $E(v)+8(v-b)-\grad\psi_b(v)$ are $\grad_xG(v_x,v_y)-\grad_xG(v_x,b_y)$ and $-\grad_yG(v_x,v_y)+\grad_yG(b_x,v_y)$, whose norms are at most $c\norm{v_y-b_y}$ and $c\norm{v_x-b_x}$ by \eqref{eq:block}. Hence
\[
 8\norm{b^+-v}=\norm{E(v)+8(v-b)}\le\bigl(\tfrac9{16}+c\bigr)\norm{v-b}\le2\norm{v-b}.
\]
Using the identity $\sq{b^+-z^*}=\sq{b-z^*}-\sq{b-v}+\sq{b^+-v}-\frac14\ip{E(v)}{v-z^*}$, the equality $E(z^*)=0$ and the strong monotonicity of $E$, we get
\[
 \sq{b^+-z^*}\le\sq{b-z^*}-\tfrac{15}{16}\sq{b-v}-\tfrac14\sq{v-z^*}\le\tfrac78\sq{b-z^*},
\]
where the last step uses $\sq{b-z^*}\le2\sq{b-v}+2\sq{v-z^*}$. Twelve such corrections halve the distance, since $(\frac78)^{12}<\frac14$.

The weights of $\frac19p$ and $\frac19q$ do not exceed $W_p$ and $W_q$. One gradient of either section of $G$ costs one call of $\PhiG$, and the weights of the two sections satisfy $\sqrt{1+\frac X9}+\sqrt{1+\frac Y9}\le2(1+\sqrt X+\sqrt Y)=2\,\BG(1,1)$. By Lemma~\ref{lem:reslemma} each correction costs at most $2\cdot79H_2W_a$ calls of oracle $a$ for the two inner solves and one call for the correction itself.
\end{proof}

\subsection{Proof of Proposition~\ref{prop:weighted}}\label{app:weighted}

Let
\[
 d=\mathbf 1_{\{s>1\}}+\mathbf 1_{\{t>1\}}+\#\{\text{active terms among } p,q\}\in\{0,\dots,4\},\qquad C_d=13\,200^{\,d}H_0 .
\]
We prove by induction on $d$ that Algorithm~\ref{alg:halve} halves the distance with at most $C_dW_a$ calls of each active oracle $a$. Lemma~\ref{lem:smallcross} covers the case $s=t=1$ for every activity pattern, and in particular $d=0$. Let $c>1$. Exchanging the players and changing the sign of the objective exchanges the weights $W_p,W_q$ and the factors $s,t$ and does not change $\BG$, so we may assume $t>1$.

Choose $n$ by \eqref{eq:choose}. Then $1\le n\le t$, every explicit term has smoothness constant at most $n^2-1$, and the inner problems have the constants \eqref{eq:innerbounds}.

\parhead{The induction parameter decreases.}
Since $s\cdot\frac tn=\frac cn\ge1$ and $c'\le\frac cn$, the choice
\[
 \gamma=\max\{1,c'\},\qquad s'=\min\{s,\gamma\},\qquad t'=\frac\gamma{s'}
\]
gives admissible factors for the inner problem with $1\le s'\le s$ and $1\le t'\le\frac tn$. If $n=t$, then $t'=1$. If $n<t$, then at least one active term attains the minimum in \eqref{eq:choose}; it is explicit and therefore inactive in the inner problem. In both cases the parameter $d'$ of the inner problem is smaller than $d$. The rescalings and replacements made by Algorithm~\ref{alg:relres} do not increase $d'$, as shown in Section~\ref{app:reslemma}. Hence the induction hypothesis provides the halving routine required by Lemma~\ref{lem:reslemma} with $H=C_{d-1}$, every inner problem is solved to the accuracy \eqref{eq:inner}, and Lemma~\ref{lem:energy} gives the contraction.

\parhead{The number of calls.}
An explicit term $a$ is evaluated $k\le33n\le33W_a$ times. For an implicit term $p$ the weight $W_p'$ of the inner problem satisfies
\[
 nW_p'\le n\sqrt{1+\tfrac{2P}{B}}=\sqrt{n^2+\tfrac P{32}}\le\sqrt{\tfrac{33}{32}}\,W_p,
\]
because $n^2\le1+P$; the same holds for an implicit $q$. For the coupling, \eqref{eq:innerbounds} and $s't'=\gamma\le\frac cn$ give
\[
 n\,\BG'=n\bigl(s't'+t'\sqrt{X'}+s'\sqrt{Y'}\bigr)\le st+3t\sqrt{1+X}+\frac s8\sqrt{1+Y}\le5\,\BG(s,t),
\]
where we used $s,t\le st$ and $\sqrt{1+u}\le1+\sqrt u$. Thus $nW_a'\le5W_a$ for every oracle that is active in the inner problem. By Lemma~\ref{lem:reslemma} an inner solve costs at most $79C_{d-1}W_a'$ calls, and one more call at its output is needed for the update of the outer loop. Since $C_{d-1}W_a'\ge1$, the total is at most
\[
 \sum_{i=1}^k\bigl(79C_{d-1}W_a'+1\bigr)\le33n\cdot80\,C_{d-1}\cdot\frac{5W_a}{n}=C_dW_a .
\]
This completes the induction. \qed

\subsection{Proof of Theorem~\ref{thm:upper}}

By Section~\ref{app:norm} it suffices to treat the normalized problem with $P=\kf-1$, $Q=\kg-1$ and the constants \eqref{eq:XYc}. With the factors of Lemma~\ref{lem:stchoice}, Proposition~\ref{prop:weighted} halves the Euclidean distance to the saddle point with at most $C_4\sqrt{\kf}$, $C_4\sqrt{\kg}$ and $3C_4(1+\KG)$ calls of the three oracles. Returning to the original variables turns the Euclidean distance into the weighted distance \eqref{eq:accuracy} and does not change the number of calls. Starting each run from the output of the previous one, $\lceil\log_2\frac1\eps\rceil$ runs reduce the distance by the factor $\eps$. \qed

\section{Proofs of the deterministic lower bounds}\label{app:lower}

We work in normalized variables: both strong convexity parameters equal one, the method starts at the origin, and the accuracy is measured in the Euclidean norm. The substitution $F(z)\mapsto F(Sz)$ of Appendix~\ref{app:norm} transfers every instance to given $\mu_x,\mu_y$ without changing relative errors or numbers of calls. Throughout Appendices~\ref{app:lower} and~\ref{app:random} the hard instances are functions $F$ of the single-oracle class of Section~\ref{sec:single}; the reduction in the proof of Theorem~\ref{thm:single} turns them into instances for the coupling oracle. The letters introduced below ($\sigma,\Xi,\psi,\zeta,\omega,\varphi,U,V,\Lambda,\lambda_j,\dots$) are local to these two appendices.

\subsection{The hidden link: proof of Lemma~\ref{lem:hidden}}\label{app:hidden}

Write $s=a_0-u$ and $t=b_0-v$. Near the future saddle point both differences are small, whereas on the plane $u=v=0$ they coincide with the left coordinates. We split the product $st$ into two pieces, each supported where its first argument is large enough to be used as a denominator.

\parhead{Building blocks.}
Let $e(z)=\exp(-1/z)$ for $z>0$ and $e(z)=0$ otherwise, and let
\[
 \sigma(z)=\frac{e(z)}{e(z)+e(1-z)} .
\]
This infinitely differentiable step vanishes on $(-\infty,0]$, equals one on $[1,\infty)$ and satisfies $\sigma(z)+\sigma(1-z)=1$. Define
\[
 \Xi(s,t)=st\,\sigma\Bigl(\frac13\Bigl(\frac{5s^2}{s^2+t^2}-1\Bigr)\Bigr),\qquad \Xi(0,0)=0,\qquad
 \psi(z)=1-\sigma\Bigl(\frac{256z^2-1}{3}\Bigr).
\]
The function $\Xi$ vanishes for $\abs t\ge2\abs s$ and equals $st$ for $\abs s\ge2\abs t$. Exchanging $s$ and $t$ replaces the argument of $\sigma$ by one minus itself, hence
\begin{equation}\label{eq:Xisum}
 \Xi(s,t)+\Xi(t,s)=st .
\end{equation}
The function $\psi$ equals one for $\abs z\le\frac1{16}$ and vanishes for $\abs z\ge\frac18$. For $s\ne0$ put
\[
 K(s,t,u)=\bigl[\Xi(s,t)+2u\,\partial_1\Xi(s,t)\bigr]\,\psi\Bigl(\frac us\Bigr),\qquad
 K_*(s,t,u)=\sigma\bigl(\norm{(s,t,u)}-1\bigr)\,K(s,t,u),
\]
and $K=K_*=0$ for $s=0$. The term $2u\,\partial_1\Xi$ is chosen so that, at $u=0$ and for fixed $a_0$, the derivative of $K(a_0-u,t,u)$ with respect to $u$ equals $+\partial_1\Xi$ instead of $-\partial_1\Xi$.

The support of $K$ is contained in $\{\abs t\le2\abs s,\ \abs u\le\abs s/8\}$. Near a point with $s=0$ other than the origin either $\abs t>2\abs s$ or $\abs u>\abs s/8$, so $K$ vanishes there, and $K$ is infinitely differentiable away from the origin. On the intersection of the support with the unit sphere we have $1\le s^2(1+4+\frac1{64})$, that is $\abs s\ge8/\sqrt{321}$. Since $K$ is homogeneous of degree two, its Hessian is bounded away from the origin. The factor $\sigma(\norm\cdot-1)$ removes a neighbourhood of the origin, so $K_*$ is infinitely differentiable with bounded Hessian.

\parhead{The link.}
With the outer cutoff $\zeta=\sigma\bigl(\frac12(\norm{(a_0,b_0,u,v)}-2)\bigr)$ define
\begin{equation}\label{eq:Phidef}
 \Phi(a_0,b_0,u,v)=\zeta\,\bigl[a_0v-ub_0+K_*(s,t,u)-K_*(t,s,v)\bigr],\qquad s=a_0-u,\ t=b_0-v .
\end{equation}
The cutoff $\zeta$ vanishes in the ball of radius two and equals one outside the ball of radius four; on the compact region in between, the bracket and its first derivatives are bounded. Hence $\Phi$ is infinitely differentiable, vanishes near the origin and has bounded Hessian. The exchange $(a_0,u)\leftrightarrow(b_0,v)$ exchanges $s$ and $t$ and changes the sign of the bracket, which gives the antisymmetry.

\parhead{Property \eqref{eq:vis}.}
Near $(A_1,A_2,A_1,A_2)$ with $A_1,A_2\ge4$ we have $\zeta=1$, and $\abs u>\abs s/8$, $\abs v>\abs t/8$, so both corrections vanish and $\Phi=a_0v-ub_0$.

\parhead{Property \eqref{eq:invis}.}
Let $u=v=0$. If $\norm{(a_0,b_0)}\le2$, then $\zeta$ and its gradient vanish at this point. Otherwise $\norm{(s,t,u)}=\norm{(a_0,b_0)}>2$, so the inner cutoffs of both corrections equal one nearby, and $\partial_u\zeta=\partial_v\zeta=0$ because $\zeta$ is radial. It remains to differentiate the bracket in \eqref{eq:Phidef} with $K$ in place of $K_*$. At a point $(s,t,0)\ne0$ the partial derivatives of $K$ are $(\partial_1\Xi,\partial_2\Xi,2\partial_1\Xi)$ evaluated at $(s,t)$; for $s=0$ all three vanish by the support property. Since $\partial_us=-1$ and $\partial_vt=-1$, the derivatives of the bracket with respect to $u$ and $v$ are
\[
 -b_0+\partial_1\Xi(a_0,b_0)+\partial_2\Xi(b_0,a_0)\qquad\text{and}\qquad
 a_0-\partial_2\Xi(a_0,b_0)-\partial_1\Xi(b_0,a_0).
\]
Both vanish by differentiating \eqref{eq:Xisum}. The value of $\Phi$ on the plane $u=v=0$ need not vanish, but it depends on $a_0,b_0$ only. \qed

\subsection{The block function}

Let
\[
 L_\Phi=\max\Bigl\{1,\ \sup\norm{\grad^2K_*}_{\op},\ \sup\norm{\grad^2\Phi}_{\op}\Bigr\},\qquad \omega=100\,L_\Phi .
\]
Numerically, $L_\Phi$ is about $5\cdot10^3$ (Appendix~\ref{app:numcheck}). Fix $r\ge2$ and index the coordinates of $x\in\R^{r+1}$ by $0,\dots,r$. Put
\[
 w_0=w_r=1,\qquad w_i=\frac1{16\sqrt r}\ \ (0<i<r),\qquad
 (D_rx)_i=\sqrt r\,\Bigl(\frac{x_{i-1}}{w_{i-1}}-\frac{x_i}{w_i}\Bigr),\ \ 1\le i\le r .
\]
The small interior entries keep most of the squared norm of $w$ at its endpoints. We have $D_rw=0$, the telescoping sum and the Cauchy--Schwarz inequality give $\abs{x_0-x_r}\le\norm{D_rx}$, and $\norm{D_r}_{\op}\le32r$. For $x\in\R^{r+1}$ write
\[
 \delta=D_rx,\qquad \vartheta=\sqrt{1+x_0^2+\sq\delta},\qquad \gamma=\vartheta-x_0>0 .
\]
Let $\varphi:\R\to\R$ be the function with $\varphi(0)=\varphi'(0)=0$ and $\varphi''(t)=1-\sigma(\abs t-4)$, so that $0\le\varphi''\le1$, $\varphi''=1$ on $[-4,4]$ and $\abs{\varphi'}\le5$. Define
\begin{equation}\label{eq:Ublock}
 V(x)=\tfrac12\sq\delta+\tfrac12\gamma^2+x_0,\qquad U(x)=V(x)+\varphi(x_0)+\varphi(x_r),
\end{equation}
and let $G_{\mathrm{bl}}$ be given by \eqref{eq:Gbl}. Adding a large multiple of $\sq x-\sq y$ to $\Phi$ would also make it convex--concave, but it would change the slopes at the future saddle point. The penalty $U$ controls the endpoint differences everywhere and has bounded slopes along the ray $\R_+w$.

\begin{lemma}\label{lem:local}
The function $G_{\mathrm{bl}}$ is infinitely differentiable, convex in $x$ and concave in $y$, and satisfies $G_{\mathrm{bl}}(x,y)=-G_{\mathrm{bl}}(y,x)$. Its Hessian blocks obey
\[
 \norm{\grad^2_{xx}G_{\mathrm{bl}}}_{\op},\ \norm{\grad^2_{yy}G_{\mathrm{bl}}}_{\op}\le14352\,\omega r^2,\qquad \norm{\grad^2_{xy}G_{\mathrm{bl}}}_{\op}\le L_\Phi .
\]
Its gradient vanishes at the origin. If $x_k=y_k=0$ for all $k>i$, where $0\le i<r$, then the partial derivatives of $G_{\mathrm{bl}}$ with respect to $x_k$ and $y_k$ vanish for all $k>i+1$. For every $A\ge4$ the gradient $\grad U(Aw)$ is supported on the two endpoints and
\begin{equation}\label{eq:slopes}
 0\le\partial_0U(Aw)\le7,\qquad 0\le\partial_rU(Aw)\le5 .
\end{equation}
\end{lemma}

\begin{proof}
For a direction $\xi\in\R^{r+1}$ a prime denotes the derivative along $\xi$. As a function of $(x_0,\delta)$, $\gamma$ is convex, its gradient has norm at most two and its Hessian has norm at most $1/\vartheta$, and $\gamma\le2\vartheta$. Hence
\[
 \mathsf E:=V''(x)[\xi,\xi]=\sq{D_r\xi}+(\gamma')^2+\gamma\gamma''\ \ge\ \sq{D_r\xi}+(\gamma')^2,
\]
and in the variables $(x_0,\delta)$ the Hessians of the three terms of $\frac12\sq\delta+\frac12\gamma^2$ have norms at most $1$, $4$ and $2$. Composition with $x\mapsto(x_0,D_rx)$ multiplies by at most $1+1024r^2$, and the two terms with $\varphi$ add at most one:
\[
 \norm{\grad^2U}_{\op}\le7\,(1+1024r^2)+1\le7176\,r^2 .
\]

\emph{Convexity.} We claim that, with $\Phi$ evaluated at $(x_0,y_0,x_r,y_r)$,
\begin{equation}\label{eq:Phixx}
 \bigl\lvert\grad^2_{xx}\Phi[\xi,\xi]\bigr\rvert\le51\,L_\Phi\,U''(x)[\xi,\xi].
\end{equation}
If $\norm{(x_0,y_0,x_r,y_r)}\le4$, the terms with $\varphi$ contribute $\xi_0^2+\xi_r^2$ to $U''$, and \eqref{eq:Phixx} follows from the definition of $L_\Phi$. Outside this ball $\zeta=1$. The bilinear part of $\Phi$ has no curvature in $x$. The correction $K_*(t,s,v)$ depends on $x$ through $s=x_0-x_r$ only, so it contributes at most $L_\Phi(\xi_0-\xi_r)^2\le L_\Phi\sq{D_r\xi}\le L_\Phi\mathsf E$. The correction $K_*(s,t,u)$ depends on $x$ through $s$ and $u=x_r$ and vanishes identically where $\abs u>\abs s/8$, so we may assume $\abs{x_r}\le\abs{x_0-x_r}/8$. Then $\abs{x_0}\le\frac98\norm\delta$ and $1-x_0/\vartheta\ge1-9/\sqrt{145}>\frac14$. Since $\gamma'=(x_0/\vartheta-1)\xi_0+\ip{\delta}{D_r\xi}/\vartheta$,
\[
 \abs{\xi_0}\le4\bigl(\abs{\gamma'}+\norm{D_r\xi}\bigr)\le4\sqrt{2\mathsf E},\qquad
 \abs{\xi_r}\le\abs{\xi_0}+\abs{\xi_0-\xi_r}\le7\sqrt{\mathsf E},
\]
and this correction contributes at most $L_\Phi\bigl((\xi_0-\xi_r)^2+\xi_r^2\bigr)\le50L_\Phi\mathsf E$. This proves \eqref{eq:Phixx}. Since $\omega=100L_\Phi$, we get $0\preceq\grad^2_{xx}G_{\mathrm{bl}}\preceq2\omega\grad^2U(x)$, which gives convexity in $x$ and the bound $14352\,\omega r^2$. The identity $G_{\mathrm{bl}}(x,y)=-G_{\mathrm{bl}}(y,x)$ follows from the antisymmetry of $\Phi$ and gives the statements for $y$. The mixed block comes from $\Phi$ alone.

\emph{Gradients.} A direct computation gives
\begin{equation}\label{eq:gradV}
 \grad V(x)=\Bigl(1+\frac\gamma\vartheta\Bigr)D_r^\top D_rx+\Bigl[1+\gamma\Bigl(\frac{x_0}{\vartheta}-1\Bigr)\Bigr]e_0 .
\end{equation}
The matrix $D_r^\top D_r$ is tridiagonal, $\varphi'(0)=0$, and by \eqref{eq:invis} the derivatives of $\Phi$ with respect to the right pair vanish when $x_r=y_r=0$. Therefore an input supported on the positions $0,\dots,i$ with $i<r$ produces no gradient entry beyond position $i+1$. At the origin $\gamma=\vartheta=1$, so the bracket in \eqref{eq:gradV} vanishes, and $\Phi$ vanishes nearby; hence $\grad G_{\mathrm{bl}}(0)=0$. At $x=Aw$ we have $\delta=0$, and the bracket equals $1-(\vartheta-A)^2/\vartheta\in[0,1]$. Together with $4\le\varphi'(A)\le5$ for $A\ge4$ this gives \eqref{eq:slopes}.
\end{proof}

\subsection{The chain: proof of Proposition~\ref{prop:chain}}

Let $N\ge1$, $r\ge2$, $n\ge16$ and $1\le\theta\le n$, and put $m=Nr$, $\rho=\frac n{n+2}$ and $h_i=\rho^{i/2}$. The vector $\bar w\in\R^{m+1}$ is defined by
\begin{equation}\label{eq:profile}
 \bar w_{ir}=h_i\ \ (0\le i\le N),\qquad \bar w_{(j-1)r+k}=\frac{h_{j-1}}{16\sqrt r}\ \ (1\le j\le N,\ 0<k<r).
\end{equation}
For $1\le j\le N$ let $S_j:\R^{m+1}\to\R^{r+1}$ extract the coordinates $(j-1)r,\dots,jr$ and divide the last of them by $\rho^{1/2}$. Then $S_j\bar w=h_{j-1}w$, so after multiplication by a suitable scale every block of $\bar w$ is mapped to the same point of the ray $\R_+w$. We use the scales and link weights
\begin{equation}\label{eq:linkweights}
 \Lambda=10^5\,n\,\omega,\qquad \Lambda_j=\frac{\Lambda}{h_{j-1}},\qquad \lambda_j=n\bigl(1-\rho^{N-j+1}\bigr)\ \ (1\le j\le N),\qquad \lambda_0=\lambda_{N+1}=0 .
\end{equation}
The weights are chosen backwards from the last block so that
\begin{equation}\label{eq:linkrec}
 \frac{\lambda_i}{\rho}=2+\lambda_{i+1},\qquad 1\le i\le N .
\end{equation}
The slopes of the penalty at the endpoints are compensated by the numbers
\begin{equation}\label{eq:nodecost}
 \epsilon_i^x=\frac\omega\Lambda\Bigl[\lambda_{i+1}\partial_0U(\theta\Lambda w)+\frac{\lambda_i}{\rho}\partial_rU(\theta\Lambda w)\Bigr],\qquad
 \epsilon_i^y=\frac\omega{\theta\Lambda}\Bigl[\lambda_{i+1}\partial_0U(\Lambda w)+\frac{\lambda_i}{\rho}\partial_rU(\Lambda w)\Bigr]
\end{equation}
for $0\le i\le N$. Since $\rho\ge\frac89$ and $\lambda_i\le n$, \eqref{eq:slopes} bounds each bracket by $(7+\frac{45}8)n$, so $0\le\epsilon_i^x,\epsilon_i^y<\frac1{5000}$. The hard instance is
\begin{equation}\label{eq:chainF}
\begin{aligned}
 F(x,y)={}&-(2+\lambda_1)(x_0-y_0)+\frac12\sum_{i=0}^N\Bigl[(2-\epsilon_i^x)\,x_{ir}^2-(2-\epsilon_i^y)\,y_{ir}^2\Bigr]\\
 &+\frac12\sum_{j=1}^N\Bigl[\sq{D_rS_jx}-\sq{D_rS_jy}\Bigr]
 +\sum_{j=1}^N\frac{\lambda_j}{\theta\Lambda_j^2}\,G_{\mathrm{bl}}\bigl(\theta\Lambda_jS_jx,\ \Lambda_jS_jy\bigr).
\end{aligned}
\end{equation}
The sum of squared differences guarantees uniform curvature also in the last blocks, where $\lambda_j/\theta$ may be small; its gradient vanishes at $(\bar w,\bar w)$. We prove Proposition~\ref{prop:chain} with $c_1=40\,000\,\omega$ and $c_2=3L_\Phi$.

\parhead{Strong convexity and concavity.}
Let $\xi\in\R^{m+1}$ and $u=S_j\xi$. For $1\le k<r$, summing the definition of $D_r$ gives
\[
 u_k=\frac1{16\sqrt r}\Bigl(u_0-\frac1{\sqrt r}\sum_{l=1}^k(D_ru)_l\Bigr),\qquad\text{hence}\qquad
 \sum_{k=1}^{r-1}u_k^2\le\frac{u_0^2+\sq{D_ru}}{128}.
\]
Summing over the blocks we obtain
\[
 \sq\xi\le\frac{129}{128}\sum_{i=0}^N\xi_{ir}^2+\frac1{128}\sum_{j=1}^N\sq{D_rS_j\xi}.
\]
Since $2-\epsilon_i^x\ge\frac{129}{128}$ and $2-\epsilon_i^y\ge\frac{129}{128}$, the two quadratic sums in \eqref{eq:chainF} are $1$-strongly convex in $x$ and $1$-strongly concave in $y$, and by Lemma~\ref{lem:local} the remaining terms are convex--concave.

\parhead{Smoothness.}
In the Hessian of the last sum of \eqref{eq:chainF} the scales $\Lambda_j$ cancel: the blocks $xx$, $yy$ and $xy$ of the $j$-th term are the corresponding blocks of $G_{\mathrm{bl}}$, conjugated with $S_j$ and multiplied by $\lambda_j\theta$, $\lambda_j/\theta$ and $\lambda_j$. Every interior coordinate belongs to one block and every node to at most two, so $\sum_j\sq{S_j\xi}\le(1+\rho^{-1})\sq\xi\le\frac{17}8\sq\xi$. With Lemma~\ref{lem:local} and $\norm{D_r}_{\op}\le32r$,
\[
 \norm{\grad^2_{xx}F}_{\op}\le2+\frac{17}8\bigl(1024+14352\,\omega n\theta\bigr)r^2\le c_1n\theta r^2,
\]
and in the same way $\norm{\grad^2_{yy}F}_{\op}\le c_1nr^2/\theta$, where we use $n/\theta\ge1$. The Cauchy--Schwarz inequality for the sum of the mixed forms gives $\norm{\grad^2_{xy}F}_{\op}\le\frac{17}8L_\Phi n\le c_2n$. These bounds imply \eqref{eq:block}.

\parhead{The saddle point.}
At $(\bar w,\bar w)$ the arguments of $G_{\mathrm{bl}}$ are $(\theta\Lambda w,\Lambda w)$ in every block. The corresponding argument of $\Phi$ is $(\theta\Lambda,\Lambda,\theta\Lambda,\Lambda)$, so \eqref{eq:vis} applies, and near $(\bar w,\bar w)$ the contribution of $\Phi$ in block $j$ equals
\[
 \frac{\lambda_j}{\rho^{1/2}}\bigl(x_{(j-1)r}\,y_{jr}-x_{jr}\,y_{(j-1)r}\bigr).
\]
In each of the two components of the field $H=(\grad_xF,-\grad_yF)$ this term contributes $\lambda_jh_{j-1}$ at the left endpoint of the block and $-\lambda_jh_j/\rho$ at the right endpoint. By Lemma~\ref{lem:local} the gradients of the penalties are supported on the nodes, and by \eqref{eq:nodecost} they contribute $\epsilon_i^xh_i$ and $\epsilon_i^yh_i$ at node $i$. The squared differences have zero gradient because $D_rw=0$, and the node terms contribute $(2-\epsilon_i^x)h_i$ and $(2-\epsilon_i^y)h_i$. Thus all interior components of $H$ vanish, the component at node $0$ is $-(2+\lambda_1)+2+\lambda_1=0$, and at node $i\ge1$ it equals $h_i\bigl(2+\lambda_{i+1}-\lambda_i/\rho\bigr)=0$ by \eqref{eq:linkrec}. Hence $(\bar w,\bar w)$ is the saddle point, and it is unique by strong convexity--concavity.

\parhead{The zero-chain property.}
The maps $S_j$ preserve the pattern of zeros, and the squared differences have tridiagonal Hessians. Let $z\in Q_i$. A block all of whose positions are at most $i$ contributes only to the positions up to $i$. A block that contains the position $i$ but not all of its positions up to its right endpoint contributes at most up to position $i+1$ by Lemma~\ref{lem:local}; this includes the case where $i$ is its left endpoint. A block whose input vanishes contributes nothing, since $\grad G_{\mathrm{bl}}(0)=0$. The linear term is supported at position zero. This proves \eqref{eq:zerochain}. \qed

\begin{remark}
For $\lambda_1\ge n/2$ the three constants of Proposition~\ref{prop:chain} cannot be improved by more than absolute factors: in the direction of the first interior coordinate $\sq{D_re_1}=512r^2$, and the mixed second derivative with respect to $x_0$ and $y_r$ equals $\lambda_1\rho^{-1/2}$ at the saddle point and zero at the origin.
\end{remark}

\subsection{Proof of Lemma~\ref{lem:resist}}

Let $\cU=\diag(U_x,U_y)$ with orthogonal matrices $U_x,U_y$. The rotated function $z\mapsto F(\cU^\top z)$ has the field $\cU H(\cU^\top z)$ and the saddle point $\cU p$. We choose the columns of $U_x$ and $U_y$ one after another while the method runs.

Before the $t$-th call, $1\le t\le T$, the columns with indices $0,\dots,2t-3$ have been fixed for each player. The query point depends only on the previous answers, so it is known. For each player we take as column $2t-2$ the normalized component of the query that is orthogonal to the fixed columns, or an arbitrary unit vector orthogonal to them if this component is zero, and as column $2t-1$ any unit vector orthogonal to the columns fixed so far. Whatever the remaining columns are, the point $\cU^\top z$ for the query $z$ lies in $Q_{2t-2}$ and is determined by the fixed columns. By \eqref{eq:zerochain} the vector $H(\cU^\top z)$ lies in $Q_{2t-1}$, so the answer $\cU H(\cU^\top z)$ and the value $F(\cU^\top z)$ are determined as well. By induction, the whole transcript and the output $z_{\out}$ are the same for every completion of the two bases. If the method stops early, we fix the remaining columns up to index $2T-1$ arbitrarily.

Since $2T\le m$, at least one column of each player is still free. Consider two completions that differ by the sign of all columns with indices $2T,\dots,m$ of both players. Their saddle points differ by twice the vector formed by the coordinates of $p$ with indices at least $2T$, and $z_{\out}$ is the same. By the triangle inequality, for at least one of the two completions $\norm{z_{\out}-\cU p}\ge\norm{p_{\ge2T}}$. The same argument applies to every norm of the form $\norm\cdot_\mu$. \qed

\subsection{The tail of the nonlinear chain}\label{app:tail}

Let $0<\eps\le\frac12$ and $\ell=\log\frac1\eps$. For a saddle point $p$ of a zero-chain we look for a length $m$ and a budget $T$ with
\begin{equation}\label{eq:tailbound}
 2T\le m,\qquad \sq{p_{\ge2T}}>2\eps^2\sq p ;
\end{equation}
by Lemma~\ref{lem:resist}, $T$ calls then do not suffice for an $\eps$-accurate point. The factor two is not needed here and leaves room for the randomized argument of Appendix~\ref{app:random}.

For the chain of Proposition~\ref{prop:chain} put $\tau=-\log\rho^{1/2}=\frac12\log(1+\frac2n)\le\frac1n$ and
\[
 N=\Bigl\lceil\frac{4\ell}{\tau}\Bigr\rceil,\qquad T=\Bigl\lfloor\frac{r\ell}{8\tau}\Bigr\rfloor,\qquad k=\Bigl\lceil\frac{2T}r\Bigr\rceil .
\]
Then $2T\le\frac{Nr}{16}$, $\rho^N\le\eps^8$ and $\lambda_1\ge\frac n2$. By \eqref{eq:profile},
\[
 \sq{\bar w}=\sum_{i=0}^N\rho^i+\frac{r-1}{256\,r}\sum_{i=0}^{N-1}\rho^i\le\frac{257}{256\,(1-\rho)} .
\]
The coordinates with indices at least $2T$ contain the nodes $k,\dots,N$. Since $\rho\ge\frac89$ and $k\le1+\frac{\ell}{4\tau}$, we have $\rho^k\ge\frac89\sqrt\eps$ and therefore
\[
 \frac{\sq{p_{\ge2T}}}{\sq p}\ge\frac{256}{257}\bigl(\rho^k-\rho^{N+1}\bigr)\ge\frac{256}{257}\Bigl(\frac89\sqrt\eps-\eps^8\Bigr)>2\eps^2,
\]
where the last inequality holds because the ratio of the two sides decreases in $\eps$ and exceeds one at $\eps=\frac12$. Consequently every deterministic method needs at least
\begin{equation}\label{eq:nonlinearcount}
 T+1>\frac{r\ell}{8\tau}\ge\frac{nr}{8}\,\log\frac1\eps
\end{equation}
calls on some rotation of the instance \eqref{eq:chainF}.

\subsection{Quadratic chains}\label{app:quadchains}

Both quadratic instances have a saddle point of the form $p=(w,w)$ or $p=(w,0)$ with $w_i=q^i$, $0\le i\le m$, where $0<q<1$. With
\[
 m=\Bigl\lceil\frac{4\ell}{-\log q}\Bigr\rceil,\qquad T=\Bigl\lfloor\frac{\ell}{8\,(-\log q)}\Bigr\rfloor
\]
we have $2T\le\frac m{16}$ and
\[
 \frac{\sq{p_{\ge2T}}}{\sq p}=\frac{q^{4T}-q^{2(m+1)}}{1-q^{2(m+1)}}\ge\sqrt\eps-\eps^8>2\eps^2,
\]
so \eqref{eq:tailbound} holds. Both fields below are affine with a block tridiagonal linear part and a constant term supported at position zero, so \eqref{eq:zerochain} holds, and Lemma~\ref{lem:resist} gives the lower bound $T+1>\ell/(8(-\log q))$.

\parhead{Bilinear chain.}
Let $c>0$, $q=c/(1+\sqrt{1+c^2})$, and let $J$ be the skew-symmetric tridiagonal matrix with
\[
 J_{i,i+1}=\frac{q\,(1-q^{2(m-i)})}{1-q^2},\qquad 0\le i<m .
\]
The function
\[
 F(x,y)=\tfrac12\bigl(\sq x-\sq y\bigr)+x^\top Jy-(1+qJ_{0,1})(x_0-y_0)
\]
has the saddle point $(w,w)$: both components of its field at this point equal $w+Jw-(1+qJ_{0,1})e_0$, and this vector vanishes because $J_{i-1,i}=q+q^2J_{i,i+1}$ for $1\le i<m$ and $J_{m-1,m}=q$. The matrix $J$ is the difference of two weighted shifts of norm at most $q/(1-q^2)$, so $\norm J_{\op}\le2q/(1-q^2)=c$. Thus $F$ has the constants $L_x=L_y=1$ and $L_{xy}=c$, and since $-\log q=\arsinh\frac1c\le\frac1c$, every deterministic method needs more than $\frac c8\log\frac1\eps$ calls.

\parhead{Diagonal chain.}
Let $D>1$, $q=(\sqrt D-1)/(\sqrt D+1)$ and $u_i=q\,(1-q^{m-i})/(1-q)^2$. The function
\[
 F(x,y)=\tfrac12\bigl(\sq x-\sq y\bigr)+\frac12\sum_{i=0}^{m-1}u_i\,(x_i-x_{i+1})^2-\Bigl(\sum_{j=0}^mw_j\Bigr)x_0
\]
has the saddle point $(w,0)$ because $u_i(w_i-w_{i+1})=\sum_{j=i+1}^mw_j$. Its Hessian in $x$ is the identity plus a positive semidefinite form of norm at most $4q/(1-q)^2=D-1$, so $L_x=D$, $L_y=1$ and $L_{xy}=0$. For $D\ge4$ we have $-\log q\le\frac{2}{\sqrt D-1}\le\frac4{\sqrt D}$, and every deterministic method needs more than $\frac{\sqrt D}{32}\log\frac1\eps$ calls. Exchanging the players and the sign of $F$ gives the same bound in terms of $L_y$.

\subsection{Assembling the bounds}\label{app:assembly}

We prove the deterministic lower bounds of Theorems~\ref{thm:lower} and~\ref{thm:single}. Let $a=\kx$, $b=\ky$ and $c=\kxy$ be the normalized constants of the class $\cF$, and assume $a\ge b$; the other case is symmetric. Recall that $\KF\asymp\max\{\sqrt a,c,W\}$ with $W=\sqrt{c\sqrt{ab}}$.

\parhead{The mixed summand.}
Let $C_0=3c_1$ and $C_1=3c_2$ with the constants of Proposition~\ref{prop:chain}; the factors three are needed only in Appendix~\ref{app:random}. If $c<16C_1$, then $W\le4\sqrt{C_1a}$, so the mixed summand is at most of the order of the first one. Otherwise put
\[
 n=\Bigl\lfloor\frac c{C_1}\Bigr\rfloor\ge16,\qquad \theta=\sqrt{\frac ab},\qquad R_*=\frac{(ab)^{1/4}}{\sqrt{C_0n}},
\]
so that $C_1n\le c\le2C_1n$. If $\theta>n$, then $W^2=ca/\theta\le2C_1a$. If $R_*<2$, then $\sqrt{ab}<4C_0n\le4C_0c/C_1$ and $W\le2\sqrt{C_0/C_1}\,c$. In these cases $W$ is dominated by $\sqrt a$ or by $c$. In the remaining case let $r=\lfloor R_*\rfloor\ge2$. From $\frac12R_*\le r\le R_*$ we get
\begin{equation}\label{eq:tuning}
 C_0n\theta r^2\le a,\qquad \frac{C_0nr^2}{\theta}\le b,\qquad C_1n\le c,\qquad nr\ge\frac{W}{2\sqrt{2C_0C_1}} .
\end{equation}
By Proposition~\ref{prop:chain} the function \eqref{eq:chainF} with these parameters belongs to the class, and by \eqref{eq:nonlinearcount} it requires $\Omega\bigl(W\log\frac1\eps\bigr)$ calls.

\parhead{Conclusion.}
Let $\max\{a,c\}\ge4$. For $a\ge4$ the diagonal chain with $D=a$ gives $\Omega\bigl(\sqrt a\log\frac1\eps\bigr)$, for $c\ge4$ the bilinear chain gives $\Omega\bigl(c\log\frac1\eps\bigr)$, and the nonlinear chain gives $\Omega\bigl(W\log\frac1\eps\bigr)$ whenever $W$ is not dominated by the other two summands. If $a<4$ or $c<4$, then $W\le2\max\{\sqrt a,c\}$ and the smaller of $\sqrt a$ and $c$ is at most twice the larger, so in all cases the largest available bound is $\Omega\bigl(\KF\log\frac1\eps\bigr)$. If $\max\{a,c\}<4$, then $\KF\asymp1$, and one call is necessary even for $\eps=\frac12$: the functions $\frac12\sq{x\mp e}-\frac12\sq y$ with a unit vector $e$ have the saddle points $(\pm e,0)$, and no point is $\frac12$-accurate for both. This proves the lower bound of Theorem~\ref{thm:single} for deterministic methods.

For Theorem~\ref{thm:lower}(a) write each hard instance as $F=\frac12\sq x+G-\frac12\sq y$. Then $G$ satisfies Assumption~\ref{ass:main} with $\kxx=a-1$ and $\kyy=b-1$, the functions $f,g$ are known, and only calls of $\PhiG$ give information, so $N_G$ obeys the bound just proved, in which $\KF\asymp1+\KG$. For Theorem~\ref{thm:lower}(b) take $G=0$, $g=\frac12\sq\cdot$ and let $f$ be the function of $x$ in the diagonal chain with $D=\kf$ if $\kf\ge4$. For $\kf<4$ the two quadratics $f(x)=\frac12\sq{x\pm e}$ with a unit vector $e$ already require a query, as the two target balls are disjoint. Exchanging the players proves the claim for $g$. \qed

\section{Proofs of the randomized lower bounds}\label{app:random}

In Lemma~\ref{lem:resist} the hard instance is built while the method runs, so it could depend on the random seed of a randomized method. Here we draw the instance from a distribution that is fixed before the seed. We keep the normalization of Appendix~\ref{app:lower}: the method starts at the origin, $R_p=\norm p$ is the norm of the saddle point $p$, the target radius is $r_\eps=\eps R_p$, and $e_{\out}$ is the Euclidean distance of the output to the saddle point.

\subsection{Plan of the proof}

For each of the three chains and for the budget $T$ chosen in Appendix~\ref{app:lower} we construct a distribution over instances of the class such that every measurable deterministic method with at most $T$ calls satisfies
\begin{equation}\label{eq:targetprob}
 \Prob\bigl\{e_{\out}>\tfrac{11}{10}\,r_\eps\bigr\}\ge\tfrac{99}{100}.
\end{equation}
The distribution and the dimension depend on the class and on $\eps$, and they do not depend on the method. A method that stops earlier is padded with queries at the origin, which does not change its output.

Two different constructions are needed. An exact gradient can reveal a hidden direction even when the query has a tiny component along it. For the nonlinear chain we therefore modify the function so that near a point with a small tail the oracle does not depend on the hidden coordinates at all, as in the robust zero-chains of \citet{WS} and \citet{CDHS}; a cutoff at large radii takes care of unbounded queries. Related constructions for saddle-point problems use higher-order oracles \citep{LiJet} or an auxiliary transcript \citep[proof of Theorem~E.3]{Wu}; for cutoffs that are spread over a logarithmic scale see \citet[Lemma~2.8 and Corollary~2.9(i)]{BH}, and for localization outside a ball \citet[Appendix~G]{CB}. The modification costs a constant factor in the curvature bounds. The quadratic chains have no such slack: when the diagonal constants equal the strong convexity parameters, every perturbation of the diagonal blocks leaves the class. For them we use random rotations that are revealed adaptively, in the spirit of \citet{Lu}, \citet{DEM} and \citet[Lemma~C.1]{ZhangH}.

\subsection{A nonlinear chain that is locally independent of its tail}\label{app:robust}

Let $F$ be the function \eqref{eq:chainF}, $p=(\bar w,\bar w)$, and let $a_0'=c_1n\theta r^2$, $b_0'=c_1nr^2/\theta$, $c_0'=c_2n$ be its constants from Proposition~\ref{prop:chain}; all three are at least one. Let $\Pi_j$ be the orthogonal projection onto $Q_j$, with $\Pi_{-1}=0$, and let $\cB(z)=\sq x-\sq y$, also on larger spaces. The quadratic function $\cB$ will be kept on all coordinates, and only the remainder
\[
 \Upsilon_0=2\bigl(F-F(0)\bigr)-\cB
\]
is modified. The factor two leaves room for the second derivatives of the cutoffs: $\cB+\Upsilon_0$ is $2$-strongly convex in $x$ and $2$-strongly concave in $y$.

\begin{lemma}\label{lem:cut}
There are numbers $\eta>0$ and $R_{\out}<\infty$, an infinitely differentiable function $\Upsilon$ on $\R^{m+1}\times\R^{m+1}$ and an infinitely differentiable function $\chi_{\out}$ of the radius which vanishes for radii at least $R_{\out}$, with the following properties.
\begin{enumerate}[label=(\roman*),leftmargin=2em,itemsep=1pt,topsep=2pt]
\item For $0\le k<m$ and every $z$ with $\norm{(I-\Pi_{k-1})z}<\eta$ we have $\Upsilon=\Upsilon\circ\Pi_k$ in a neighbourhood of $z$.
\item Let $\cU$ be the direct sum of two linear isometric embeddings of $\R^{m+1}$ into $\R^d$, one for each player. The function
\begin{equation}\label{eq:embedded}
 \widehat F(Z)=\cB(Z)+\chi_{\out}(\norm Z)\,\Upsilon(\cU^\top Z)
\end{equation}
is $1$-strongly convex--strongly concave, satisfies \eqref{eq:block} with the constants $3a_0'$, $3b_0'$, $3c_0'$, and has the saddle point $\cU p$.
\end{enumerate}
The objects $\eta$, $R_{\out}$, $\Upsilon$ and $\chi_{\out}$ do not depend on $d$ or on $\cU$.
\end{lemma}

\begin{proof}
\emph{A cutoff with small derivatives.} Let $\sigma$ be the step function of Appendix~\ref{app:hidden}, $s_1=\sup\abs{\sigma'}$ and $s_2=\sup\abs{\sigma''}$. For $u>0$ and $\Theta\ge1$ put
\[
 \chi_u(\varrho)=1-\sigma\Bigl(\frac{\log(\varrho/u)}{\Theta}\Bigr)\ \ (\varrho>0),\qquad \chi_u(0)=1 .
\]
This function equals one for $\varrho\le u$ and vanishes for $\varrho\ge ue^\Theta$. A transition that is long on the logarithmic scale has small derivatives: if $\varrho$ is the norm of an orthogonal projection of the variable, then where $\chi_u$ is not locally constant
\begin{equation}\label{eq:derchi}
 \norm{\grad\chi_u}\le\frac{s_1}{\Theta\varrho},\qquad \norm{\grad^2\chi_u}_{\op}\le\frac{s_1+s_2}{\Theta\varrho^2},
\end{equation}
since the eigenvalues of the Hessian on the range of the projection are the second radial derivative and the first radial derivative divided by $\varrho$.

\emph{Removing the dependence on the tails.} Let $L_0\ge1$ bound the Hessian of $\Upsilon_0$, and choose
\[
 \Theta\ge\max\bigl\{1,\ 4(m+1)(5s_1+s_2)L_0\bigr\},\qquad \eta=\tfrac12h_Ne^{-\Theta}.
\]
For $j=0,\dots,m-1$ put $\varrho_j(z)=\norm{(I-\Pi_{j-1})z}$ and
\begin{equation}\label{eq:truncate}
 \Upsilon_{j+1}=\Upsilon_j+\chi_\eta(\varrho_j)\,\Delta_j,\qquad \Delta_j=\Upsilon_j\circ\Pi_j-\Upsilon_j .
\end{equation}
Thus $\Upsilon_{j+1}$ interpolates between $\Upsilon_j$ and $\Upsilon_j\circ\Pi_j$, and it equals the latter where the coordinates beyond $j-1$ are small.

We first note that for every $j$ and every $i\ge-1$ the gradient of $\Upsilon_j$ at a point of $Q_i$ lies in $Q_{i+1}$. For $j=0$ this is \eqref{eq:zerochain}. The property is inherited by $\Upsilon_j\circ\Pi_j$, and the gradient of the multiplier at a point of $Q_i$ lies in $Q_i$. In particular $\Delta_j$ and $\grad\Delta_j$ vanish on $Q_{j-1}$; this is why the radius $\varrho_j$ refers to $\Pi_{j-1}$ and not to $\Pi_j$.

Suppose that $\norm{\grad^2\Upsilon_j}_{\op}\le2L_0$. Taylor's formula at the point $\Pi_{j-1}z$ gives $\abs{\Delta_j}\le2L_0\varrho_j^2$ and $\norm{\grad\Delta_j}\le4L_0\varrho_j$. The Hessian of $\Upsilon_{j+1}$ is a convex combination of the Hessians of $\Upsilon_j$ and $\Upsilon_j\circ\Pi_j$ plus the terms
\[
 \Delta_j\grad^2\chi_\eta+\grad\chi_\eta\grad\Delta_j^\top+\grad\Delta_j\grad\chi_\eta^\top,
\]
whose norm is at most $(10s_1+2s_2)L_0/\Theta\le\frac1{2(m+1)}$ by \eqref{eq:derchi}. Hence $\norm{\grad^2\Upsilon_j}_{\op}\le L_0+\frac{j}{2(m+1)}\le2L_0$ for all $j$ by induction. For the full function we use
\[
 \cB+\Upsilon_j\circ\Pi_j=(\cB+\Upsilon_j)\circ\Pi_j+\cB\circ(I-\Pi_j),
\]
where the two summands depend on complementary sets of coordinates of each player. Lower and upper bounds on the diagonal blocks of the Hessian and a bound on the norm of the mixed block are therefore preserved under this operation, and also under convex combinations; each step changes every block by at most $\frac1{2(m+1)}$.

Put $\Upsilon=\Upsilon_m$. On the open set $\{\varrho_k<\eta\}$ step $k$ gives $\Upsilon_{k+1}=\Upsilon_k\circ\Pi_k$, so $\Upsilon_{k+1}=\Upsilon_{k+1}\circ\Pi_k$ there. The later steps preserve this identity on the whole set because $\varrho_k(\Pi_jz)\le\varrho_k(z)$ and $\Pi_k\Pi_j=\Pi_k$ for $j>k$. This proves~(i). Moreover, every tail of $p$ contains the last node, whose height is $h_N>\eta e^\Theta$, so all multipliers vanish near $p$ and $\Upsilon=\Upsilon_0$ there.

\emph{Large queries.} Let $\chi_{\out}=\chi_{R_c}$ with $R_c>1+\norm p+\norm{\grad\Upsilon(0)}/L_0$, and $R_{\out}=R_ce^\Theta$. The function $\Upsilon_e=\Upsilon\circ\cU^\top$ vanishes at the origin and its Hessian is bounded by $2L_0$, so for $\varrho=\norm Z\ge R_c$ we have $\abs{\Upsilon_e}\le2L_0\varrho^2$ and $\norm{\grad\Upsilon_e}\le3L_0\varrho$. As before, the product rule changes every block of the Hessian by at most $\frac1{2(m+1)}$, and passing from $\R^{m+1}$ to $\R^d$ only adds $\cB$ on the orthogonal complement. Altogether the curvature bounds of $\cB+\Upsilon_0$ have changed by at most $\frac12$: the function $\widehat F$ has moduli at least $\frac32$ and constants at most $2a_0'+\frac12$, $2b_0'+\frac12$ and $2c_0'+\frac12$. Finally $\chi_{\out}=1$ near $\cU p$, where $\widehat F$ coincides with $2(F-F(0))$ on the embedded space plus $\cB$ on its complement, so $\cU p$ is the saddle point.
\end{proof}

\subsection{A random embedding of the nonlinear chain}\label{app:embedding}

For each player independently we choose the $m+1$ columns of its embedding as distinct coordinate vectors of $\R^d$, drawn uniformly without replacement, in order. This defines one random function \eqref{eq:embedded} before the first call. Let $T$ be the budget of Appendix~\ref{app:tail}.

\parhead{A virtual run.}
Fix a deterministic method with at most $T$ calls. Its true run may depend on the whole embedding. We compare it with a virtual run of the same method in which the $t$-th query $Z_t$ is answered with the value and the gradient at $Z_t$ of
\[
 Z\mapsto\cB(Z)+\chi_{\out}(\norm Z)\,\Upsilon\bigl(\Pi_k\cU^\top Z\bigr),\qquad k=t-1 .
\]
This answer uses only the columns $0,\dots,k$ of each embedding. By induction, $Z_t$ depends only on the columns with indices below $k$, and the virtual output depends only on the columns with indices below $T$. The virtual answer is the true one if $\norm{Z_t}\ge R_{\out}$, and by Lemma~\ref{lem:cut}(i) also if
\begin{equation}\label{eq:goodquery}
 \norm{(I-\Pi_{k-1})\cU^\top Z_t}<\eta .
\end{equation}

\parhead{Hidden columns are hard to hit.}
Let $V$ be a vector that is determined by the columns with indices below $k$. Conditionally on these columns, the remaining columns of each player form a uniformly distributed ordered subset of the unused coordinate vectors, and each unused coordinate vector is selected with probability $\frac{m+1-k}{d-k}$. Hence
\begin{equation}\label{eq:samplebound}
 \E\Bigl[\sq{(I-\Pi_{k-1})\cU^\top V}\ \Big|\ \text{columns below }k\Bigr]\le\frac{m+1-k}{d-k}\,\sq V .
\end{equation}
We condition on the columns used by the virtual run only; conditioning on the event that the true and the virtual run agree could bias the remaining columns.

\parhead{Conclusion.}
Let $V$ be the virtual output, replaced by the origin if its norm exceeds $2R_p$; the replacement does not increase the distance to $\cU p$. By \eqref{eq:samplebound}, Markov's inequality and the union bound, the probability that \eqref{eq:goodquery} fails for some query with $\norm{Z_t}<R_{\out}$, or that $\norm{(I-\Pi_{T-1})\cU^\top V}>\frac14\eps R_p$, is at most
\[
 \frac{m+1}{d-T}\Bigl(\frac{T\,R_{\out}^2}{\eta^2}+\frac{64}{\eps^2}\Bigr).
\]
We choose $d$ so large that this is at most $\frac1{100}$; recall that $R_{\out}$ and $\eta$ do not depend on $d$. On the complementary event the true run coincides with the virtual one. By \eqref{eq:tailbound}, the coordinates of $p$ with indices at least $T$ have norm greater than $\sqrt2\,\eps R_p$, while the output has norm at most $\frac14\eps R_p$ in the corresponding directions. Hence $e_{\out}\ge(\sqrt2-\frac14)\eps R_p>\frac{11}{10}r_\eps$, which is \eqref{eq:targetprob}.

By \eqref{eq:tuning} the parameters of the chain can be chosen so that $3a_0'\le a$, $3b_0'\le b$ and $3c_0'\le c$, so the functions \eqref{eq:embedded} belong to the class.

\subsection{Quadratic chains: random rotations}\label{app:quadrandom}

\begin{lemma}\label{lem:rotations}
Consider a strongly convex--strongly concave quadratic function with layers $0,\dots,m$, each of which consists of one coordinate of $x$ and one coordinate of $y$. Suppose that its Hessian is block tridiagonal with respect to the layers and that its linear term is supported in layer zero. Let $p$ be its saddle point and $0\le T\le m$. There is a distribution over quadratic functions with the same strong convexity parameters, the same constants in \eqref{eq:block} and saddle points of norm $\norm p$ such that every measurable deterministic method with at most $T$ calls, started at the origin, satisfies
\begin{equation}\label{eq:quaderr}
 e_{\out}^2\ \ge\ \frac{99}{100}\sum_{i=T}^m\sq{p_i}\qquad\text{with probability at least }\frac{99}{100},
\end{equation}
where $p_i\in\R^2$ consists of the two coordinates of $p$ in layer $i$.
\end{lemma}

\begin{proof}
Let $s=2(m+1)(T+1)$, $k=10^4s+1$ and $d=s+k$. Replace every scalar coordinate by a vector in $\R^d$: the new function is the sum of $d$ copies of the quadratic part, one for each coordinate of $\R^d$, and the linear term acts on the first copy, that is, along the first unit vector $e$. Draw $U=(U_0,\dots,U_m)$ from the Haar measure on $\cG=O(d)^{m+1}$ and substitute $(U_i^\top x_i,U_i^\top y_i)$ for the variables of layer $i$. Direct sums and orthogonal changes of variables inside the layers preserve the moduli and the constants. The saddle point of the new function in layer $i$ is $(p_i^xU_ie,\ p_i^yU_ie)$.

We shall construct a subspace $W\subset\R^d$, depending on $U$, such that the two output vectors of every layer $i\ge T$ lie in $U_iW$, and show that the projection $P_We$ of $e$ onto $W$ is small.

\emph{Averaging over what has not been revealed.} During the analysis we keep a record of vectors, each attached to a layer. Let $S(U)\subseteq\cG$ be the group of all $g=(g_0,\dots,g_m)$ such that $g_i$ fixes every recorded vector of layer $i$. A measurable function $b$ of $U$ is called \emph{known} if $b(gU)=b(U)$ for all $g\in S(U)$. We maintain two properties: the recorded vectors are known, and
\begin{equation}\label{eq:haarinv}
 \text{the map } U\mapsto\gamma(U)\,U \text{ preserves the Haar measure for every known } \gamma \text{ with } \gamma(U)\in S(U).
\end{equation}
Both hold for the empty record. A measurable vector $a=a(U)$ may be added to the record of layer $i$ if it is known, or if $a(gU)=g_ia(U)$ for all $g\in S(U)$. In both cases $a$ is known with respect to the smaller group $S'(U)\subseteq S(U)$ of the extended record.

We verify that \eqref{eq:haarinv} survives such an extension. First, \eqref{eq:haarinv} implies
\begin{equation}\label{eq:averaging}
 \E\,\phi(U)=\E\int_{S(U)}\phi(gU)\,dg
\end{equation}
for bounded measurable $\phi$, where $dg$ is the normalized Haar measure of $S(U)$. Indeed, a Haar-distributed element of $S(U)$ can be produced from an independent Haar-distributed $B\in\cG$ as follows: in each layer run through the recorded vectors $v$ and replace the current matrix $B_i$ by $\mathrm R_{B_iv-v}B_i$, where $\mathrm R_z$ denotes the reflection in the hyperplane orthogonal to $z$ and $\mathrm R_0=I$. The new matrix fixes $v$, and it still fixes the vectors treated before, because they are orthogonal to $B_iv-v$. Since $\mathrm R_{hz}=h\mathrm R_zh^{-1}$ for orthogonal $h$, the result $g(B)$ satisfies $g(hB)=h\,g(B)$ for $h\in S(U)$, so its distribution is the Haar measure of $S(U)$. For fixed $B$ the element $g(B)$ is known, and \eqref{eq:averaging} follows from \eqref{eq:haarinv} by integration over $B$.

Now let $\gamma$ be known with respect to $S'$ and $\gamma(U)\in S'(U)$. Apply \eqref{eq:averaging} to $\phi(\gamma(U)U)$, fix $U$, and average in addition over $h\in S'(U)$. If $a$ was known, then $S'(gU)=S'(U)$ for $g\in S(U)$; replacing $g$ by $hg$ and using $\gamma(hgU)=\gamma(gU)$, the element $\gamma(gU)$ is absorbed into $h$ by the invariance of the Haar measure of $S'(U)$. If $a(gU)=g_ia(U)$, then $S'(gU)=gS'(U)g^{-1}$; replacing $g$ by $gh$ and using $\gamma(ghU)=\gamma(gU)$, the element $g^{-1}\gamma(gU)g\in S'(U)$ is absorbed into $h$. In both cases the result is $\E\int_{S(U)}\phi(gU)\,dg=\E\,\phi(U)$.

\emph{Processing a query.} Before call $t+1$, $0\le t<T$, the record contains the images $U_ir$ of the vectors $r$ of an orthonormal basis of $W$ in all layers $i$ (initially $W=\{0\}$) and the vectors $U_ie$ for $i<t$; the transcript and the next query are known. We process the $2(m+1)$ vectors of the query in a fixed order. For a vector of layer $i$ we take its component orthogonal to the span of the record of layer $i$, or, if this component is zero, the corresponding component of the first coordinate vector for which it is not zero, and normalize it. The resulting vector $a$ is known, and we add it to the record of layer $i$. Then $r=U_i^\top a$ is known, has unit length and is orthogonal to $W$. We add $r$ to the basis of $W$ and add $U_jr$ to the record of every layer $j$; these vectors satisfy the second condition for recording. After the whole query has been processed we record $U_te$, again by the second condition, and do not enlarge $W$.

Every vector of the query now lies in the span of the record of its layer, so its preimage under $U_i$ is known; the preimages lie in $W$ for the layers $i\ge t$ and in $W+\spanop\{e\}$ for $i<t$. The value of the function depends on the preimages only. Since the Hessian is block tridiagonal, the gradient in a layer $i>t$ is $U_i$ applied to a known vector of $W$, and the gradient in a layer $i\le t$ is $U_i$ applied to a known vector of $W+\spanop\{e\}$, where $U_ie$ has been recorded. Hence the whole answer is known, and so is the next query.

\emph{The projection of $e$.} We pad the run to $T$ calls and finally process the $2(m+1)$ vectors of the output in the same way, without recording a further vector $U_ie$. Then $W$ has an orthonormal basis of exactly $s$ vectors, and the output vectors of the layers $i\ge T$ lie in $U_iW$. Consider one of the basis vectors $r=U_i^\top a$ at the moment before $a$ was recorded. The record of layer $i$ then spanned at most $s$ dimensions, so there are $k$ known orthonormal vectors $b_1,\dots,b_k$ orthogonal to it. For each $j$ the element of $\cG$ that acts as $\mathrm R_{a-b_j}$ in layer $i$ and trivially elsewhere belongs to $S(U)$ and is known. By \eqref{eq:haarinv} it preserves the distribution of $U$. It leaves $a$ unchanged, because $a$ is known, and it replaces $r$ by $U_i^\top b_j$. Therefore, by Bessel's inequality,
\[
 k\,\E\ip re^2=\E\sum_{j=1}^k\ip{U_i^\top b_j}{e}^2\le1,\qquad\text{and so}\qquad \E\sq{P_We}\le\frac sk<10^{-4} .
\]
By Markov's inequality $\sq{P_We}\le\frac1{100}$ with probability at least $\frac{99}{100}$. On this event the squared distance between the output and the saddle point is at least $(1-\sq{P_We})\sum_{i\ge T}\sq{p_i}$, which proves \eqref{eq:quaderr}.
\end{proof}

\subsection{Proof of Theorem~\ref{thm:random}}

For the nonlinear chain, \eqref{eq:targetprob} was shown in Appendix~\ref{app:embedding}. For the two quadratic chains of Appendix~\ref{app:quadchains} we apply Lemma~\ref{lem:rotations}: by \eqref{eq:tailbound} the coordinates of $p$ with indices at least $T$ carry more than $2\eps^2\sq p$ of the squared norm, so \eqref{eq:quaderr} implies \eqref{eq:targetprob}. For the bounds that do not contain $\log\frac1\eps$ we use the lemma with $m=T=0$ and the function $\frac12\sq{x-e}-\frac12\sq y$.

In the separated model fix the oracle being counted. On the corresponding hard family the other two components are known. Between paid calls simulate their answers until the next paid query or termination. Each finite waiting time is specified by measurable conditions on the seed and history. On histories with infinite waiting, a measurable event, return zero. Almost sure termination ensures that this modification preserves the output and paid count almost surely on every instance. For part~(b) use the diagonal chain in the paid variable or, below the threshold, the translated quadratic in that variable. Thus the following truncation counts only paid calls.

Consider a randomized method in the model of Theorem~\ref{thm:random}. If its number of calls is bounded by $T$ on every instance and for every seed, then for each fixed seed it is a deterministic method with at most $T$ calls. Since the decision rules are jointly measurable, \eqref{eq:targetprob} can be integrated over the seed, which is independent of the instance, and there is a fixed instance on which the probability over the seed is at least $\frac{99}{100}$.

Now let $\nu$ be the random number of calls and suppose that $\E\,\nu\le\frac{T+1}{32}$ on every instance. Stop the method before call $T+1$ on every history and let it return the origin in this case. By the previous paragraph the capped method satisfies \eqref{eq:targetprob} for the joint distribution of instance and seed. On every instance $\Prob\{\nu>T\}\le\frac1{32}$ by Markov's inequality, so the original method satisfies
\[
 \Prob\bigl\{e_{\out}>\tfrac{11}{10}r_\eps\bigr\}\ge\frac{99}{100}-\frac1{32}>\frac{19}{20}
\]
for the joint distribution, and hence on some fixed instance for the distribution of the seed alone. On this instance all three requirements \eqref{eq:criteria} fail, because $\frac{19}{20}\cdot\bigl(\frac{11}{10}\bigr)^j>1$ for $j=1,2$. Thus the expected number of calls exceeds $\frac{T+1}{32}$ on some instance, and with the budgets $T$ of Appendix~\ref{app:lower} this gives the lower bounds of Theorems~\ref{thm:lower} and~\ref{thm:single} for randomized methods. The upper bounds are attained by the deterministic method of Section~\ref{sec:alg}. \qed

\subsection{Proof of Corollary~\ref{cor:euclid}}

Let $\eps=\delta/R$. A vector $h$ of the normalized variables has the Euclidean length $\norm{\Sigma h}$ in the original variables, where $\Sigma=\diag(\mu_x^{-1/2}I,\mu_y^{-1/2}I)$. Each of our hard saddle points has the form $(w,w)$, $(w,0)$ or $(0,w)$, so $\Sigma p$ has the same fraction of its squared norm in every tail as $p$. The embeddings and rotations used above act inside the space of each player and commute with $\Sigma$.

In Appendix~\ref{app:embedding} we leave the queries as they are, apply \eqref{eq:samplebound} to the transformed virtual output and replace it by the origin if its norm exceeds $2\norm{\Sigma p}$. The same computation gives \eqref{eq:targetprob} for the Euclidean error in the original variables with $R_p$ replaced by $\norm{\Sigma p}$. In Lemma~\ref{lem:rotations} the transformed output vectors of the layers $i\ge T$ still lie in $U_iW$, so the estimate of the projection applies to $\Sigma p$ on the same event. The stopping argument is unchanged.

Within each of the three families $\norm{\Sigma p}$ is a fixed number. Replacing $F(z)$ by $\tau^2F(z/\tau)$ with $\tau=R/\norm{\Sigma p}$ preserves the constants of the class and makes the norm of the saddle point equal to $R$; a call for the new function is one call for the old one at the point $z/\tau$. \qed

\section{Proofs for Section~\ref{sec:ext}}\label{app:ext}

\subsection{The inexact quadratic model}

For completeness we recall why \eqref{eq:model} holds \citep{DevolderGlineurNesterov2014,Nesterov2015}. The left inequality is convexity. For the right one, integrating the H\"older condition along the segment from $x$ to $x'$ gives
\[
 p(x')-p(x)-\ip{\grad p(x)}{x'-x}\le\frac{H_p}{1+\nu_p}\,\rho^{1+\nu_p},\qquad \rho=\norm{x'-x};
\]
for $\nu_p=0$ the same bound follows from the subgradient inequality at $x'$. For $\nu_p<1$ and $L>0$ the function $\rho\mapsto\frac{H_p}{1+\nu_p}\rho^{1+\nu_p}-\frac L2\rho^2$ attains its maximum at $\rho=(H_p/L)^{1/(1-\nu_p)}$, where it equals
\[
 \frac{1-\nu_p}{2(1+\nu_p)}\,H_p^{\frac{2}{1-\nu_p}}L^{-\frac{1+\nu_p}{1-\nu_p}} .
\]
This number is at most $\delta$ exactly when $L\ge L_p(\delta)$. If $H_p=0$, the function is affine and the model is exact with $L=0$.

\subsection{Proof of Lemma~\ref{lem:inexact}}

We follow the proof of Lemma~\ref{lem:energy} in Appendix~\ref{app:energy} and keep its notation; in particular $\xi$ is the point at which the oracle of $p$ is called in the current step, and $\eta=h$. Let
\[
 \zeta=a-\grad p(\xi),\qquad \zeta'=b-\grad q(h)
\]
be the errors of the two stochastic gradients of the step. By assumption they have zero mean and second moments at most $\hat\sigma_p^2$ and $\hat\sigma_q^2$ conditionally on the past, and the points $\xi$, $h$, $u_-$, $v_-$ are determined by the past. If $\nu_p=0$, choose $a_*=-x^*-\grad_xG(z^*)\in\partial p(x^*)$ in the potential. This subgradient exists by optimality and may differ from the oracle selection. The lower bound on the potential uses only the minimality of $y^*$ for $g-R(x^*,\cdot)$ and thus also holds for nonsmooth $q$.

\parhead{The inequality in $y$.}
By \eqref{eq:model} for $q$ at the point $h$, for every $\tilde y$
\[
 q(y)-q(\tilde y)\le\ip{\grad q(h)}{y-\tilde y}+\frac{L_q}2\sq{y-h}+\delta_q
 =\ip{b}{y-\tilde y}-\ip{\zeta'}{y-\tilde y}+\frac{L_q}2\sq{y-h}+\delta_q .
\]
Hence \eqref{eq:yineq} holds with $Q_e$ replaced by $L_q$ and with the additional terms $-\ip{\zeta'}{y-\tilde y}+\delta_q$ on the right-hand side. Using it with $\tilde y=y_-$ and $\tilde y=y^*$ as before, and the identity $Ay-A_-y_--iy^*=A(y-h)+i(v_--y^*)$, we obtain \eqref{eq:Jdiff} with the additional terms
\[
 -A\ip{\zeta'}{y-h}-i\ip{\zeta'}{v_--y^*}+A\delta_q .
\]

\parhead{The inequality in $x$.}
In the same way, \eqref{eq:model} for $p$ at the point $\xi$ and the two supporting hyperplanes at $\xi$ give \eqref{eq:Dpdiff} with $P_e$ replaced by $L_p$ and with the additional terms
\[
 -i\ip{\zeta}{x-x^*}+A\delta_p=-i\ip{\zeta}{x-u_-}-i\ip{\zeta}{u_--x^*}+A\delta_p .
\]
Inequality \eqref{eq:Rstar} is unchanged.

\parhead{The potential.}
The algebra that leads from these three inequalities to the estimate before \eqref{eq:energydrop} does not use any property of $a$ and $b$. Therefore
\begin{align*}
 \cE_i-\cE_{i-1}+\frac i2\sq{x-x^*}\le{}&\frac A2\Bigl(\norm{D_i(z)}_{M^{-1}}^2-\norm{z-z_c}_M^2\Bigr)+\mathcal L_i+A(\delta_p+\delta_q)\\
 &-i\ip{\zeta}{x-u_-}-A\ip{\zeta'}{y-h}-i\ip{\zeta}{u_--x^*}-i\ip{\zeta'}{v_--y^*},
\end{align*}
where now $\mathcal L_i=\frac12\bigl(A\alpha^2L_p\sq{x-u_-}+AL_q\sq{y-h}\bigr)\le\frac A2\cdot\frac1{32}\norm{z-z_c}_M^2$ because $L_p,L_q\le n^2$. The points $x$ and $y$ depend on the errors of the current step, so the first two noise terms are estimated pathwise. Since $i^2\le2A$,
\[
 -i\ip{\zeta}{x-u_-}\le\frac{4A}B\sq\zeta+\frac B8\sq{x-u_-},\qquad
 -A\ip{\zeta'}{y-h}\le\frac{2A}B\sq{\zeta'}+\frac{AB}8\sq{y-h},
\]
and the sum of the two quadratic terms in $x-u_-$ and $y-h$ equals $\frac A2\cdot\frac14\norm{z-z_c}_M^2$. Together with \eqref{eq:inner},
\begin{align*}
 \cE_i-\cE_{i-1}+\frac i2\sq{x-x^*}\le{}&\frac A2\Bigl(\frac1{256}+\frac1{32}+\frac14-1\Bigr)\norm{z-z_c}_M^2
 +\frac AB\bigl(4\sq\zeta+2\sq{\zeta'}\bigr)+A(\delta_p+\delta_q)\\
 &-i\ip{\zeta}{u_--x^*}-i\ip{\zeta'}{v_--y^*} .
\end{align*}
Discard the nonpositive first term. We prove integrability by induction, starting from $\E\cE_0<\infty$. Since $\cE_{i-1}\ge\frac B2\sq{u_--x^*}+B\sq{v_--y^*}$, both $u_-$ and $v_-$ are square integrable. The last two inner products are integrable by Cauchy--Schwarz and have zero conditional mean. Moving $\cE_{i-1}$ to the right gives an integrable upper bound for the nonnegative random variable $\cE_i+\frac i2\sq{x-x^*}$. Taking expectations yields
\[
 \E\,\cE_i-\E\,\cE_{i-1}+\frac i2\,\E\sq{x_i-x^*}\le A_i\Bigl(\frac{4\hat\sigma_p^2+2\hat\sigma_q^2}{B}+\delta_p+\delta_q\Bigr).
\]
We sum over $i=1,\dots,k$, use $\sum_{i\le k}A_i=\frac{k+2}3A_k$, and conclude as in the proof of Lemma~\ref{lem:energy}:
\[
 \frac{A_k}2\,\E\sq{(\bar x_k,y_k)-z^*}\le B\,\E\sq{z^0-z^*}+\frac{k+2}3A_k\Bigl(\frac{4\hat\sigma_p^2+2\hat\sigma_q^2}{B}+\delta_p+\delta_q\Bigr).
\]
Since $A_k\ge8B$, this proves the lemma, with $2\hat\sigma_q^2$ in place of $4\hat\sigma_q^2$. The weaker symmetric form is used because the players may be exchanged in Algorithm~\ref{alg:twolevel}. \qed

\subsection{Proof of Theorem~\ref{thm:twolevel}}

We work in normalized variables, in which the H\"older constants are $\tilde H_p,\tilde H_q$, the variances of single stochastic gradients are $\tilde\sigma_p^2,\tilde\sigma_q^2$, the constants of $G$ are $X=\kxx\le Y=\kyy$ and $c=\kxy$, and \eqref{eq:extaccuracy} reads $\E\sq{z-z^*}\le\eps$.

\parhead{One stage.}
Suppose $\E\sq{z^s-z^*}\le\Gamma_s$ and write $n=n_s$, $\Gamma=\Gamma_s$, $\delta=\delta_s$. For $\nu_p<1$ we use \eqref{eq:model} with $\delta_p=\delta$; then
\[
 L_p(\delta)=\Bigl[\frac{200\,(1-\nu_p)\,n}{(1+\nu_p)\,\Gamma}\Bigr]^{\frac{1-\nu_p}{1+\nu_p}}\tilde H_p^{\frac2{1+\nu_p}}\le n^2
 \quad\Longleftrightarrow\quad n\ge n_p(\Gamma),
\]
which holds by \eqref{eq:stagepar}. For $\nu_p=1$ we use $\delta_p=0$ and $L_p=\tilde H_p\le n^2$. The same applies to $q$. The averages of $m_{p,s}$ and $m_{q,s}$ independent samples have variances at most $\hat\sigma_p^2\le\frac{n\Gamma}{24}$ and $\hat\sigma_q^2\le\frac{n\Gamma}{24}$. With $B=64n^2$ and $k+2\le35n$, Lemma~\ref{lem:inexact} gives
\[
 \E\sq{z^{s+1}-z^*}\le\frac\Gamma4+\frac{70n}3\Bigl(\frac{4}{64n^2}\cdot\frac{2n\Gamma}{24}+\frac{2\Gamma}{400n}\Bigr)
 =\frac{703}{1440}\Gamma <\Gamma_{s+1}.
\]
The scaled inner solves use only the exact oracle and the sampled vectors. The finite arithmetic operations and measurable decisions of Section~\ref{sec:alg} give adapted inner outputs, as required in Lemma~\ref{lem:inexact}. By induction $\E\sq{z^S-z^*}\le\Gamma_S\le\eps$.

\parhead{Composite terms.}
Stage $s$ makes $k\le33n_s$ steps, each with $m_{p,s}\le1+\frac{24\tilde\sigma_p^2}{n_s\Gamma_s}$ stochastic gradients of $p$. Since $\sum_{s<S}\Gamma_s^{-1}<2/\eps$,
\[
 N_f\le33\sum_{s<S}n_s+792\,\tilde\sigma_p^2\sum_{s<S}\frac1{\Gamma_s}\le33\,\mathcal S+\frac{1600\,\tilde\sigma_p^2}{\eps},
\]
and likewise for $N_g$. The bound $\mathcal S\le S+200(\mathcal N_p+\mathcal N_q)$ follows from $n_s\le1+n_p(\Gamma_s)+n_q(\Gamma_s)$ and from $\bigl[200(1-\nu)/(1+\nu)\bigr]^{\theta}\le200$.

\parhead{Coupling.}
By Lemma~\ref{lem:innerparams} and \eqref{eq:innerbounds}, each inner problem of stage $s$ is a normalized problem without composite terms and with constants
\[
 X'\le9(1+X),\qquad Y'=\frac{1+Y}{64n^2},\qquad c'\le\frac{3c}{8n}.
\]
By Lemma~\ref{lem:stchoice}, Proposition~\ref{prop:weighted} and Lemma~\ref{lem:reslemma} it is solved to the accuracy \eqref{eq:inner} with at most $237\,C\,K'$ coupling gradients, where $C$ is the constant of Proposition~\ref{prop:weighted} and
\[
 K'=1+\sqrt{\max\{X',Y'\}}+c'+\sqrt{c'\sqrt{X'Y'}}
 \le1+3\sqrt{1+X}+\frac1{8n}\Bigl(\sqrt{1+Y}+3c+3\sqrt{c\sqrt{(1+X)(1+Y)}}\Bigr).
\]
Indeed, $\sqrt{(1+X)(1+Y)}\le\sqrt{XY}+1+2\sqrt Y$. Thus the last radical in the bracket is at most $\sqrt{c\sqrt{XY}}+(c+1+2\sqrt Y)/2$ and the bracket is at most $10(1+\KG)$. Hence $K'\le4\sqrt{1+X}+\frac2n(1+\KG)$, and the stage, including the one coupling gradient per step that is needed for the updates, costs at most
\[
 33\,n\,\bigl(237\,C\,K'+1\bigr)\le C''\Bigl(n_s\sqrt{1+X}+1+\KG\Bigr)
\]
coupling gradients with an absolute constant $C''$. Summation over the stages gives the bound for $N_G$, in which $X=\min\{\kxx,\kyy\}$ by the choice of the order of the players. For $\nu_p=\nu_q=1$ we have $n_s\le1+\sqrt{\tilde H_p}+\sqrt{\tilde H_q}\le3\sqrt{\max\{\kf,\kg\}}$, which gives the last statement. \qed

\subsection{Proof of Proposition~\ref{prop:sliding}}\label{app:slidingproof}

In normalized variables problem \eqref{eq:problem} is the variational inequality with the function $\mathsf P(z)=p(x)+q(y)+\frac12\sq z$ and the monotone operator $\PhiG$: its solution $z^*$ is characterized by $\mathsf P(z)-\mathsf P(z^*)+\ip{\PhiG(z^*)}{z-z^*}\ge0$ for all $z$. Since $\mathsf P$ is $1$-strongly convex and $-\PhiG(z^*)$ is a subgradient of $\mathsf P$ at $z^*$,
\begin{equation}\label{eq:fixedcomp}
 \mathsf P(z)-\mathsf P(z^*)+\ip{\PhiG(z^*)}{z-z^*}\ge\tfrac12\sq{z-z^*}\qquad\text{for all } z .
\end{equation}
We split the problem into the three pairs $(p,0)$, $(q,0)$ and $(\frac12\sq\cdot,\PhiG)$. In the notation of \citet{NG2026}, their H\"older constants, exponents, Lipschitz constants of the operators and variances are
\[
 (\tilde H_p,\nu_p,0,\tilde\sigma_p^2),\qquad(\tilde H_q,\nu_q,0,\tilde\sigma_q^2),\qquad\bigl(1,\,1,\,\max\{\kxx,\kyy\}+\kxy,\,0\bigr),
\]
where the Lipschitz constant of $\PhiG$ is given by \eqref{eq:lipG}. Two details are needed to invoke their Corollary~K.7. If $\tilde H_r=\tilde\sigma_r=0$, we query the constant gradient once and add the resulting linear function to the quadratic term. Every remaining pair then satisfies $H_i+M_i+\sigma_i>0$ in their notation. For $\nu_r=0$, their Definition~4 bounds the diameter of all subgradients, whereas Assumption~\ref{ass:ext} bounds a selection $s$. For distinct $a\in\partial r(u)$ and $b\in\partial r(v)$ put $d=(a-b)/\norm{a-b}$. Monotonicity of $\partial r$ gives
\[
 \norm{a-b}\le\ip{s(u+d)-s(v-d)}d\le\tilde H_r.
\]
Here $r$ denotes the normalized function. The argument uses the full domain. The conditional moment assumptions are exactly those needed for the stochastic calls.

At stage $s$ use the fixed comparator $z^*$, $R^2=\Gamma_s$ and tolerance $\Gamma_s/4$. The random starting point satisfies (96) of \citet{NG2026} by $\E\sq{z^s-z^*}\le\Gamma_s$. Sort the remaining pairs by their full budgets (99), including the variance terms, and use (97) with the actual products of the rounded loop lengths. By their Corollary~K.7, the expectation of the left-hand side of \eqref{eq:fixedcomp} at the output $z^{s+1}$ is at most $\Gamma_s/4$, and the numbers of calls for the three original pairs are bounded, respectively, by
\[
 O\Bigl(1+\tilde H_p^{\frac2{1+3\nu_p}}\Gamma_s^{-\theta_p}+\frac{\tilde\sigma_p^2}{\Gamma_s}\Bigr),\qquad
 O\Bigl(1+\tilde H_q^{\frac2{1+3\nu_q}}\Gamma_s^{-\theta_q}+\frac{\tilde\sigma_q^2}{\Gamma_s}\Bigr),\qquad
 O\bigl(1+\max\{\kxx,\kyy\}+\kxy\bigr)
\]
where the constants depend only on the number of pairs. For a cumulative loop count $A_i$, there are $A_i$ function-oracle calls and at most $2A_i$ operator evaluations. By \eqref{eq:fixedcomp}, $\E\sq{z^{s+1}-z^*}\le\Gamma_s/2$. Summation over $s<S$ and $\sum_{s<S}\Gamma_s^{-1}<2/\eps$ give the claim. This is the argument of Section~K.3 of \citet{NG2026}, in which the bilinear operator enters only through its monotonicity and its Lipschitz constant. \qed

\subsection{The variance term is necessary}

\begin{proposition}\label{prop:variance}
Let $\mu_x,\sigma_p>0$ and $0<\eps\le\Gamma_0/2$. Take $z^0=0$, $d_x=1$, $G=0$, $g(y)=\frac{\mu_y}2\sq y$ and $f_\beta(x)=\frac{\mu_x}2x^2-\beta x$. The oracle for $p$ returns independent $\mathcal N(-\beta,\sigma_p^2)$ samples. The other oracles are exact. Every possibly randomized method that stops almost surely and satisfies \eqref{eq:extaccuracy} for all $\beta^2\le\mu_x\Gamma_0$ has $\E N_f\ge\tilde\sigma_p^2/(8\eps)$ on some instance. The symmetric bound holds for $N_g$.
\end{proposition}

\begin{proof}
Set $b=\sqrt{2\mu_x\eps}$ and take $\beta=\pm b$. Both saddle points $(\pm b/\mu_x,0)$ have squared weighted norm $2\eps\le\Gamma_0$. Let $P_\pm^m$ denote the laws of the seed and the first $m$ rounds, padded by a fixed symbol after stopping. By the chain rule for relative entropy,
\[
 D_{\rm KL}(P_+^m\Vert P_-^m)
 =\frac{2b^2}{\sigma_p^2}\,\E_+ N_f(m)
 \le\frac{2b^2}{\sigma_p^2}\,\E_+ N_f ,
\]
where $N_f(m)$ counts calls of the first oracle in these rounds. Indeed, given the same history the next query is the same, and only a call of the first oracle contributes to the divergence.

Let $P_\pm$ be the laws of the output coordinate $\hat x$. Apply Pinsker's inequality to the truncated histories and return zero if the method has not stopped by round $m$. Under either sign this changes the output law in total variation by at most the probability of running past $m$, which tends to zero. Hence
\[
 \mathrm{TV}(P_+,P_-)\le\sqrt{b^2\E_+N_f/\sigma_p^2}.
\]
If $\E_+N_f<\tilde\sigma_p^2/(8\eps)$, this is strictly less than $1/2$. The measure with density $\min\{dP_+/d\lambda,dP_-/d\lambda\}$ relative to $\lambda=P_++P_-$ has mass $1-\mathrm{TV}(P_+,P_-)$. Integrating the average of the two squared losses against this measure gives
\[
 \max_{\beta=\pm b}\E_\beta\,\mu_x(\hat x-\beta/\mu_x)^2
 \ge \frac{b^2}{\mu_x}\bigl(1-\mathrm{TV}(P_+,P_-)\bigr)>\eps ,
\]
a contradiction.
\end{proof}

\section{Details of the numerical experiments}\label{app:exp}

\subsection{Implementation}\label{app:impl}

The constants of the analysis in Appendix~\ref{app:upper} are chosen for simple proofs. The implementation differs from Algorithms~\ref{alg:outer}--\ref{alg:halve} in three respects.

\parhead{Smaller parameters.}
In Algorithm~\ref{alg:outer} we use $B=9n^2$, restart after $k=\lceil9n\rceil$ steps, and require the inner residual to be at most $0.7$ times the distance to the proximal centre, in the norms of \eqref{eq:inner}. The proof of Lemma~\ref{lem:energy} goes through whenever the relative tolerance $\vartheta$ satisfies $\vartheta^2+2n^2/B\le1$ and gives the contraction factor $(2B/A_k)^{1/2}$; here $0.49+\frac29<1$ and the factor is at most $\frac23$. For the two decoupled problems of Lemma~\ref{lem:smallcross} the tolerance is $0.3$, and for a minimization problem with two smooth terms (Lemma~\ref{lem:two}) we use $B=3n^2$ and $k=\lceil7n\rceil$, which is covered in the same way because only one term is linearized.

\parhead{Verifiable stopping instead of fixed loop lengths.}
Algorithm~\ref{alg:relres} obtains the relative accuracy \eqref{eq:res} from a fixed number of halvings on a sequence of regularized problems. In the implementation every inner problem is passed directly to the next level of the recursion, which runs, with restarts, until the test $\norm{E(v)}\le\vartheta\norm{v-u}$ is satisfied; the test is evaluated every $\lceil n/4\rceil$ steps. The contraction estimate above applies to a completed outer loop provided that every inner solve meets its prescribed tolerance. For numerical stability the code also accepts $\norm{E(v)}\le10^{-14}(1+\norm v)$. This safeguard and the iteration limit alone do not certify relative accuracy. In the experiment of Table~\ref{tab:mixednl} hitting an inner iteration limit would abort the run. What is lost is the worst-case bound of Lemma~\ref{lem:reslemma} for the cost of an inner solve; in exchange the fixed factor $13$ per level disappears.

\parhead{Base cases.}
A minimization problem with a single smooth term, or with two terms whose constants differ by a factor of at most four, is solved by Nesterov's accelerated gradient method with constant momentum, stopped by the same test. A problem whose nonlinear part has a Lipschitz constant of at most half the modulus is solved by fixed-point iteration. The factors $s,t$ are chosen by \eqref{eq:st} from the constants of the current problem.

The Two-level method is Algorithm~\ref{alg:twolevel} with the same practical parameters, $n=\max\{\sqrt{\kf},\sqrt{\kg}\}$ in every stage, and stages of $\lceil9n\rceil$ outer steps. In the stochastic experiment the batch size of stage $s$ is $\max\{1,\lceil\gamma\,\sigma^2/(n\Gamma_s)\rceil\}$ with $\gamma\in\{\frac14,1,4\}$ and $\Gamma_s=2^{-s}\sq{z^0-z^*}$.

\subsection{Baselines}\label{app:baselines}

\emph{EG} is the iteration $z^+=z-\tau E(z-\tau E(z))$ for the field $E$ of \eqref{eq:normal}, with $\tau\in\{1/L,\,1/(\sqrt2L)\}$ and $L=\max\{\kf,\kg\}+\max\{\kxx,\kyy\}+\kxy$; one iteration costs two calls of each active oracle. \emph{Sliding} is Algorithm~1 of \citet{borodich2025linear} in the Euclidean norm for the pairs $(f,0)$, $(g,0)$, $(0,\PhiG)$, ordered by their iteration bounds; the loop lengths are computed from their formula for a tolerance $\epsilon$, and the scheme is restarted from its output until the target accuracy is reached. The value $\epsilon=\frac1{24}$ guarantees that a run halves the distance (Section~\ref{sec:related}); we also tried $\epsilon\in\{\frac16,\frac23,\frac83\}$, which shortens the loops, and report the best of the four. \emph{AMP} is the same scheme for the single pair $(f+g,\PhiG)$, that is, a restarted accelerated mirror-prox method. The stochastic extragradient method uses the step $1/(\sqrt2L)$, stages of $\lceil2\ln2/\tau\rceil$ iterations and the batch size $\max\{1,\lceil\gamma\,\tau\sigma^2/\Gamma_s\rceil\}$ in stage $s$, with the same three values of $\gamma$. In the stochastic experiment the stopping threshold is $10^8$ total calls. The Two-level method checks it after each outer step and EG at the end of each stage, so the final counts can differ.

Each deterministic comparison uses a call budget between $6\cdot10^7$ and $4\cdot10^8$ depending on the experiment, and configurations for which the predicted number of calls of a baseline exceeds the budget were not run.

\subsection{Instances}\label{app:instances}

In the quadratic instances the matrices $P_0$, $Q_0$, $A_x$, $A_y$ are of the form $V\diag(\lambda)V^\top$ with a random orthogonal $V$; the largest eigenvalue is the prescribed constant $\lambda_{\max}$, and the others are drawn log-uniformly from $[\min\{10^{-4}\lambda_{\max},1\},\lambda_{\max}]$. The matrix $B$ has singular values drawn log-uniformly from $[\kxy/100,\kxy]$, the largest being $\kxy$, and $b_p$, $b_q$ are standard Gaussian vectors. In the experiments of Figure~\ref{fig:nonlin} each quadratic form $\frac12v^\top Mv$ is replaced by $\sum_i\lambda_i\log\cosh(v_i^\top v-s_i)$ with orthonormal vectors $v_i$, one weight equal to $\lambda_{\max}$, the remaining weights drawn log-uniformly from $[10^{-3}\lambda_{\max},\lambda_{\max}]$, and Gaussian shifts $s_i$, while the bilinear part $x^\top\!By$ of the coupling is kept; the reference solution is computed by a damped Newton method with a target residual of $10^{-13}$. In the stochastic experiment independent Gaussian vectors with $\E\sq\xi=\sigma^2$, $\sigma=3$, are added to $\grad p$ and $\grad q$.

\subsection{Further results}\label{app:moreresults}

\begin{figure}[H]
\centering
\includegraphics[width=.95\linewidth]{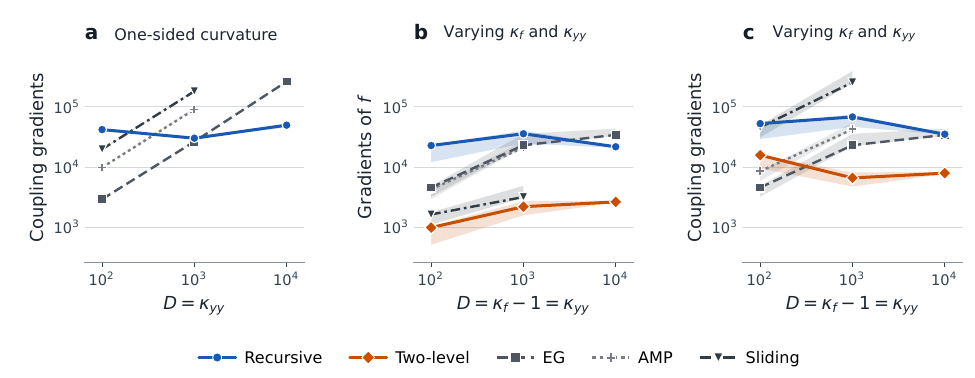}
\caption{Non-quadratic instances with log-cosh terms. Markers and bands show medians and ranges over three instances. (a) Coupling gradients for $\kf=\kg=1$, $\kxx=0$, $\kxy=10$, $\kyy=D$. (b), (c) Gradients of $f$ and coupling gradients for $\kf-1=\kyy=D$, $\kg-1=10$, $\kxx=0$, $\kxy=10$.}
\label{fig:nonlin}
\end{figure}

Table~\ref{tab:twosided} gives the regime of the mixed summand, Table~\ref{tab:medians} lists the medians behind Figure~\ref{fig:compare}, and Figure~\ref{fig:nonlin} repeats the two comparisons on non-quadratic instances. For the second family we report the Recursive method up to $D=10^7$. At $D=10^8$ only two of the three runs finished within the time limit.

\begin{table}[H]
\centering
\caption{The regime of the mixed summand: $\kf=\kg=1$, $\kxx=\kyy=D$, $\kxy=\sqrt D$. Median numbers of coupling gradients for accuracy $10^{-6}$ on quadratic instances.}
\label{tab:twosided}
\small
\renewcommand{\arraystretch}{1.15}
\begin{tabular*}{0.7\linewidth}{@{\extracolsep{\fill}}lrrr@{}}
\toprule
$D$ & $10^{2}$ & $10^{3}$ & $10^{4}$ \\
\midrule
Recursive & $98\,417$ & $3.8\cdot10^{5}$ & $1.3\cdot10^{6}$ \\
EG & $2616$ & $16\,896$ & $78\,988$ \\
ratio & $37.6$ & $22.2$ & $16.6$ \\
\bottomrule
\end{tabular*}

\end{table}

\begin{table}[H]
\centering
\caption{Median numbers of oracle calls $(N_f,N_g,N_G)$ for accuracy $10^{-6}$ on quadratic instances. Top: $\kf=\kg=1$, $\kxx=0$, $\kxy=10$, $\kyy=D$ (only the coupling oracle is called). Bottom: $\kf-1=\kyy=D$, $\kg-1=10$, $\kxx=0$, $\kxy=10$. A dash means that the method was not run or did not finish on all three instances.}
\label{tab:medians}
\footnotesize
\renewcommand{\arraystretch}{1.0}
\begin{tabular*}{\linewidth}{@{\extracolsep{\fill}}lrrrrrrr@{}}
\toprule
$D$ & $10^{2}$ & $10^{3}$ & $10^{4}$ & $10^{5}$ & $10^{6}$ & $10^{7}$ & $10^{8}$ \\
\midrule
\multicolumn{8}{@{}l}{Coupling with one-sided curvature: $N_G$}\\
Recursive & $42\,381$ & $31\,013$ & $51\,720$ & $94\,311$ & $2.6\cdot10^{5}$ & $8.0\cdot10^{5}$ & $2.7\cdot10^{6}$ \\
EG & $2998$ & $27\,684$ & $2.7\cdot10^{5}$ & $2.7\cdot10^{6}$ & -- & -- & -- \\
AMP & $10\,560$ & $96\,960$ & $9.6\cdot10^{5}$ & -- & -- & -- & -- \\
Sliding & $19\,920$ & $1.9\cdot10^{5}$ & $1.9\cdot10^{6}$ & -- & -- & -- & -- \\
\midrule
\multicolumn{8}{@{}l}{Ill-conditioned composite term and coupling: $N_f$}\\
Recursive & $23\,957$ & $41\,334$ & $56\,854$ & $2.2\cdot10^{5}$ & $5.8\cdot10^{5}$ & $1.8\cdot10^{6}$ & -- \\
Two-level & $1030$ & $2792$ & $5005$ & $15\,683$ & $42\,021$ & $1.6\cdot10^{5}$ & $4.9\cdot10^{5}$ \\
EG & $5082$ & $36\,510$ & $1.8\cdot10^{5}$ & $1.7\cdot10^{6}$ & -- & -- & -- \\
AMP & $4620$ & $33\,330$ & $1.8\cdot10^{5}$ & -- & -- & -- & -- \\
Sliding & $1785$ & $5100$ & $8845$ & -- & -- & -- & -- \\
\midrule
\multicolumn{8}{@{}l}{Ill-conditioned composite term and coupling: $N_g$}\\
Recursive & $329$ & $287$ & $157$ & $140$ & $139$ & $139$ & -- \\
Two-level & $1030$ & $2792$ & $5005$ & $15\,683$ & $42\,021$ & $1.6\cdot10^{5}$ & $4.9\cdot10^{5}$ \\
EG & $5082$ & $36\,510$ & $1.8\cdot10^{5}$ & $1.7\cdot10^{6}$ & -- & -- & -- \\
AMP & $4620$ & $33\,330$ & $1.8\cdot10^{5}$ & -- & -- & -- & -- \\
Sliding & $255$ & $255$ & $145$ & -- & -- & -- & -- \\
\midrule
\multicolumn{8}{@{}l}{Ill-conditioned composite term and coupling: $N_G$}\\
Recursive & $58\,872$ & $75\,828$ & $94\,220$ & $1.4\cdot10^{5}$ & $2.7\cdot10^{5}$ & $6.9\cdot10^{5}$ & -- \\
Two-level & $17\,476$ & $8376$ & $15\,015$ & $47\,049$ & $1.3\cdot10^{5}$ & $4.7\cdot10^{5}$ & $1.4\cdot10^{6}$ \\
EG & $5082$ & $36\,510$ & $1.8\cdot10^{5}$ & $1.7\cdot10^{6}$ & -- & -- & -- \\
AMP & $9240$ & $66\,660$ & $3.6\cdot10^{5}$ & -- & -- & -- & -- \\
Sliding & $49\,980$ & $4.1\cdot10^{5}$ & $2.2\cdot10^{6}$ & -- & -- & -- & -- \\
\bottomrule
\end{tabular*}

\end{table}

\parhead{Variable mixed derivative.}
For Table~\ref{tab:mixednl}, take known affine remainders $p,q$ with independent standard Gaussian coefficients, $\kf=\kg=1$, $c=\sqrt D$, $\gamma=c/4$, and independent random orthonormal bases $(e_j)$ and $(h_j)$. Use
\[
 G(x,y)=S_x(x)-S_y(y)+x^\top By+
       \gamma\sum_{j=1}^{20}\sin(e_j^\top x)\sin(h_j^\top y),\qquad \norm B_{\op}=c-\gamma .
\]
Each $S$ is a log-cosh sum as above with maximum weight $D-2\gamma$, plus $\gamma\sq\cdot/2$. The trigonometric term contributes at most $\gamma$ to the norm of each Hessian block. Hence $0\preceq\nabla^2_{xx}G,-\nabla^2_{yy}G\preceq DI$ and $\norm{\nabla^2_{xy}G}_{\op}\le c$. We measure the change in the mixed block by
\[
 \Delta=\frac{\norm{\nabla^2_{xy}G(z_{\rm ref})-\nabla^2_{xy}G(0)}_{\op}}{c}.
\]
The Jacobian used for the Newton reference was checked by central differences at both points. On all twelve instances $\rho=\norm{E(z_{\rm ref})}<3\cdot10^{-13}$. By strong monotonicity $\norm{z_{\rm ref}-z^*}\le\rho$. We checked $(\norm{z-z_{\rm ref}}+\rho)/(\norm{z_{\rm ref}}-\rho)\le10^{-6}$ at each reported output. We exclude the reference solve, diagnostics and stepsize selection from the counts.

\begin{table}[H]
\centering
\caption{Variable mixed derivative, $\kxx=\kyy=D$, $\kxy=\sqrt D$. Medians of $\Delta$ and $N_G$ over seeds $0,1,2$ for each $D$. Counts are taken at the first successful check without interpolation. Recursive checks every outer step and EG at iteration $j=1$ and then $\max\{j+1,\lfloor1.02j\rfloor\}$. Both EG stepsizes were tested and $1/L$ gave the smaller count on each instance.}
\label{tab:mixednl}
\small
\begin{tabular*}{0.82\linewidth}{@{\extracolsep{\fill}}lrrrr@{}}
\toprule
$D$ & $16$ & $64$ & $256$ & $1024$ \\
\midrule
$\Delta$ & $0.257$ & $0.242$ & $0.290$ & $0.340$ \\
Recursive & $13\,825$ & $46\,778$ & $88\,812$ & $179\,901$ \\
EG & $296$ & $618$ & $1\,212$ & $2\,468$ \\
\bottomrule
\end{tabular*}

\end{table}

\subsection{Numerical checks of the hard instance}\label{app:numcheck}

Table~\ref{tab:numcheck} tests the functions $\Phi$, $G_{\mathrm{bl}}$ and $F$ of Appendix~\ref{app:lower} by automatic differentiation. Random search gave Hessian norms of $4839$%
 for $\Phi$ and $3889$%
 for $K_*$. We used $L_\Phi=5000$ in the numerical checks of the block and the chain. The proofs use no numerical estimates.

\begin{table}[H]
\centering
\caption{Numerical checks of the lower-bound construction in double precision: worst values over the chains with $(N,r,n,\theta)\in\{(2,2,16,1),(3,3,16,4),(2,4,24,24)\}$ and the blocks with $r\in\{2,3,5\}$.}
\label{tab:numcheck}
\footnotesize
\renewcommand{\arraystretch}{1.0}
\begin{tabular*}{\linewidth}{@{\extracolsep{\fill}}lll@{}}
\toprule
Quantity & Statement & Observed \\
\midrule
antisymmetry of $\Phi$: $\max\lvert\Phi(a_0,b_0,u,v)+\Phi(b_0,a_0,v,u)\rvert$ & $0$ & $7.1\cdot10^{-15}$ \\
\eqref{eq:invis}: $\max\lvert\partial_{u,v}\Phi\rvert/(1+\norm{(a_0,b_0)})$ on $u=v=0$ & $0$ & $2.3\cdot10^{-15}$ \\
\eqref{eq:vis}: $\max\lvert\Phi-(a_0v-ub_0)\rvert$ near $(A_1,A_2,A_1,A_2)$ & $0$ & $0$ \\
smallest eigenvalue of $\grad^2_{xx}G_{\mathrm{bl}}/\omega$ & $\ge0$ & $1.0\cdot10^{-7}$ \\
smallest eigenvalue of $-\grad^2_{yy}G_{\mathrm{bl}}/\omega$ & $\ge0$ & $8.1\cdot10^{-8}$ \\
$\norm{\grad^2_{xx}G_{\mathrm{bl}}}_{\op}/(\omega r^2)$ & $\le14352$ & $1990$ \\
$\norm{\grad^2_{xy}G_{\mathrm{bl}}}_{\op}$ & $\le L_\Phi$ & $98$ \\
$\norm{\grad^2U}_{\op}/r^2$ & $\le7176$ & $1990$ \\
$\lvert\grad^2_{xx}\Phi[\xi,\xi]\rvert/U''[\xi,\xi]$ & $\le51L_\Phi$ & $83$ \\
$\partial_0U(Aw)$, $A\ge4$ & $[0,7]$ & $[5.00,5.50]$ \\
$\partial_rU(Aw)$, $A\ge4$ & $[0,5]$ & $[4.00,4.50]$ \\
block: gradient beyond position $i+1$ for inputs supported on $0,\dots,i$ & $0$ & $8.5\cdot10^{-14}$ \\
chain: $\max_i\{\epsilon_i^x,\epsilon_i^y\}$ & $<2\cdot10^{-4}$ & $2.7\cdot10^{-5}$ \\
chain: $\norm{H(\bar w,\bar w)}_\infty$ (terms of size $10^{12}$ cancel) & $0$ & $1.7\cdot10^{-7}$ \\
chain: field beyond position $i+1$ on $Q_i$ & $0$ & $4.4\cdot10^{-14}$ \\
chain: smallest moduli of strong convexity and concavity & $\ge1$ & $1.996$ \\
chain: $\norm{\grad^2_{xx}F}_{\op}/(c_1n\theta r^2)$ & $\le1$ & $0.011$ \\
chain: $\norm{\grad^2_{yy}F}_{\op}\,\theta/(c_1nr^2)$ & $\le1$ & $0.011$ \\
chain: $\norm{\grad^2_{xy}F}_{\op}/(c_2n)$ & $\le1$ & $0.001$ \\
\bottomrule
\end{tabular*}

\end{table}

\clearpage
\section{Formal verification and use of AI tools}\label{app:formal}

\parhead{Lean formalization.}
The \href{https://github.com/ipodlipnova/nonlinear-saddle-lean/tree/0209468e777a04988ad634502cf69ba19162431d}{Lean~4 sources} and the \href{https://github.com/ipodlipnova/nonlinear-saddle-lean/blob/0209468e777a04988ad634502cf69ba19162431d/PAPER.md}{proof guide} cover the main complexity bounds in Sections~\ref{sec:results}--\ref{sec:ext}, including the lower bounds for randomized methods with adaptive queries. For Sections~\ref{sec:results}--\ref{sec:lower}, Table~\ref{tab:formal} gives the original numbering used in the guide. Theorem~\ref{thm:lower}(b) extends the original halving result to all $0<\eps\le1/2$.

For Section~\ref{sec:ext} and Appendix~\ref{app:ext}, the guide follows the present numbering. For both Proposition~\ref{prop:sliding} and Theorem~\ref{thm:twolevel}, the proof establishes the expected squared error and all three oracle bounds for the same run of the method. The proof of Proposition~\ref{prop:variance} in Lean uses the Hellinger affinity of the two Gaussian laws.

The proofs were checked with Lean~4.33.0. We checked the correspondence between the mathematical statements and the Lean declarations by hand. The literature comparisons and numerical experiments are outside the formalization.

\begin{table}[H]
\centering
\caption{Correspondence with the Lean proof guide.}
\label{tab:formal}
\small
\renewcommand{\arraystretch}{1.0}
\begin{tabular*}{0.9\linewidth}{@{\extracolsep{\fill}}lll@{}}
\toprule
This paper & First version or Lean file & Content \\
\midrule
Assumption~\ref{ass:main} & Assumption 2.1 & setting \\
Theorem~\ref{thm:upper} & Theorem 2.2 & simultaneous upper bounds \\
Theorem~\ref{thm:lower}(a) & Corollary 2.4 & lower bound, coupling oracle \\
Theorem~\ref{thm:lower}(b) & Corollary 2.5, extended & lower bounds, composite terms \\
Theorem~\ref{thm:single} & Theorem 2.3 & single oracle \\
Corollary~\ref{cor:euclid} & Corollary 9.4 & lower bound for Euclidean accuracy \\
Corollary~\ref{cor:common} & Corollary 2.6 & common smoothness constant \\
Lemma~\ref{lem:energy} & Lemma 4.1 & outer contraction \\
Lemma~\ref{lem:reslemma} & Lemma 3.3 & from distance to residual \\
Proposition~\ref{prop:weighted} & Proposition 3.2 & weighted bound \\
Lemma~\ref{lem:rem} & Lemma 3.1 & remainder of a strongly convex function \\
Lemma~\ref{lem:two} & Lemma 5.1 & two smooth terms \\
Lemma~\ref{lem:smallcross} & Lemma 5.2 & small cross constant \\
Lemma~\ref{lem:hidden} & Lemma 6.1 & hidden link \\
Lemma~\ref{lem:local} & Lemma 6.2 & block function \\
Proposition~\ref{prop:chain} & Proposition 7.1 & nonlinear chain \\
Lemma~\ref{lem:resist} & Lemma 8.1 & resisting oracle \\
Theorem~\ref{thm:random} & Theorem 9.1 & randomized algorithms \\
Lemma~\ref{lem:cut} & Lemma 9.2 & robust chain \\
Lemma~\ref{lem:rotations} & Lemma 9.3 & rotated quadratic chains \\
\midrule
Proposition~\ref{prop:sliding} & \href{https://github.com/ipodlipnova/nonlinear-saddle-lean/blob/0209468e777a04988ad634502cf69ba19162431d/Saddle/SlidingFresh.lean}{\texttt{SlidingFresh.lean}} & recursive sliding \\
Lemma~\ref{lem:inexact} & \href{https://github.com/ipodlipnova/nonlinear-saddle-lean/blob/0209468e777a04988ad634502cf69ba19162431d/Saddle/NoisyRun.lean}{\texttt{NoisyRun.lean}} & outer step with inexact gradients \\
Theorem~\ref{thm:twolevel} & \href{https://github.com/ipodlipnova/nonlinear-saddle-lean/blob/0209468e777a04988ad634502cf69ba19162431d/Saddle/BatchedOracle.lean}{\texttt{BatchedOracle.lean}} & two-level method \\
Proposition~\ref{prop:variance} & \href{https://github.com/ipodlipnova/nonlinear-saddle-lean/blob/0209468e777a04988ad634502cf69ba19162431d/Saddle/VarianceSaddle.lean}{\texttt{VarianceSaddle.lean}} & variance lower bound under adaptive stopping \\
\bottomrule
\end{tabular*}
\end{table}

\parhead{Use of AI tools.}
OpenAI Codex assisted with the mathematical derivations, Lean proofs, revisions of the text and the experiment with variable mixed derivative. Anthropic Claude assisted with checking derivations and references, restructuring the manuscript, developing Section~\ref{sec:ext} and implementing the numerical experiments. The authors take full responsibility for the content of the paper.

\end{document}